\documentclass[11pt, a4paper, oneside, reqno]{amsart} %
\usepackage[T1]{fontenc} 
\usepackage[utf8]{inputenc}
\usepackage{lmodern}
\usepackage{geometry}
\usepackage{amsmath,amsthm,amssymb}
\usepackage[colorlinks=true,linkcolor=black,citecolor=black,urlcolor=black]{hyperref}
\usepackage{autonum}
\usepackage{todonotes}
\usepackage{tikz}

\newcommand{\DS}{\displaystyle}

\newcommand{\SUS}{\subset}
\newcommand{\CUS}{\Subset}

\makeatletter \newcommand{\VEC}[2][r]{
  \gdef\@VORNE{1} \left(\hskip-\arraycolsep%
    \begin{array}{#1}\vekSp@lten{#2}\end{array}%
    \hskip-\arraycolsep\right)}

\def\vekSp@lten#1{\xvekSp@lten#1;vekL@stLine;} \def\vekL@stLine{vekL@stLine}
\def\xvekSp@lten#1;{\def\temp{#1}%
  \ifx\temp\vekL@stLine \else \ifnum\@VORNE=1\gdef\@VORNE{0} \else\@arraycr\fi%
  #1%
  \expandafter\xvekSp@lten \fi} \makeatother

  { \end{itemize} }
  { \end{enumerate} }

\usepackage{array}
\newcolumntype{L}{>{\displaystyle} l <{}}
\newenvironment{TC} {\left \{\begin{array}{LL}} {\end{array} \right.}

\newcounter{pcounter} 
 
\def\ED{\end{document}}

\newcommand{\IDEE}[1]{}

\newcommand{\FA}[1]{\text{$\forall #1$}}

\newcommand{\HW}[1]{} 

\newcommand{\OL}[0]{\overline} %
\newcommand{\p}{\partial}
\renewcommand{\d}{\delta}

\renewcommand{\AA}{{\mathcal A}}

\newcommand{\DD}{{\mathcal D}}
\newcommand{\EE}{{\mathcal E}}

\newcommand{\HH}{{\mathcal H}}

\newcommand{\KK}{{\mathcal K}}

\newcommand{\MM}{{\mathcal M}}

\newcommand{\R}{\mathbb{R}}
\newcommand{\N}{\mathbb{N}}

\newcommand{\bet}{\beta}

\newcommand{\eps}{\varepsilon}

\newcommand{\lam}{\lambda}
\renewcommand{\phi}{\varphi}

\newcommand{\Ome}{\Omega}

\DeclareMathOperator*{\spt}{spt}

\def \wto{\rightharpoonup}
\def \wtos {\stackrel{*}{\rightharpoonup}}

\renewcommand{\iint}{\int\!\!\!\!\int}

\def\XXint#1#2#3{{\setbox0=\hbox{$#1{#2#3}{\int}$}
\vcenter{\hbox{$#2#3$}}\kern-.5\wd0}}

\newcommand{\upref}[2]{\hspace{-0.8ex}\stackrel{\eqref{#1}}{#2}} 

\newcommand{\lupref}[2]{\hspace{0ex} \stackrel{\eqref{#1}}{#2}} 

\usepackage{color}
\definecolor{verylightblue}{rgb}{0.95, 0.95, 0.95}  
\definecolor{lightblue}{rgb}{0.7, 0.7, 1}

\definecolor{eqyellow}{rgb}{0.9375,0.8984,0.5469}
\definecolor{subeqyellow}{rgb}{1,0.9373,0.8353}

\definecolor{darkcyan}{rgb}{0.0, 0.45, 0.95} 

\definecolor{mygreen}{rgb}{0.3, 0.6, 0.3} 
\definecolor{verylightgreen}{rgb}{0.95, 0.95, 0.95} 
\definecolor{verydarkgreen}{rgb}{0, 0.5, 0}
\definecolor{darkgreen}{rgb}{0.85, 0.85, 0.85}  
\definecolor{mydarkgreen}{rgb}{0, 0.5, 0} 

\definecolor{mybrown}{rgb}{0.85, 0.4, 0.3}
\definecolor{verylightbrown}{rgb}{0.98, 0.72, 0.58}
\definecolor{verydarkbrown}{rgb}{0.44, 0.26, 0.26}

\definecolor{orange}{rgb}{1, 0.5, 0}

\definecolor{BurntOrange}{rgb}{1,0.356,0}

\definecolor{mydarkred}{rgb}{1,0.086,0.255}

\definecolor{RoseVYDP}{rgb}{0.84,0.086,0.255}

\definecolor{dgreen}{rgb}{0, 0.8, 0.5}     

\definecolor{CanaryBRT}{rgb}{1,0.76,0.26}

\definecolor{cyan}{rgb}{0, 1, 1}
\definecolor{verylightgray}{rgb}{0.95, 0.95, 0.95}
\definecolor{lightgray}{rgb}{0.8, 0.8, 0.8}
\definecolor{verylightred}{rgb}{1, 0.8, 0.78}
\definecolor{verylightyellow}{rgb}{0.99, 0.98, 0.5}

\newcommand{\ignore}[1]{{}}

\newcommand{\NP}[2]{\NNN{#1}{L^{#2}}} %
\newcommand{\NPL}[3]{\NNN{#1}{L^{#2}(#3)}}
\newcommand{\NI}[1]{\NNN{#1}{L^\infty}} %
\newcommand{\NIL}[2]{\NNN{#1}{L^\infty(#2)}}

\newcommand{\ciiL}[1]{C^{\infty}(#1)}

\newcommand{\NNN}[2]{\|#1\|_{#2}}

 \newtheorem{theorem}{Theorem}[section]
\newtheorem{proposition}[theorem]{Proposition}
\newtheorem{lemma}[theorem]{Lemma} \newtheorem{corollary}[theorem]{Corollary}
\newtheorem{definition}[theorem]{Definition}

\newtheorem{remark}[theorem]{Remark} %

\usepackage{enumitem}
\newcommand{\ang}{\theta} 

\renewcommand{\tilde}{\widetilde}

\setlist[enumerate,1]{label=(\roman*)}

\newcommand{\listtallgap}{\par\ifdim\prevdepth>\dp\strutbox\vspace{0.9ex}\fi}
\setlist[enumerate,itemize]{itemsep=0.3ex,
  before={\setlength{\lineskip}{0.9ex}\setlength{\lineskiplimit}{0.9ex}},
  after=\listtallgap}

\numberwithin{equation}{section}

\makeatletter
\newif\iftoc@numbered
\def\toc@test#1#2#3{\ifx\relax#2\relax\global\toc@numberedfalse\fi}
\def\@tocline#1#2#3#4#5#6#7{\relax
  \ifnum #1>\c@tocdepth \else
  \global\toc@numberedtrue
  \setbox\z@\hbox{\let\tocsection\toc@test\let\tocsubsection\toc@test
    \let\hyper@linkstart\@gobbletwo\let\hyper@linkend\relax #6}%
  \ifnum#1=1 \global\toc@numberedtrue\fi
  \iftoc@numbered\expandafter\@firstoftwo\else\expandafter\@secondoftwo\fi{%
    \par \addpenalty\@secpenalty\addvspace{#2}%
    \begingroup \hyphenpenalty\@M
    \@ifempty{#4}{\@tempdima\csname r@tocindent\number#1\endcsname\relax}%
                 {\@tempdima#4\relax}%
    \parindent\z@ \leftskip#3\relax \advance\leftskip\@tempdima\relax
    \rightskip\@pnumwidth plus4em \parfillskip-\@pnumwidth
    #5\leavevmode\hskip-\@tempdima #6\nobreak\relax
    \ifnum#1=1\hfill\else\dotfill\fi\hbox to\@pnumwidth{\hfil\@tocpagenum{#7}}\par
    \nobreak
    \endgroup}{}%
  \fi}
\def\l@section{\@tocline{1}{1ex}{0pt}{2.3em}{\bfseries}}
\def\l@subsection{\@tocline{2}{0pt}{0pt}{2.3em}{}}
\renewcommand{\tocsection}[3]{%
  \@ifnotempty{#2}{\makebox[2.3em][l]{#2.}}#3}
\renewcommand{\tocsubsection}[3]{%
  \@ifnotempty{#2}{\makebox[3em][l]{#2}}#3}
\makeatother

\title[]{Contact-line pinning for a class of weak solutions to the thin-film equation in the
  no-slip regime} %
\author[Hans Knüpfer]{Hans Knüpfer}
\address{Hans Knüpfer \hfill\break\indent
Institut für Angewandte Mathematik \& Interdisciplinary Center for Scientific Computing\hfill\break\indent
Universität Heidelberg \hfill\break\indent
Im Neuenheimer Feld 205, 69120 Heidelberg, Germany}
\email{knuepfer@uni-heidelberg.de}

\author[Floris Roodenburg]{Floris B. Roodenburg}
\address{Floris Roodenburg \hfill\break\indent
Delft Institute of Applied Mathematics \hfill\break\indent
Delft University of Technology \hfill\break\indent
P.O. Box 5031, 2600 GA Delft, The Netherlands}
\email{f.b.roodenburg@tudelft.nl}

\author[Juan Vel{\'a}zquez]{Juan J.L. Vel{\'a}zquez}
\address{Juan Vel{\'a}zquez \hfill\break\indent
Institut für Angewandte Mathematik\hfill\break\indent
Rheinische Friedrich-Wilhelms-Universität Bonn \hfill\break\indent
Endenicher Allee 60, 53115 Bonn, Germany}
\email{velazquez@iam.uni-bonn.de}

\makeatletter
\@namedef{subjclassname@2020}{%
  \textup{2020} Mathematics Subject Classification}
\makeatother



\date{\today}

\thanks{The second author is partially supported by the VICI grant VI.C.212.027 of the Dutch Research Council (NWO)}

\begin{document}

\begin{abstract}
  We consider the family of thin-film equations
  \begin{align}
    h_t+(h^nh_{xxx})_x=0 \qquad\qquad %
    \text{on $\{ h > 0 \}$}
  \end{align}
  in one space dimension for mobility exponents $n\geq3$. Since a no-slip
  condition at a moving contact line leads to a non-integrable dissipation
  (Huh--Scriven paradox), it has been conjectured that for $n\geq3$ the contact
  line cannot move, i.e., the support of solutions is constant in time. For
  $n\geq4$ this was proved by Beretta, Bertsch and Dal Passo [ARMA 129, 1995],
  who conjectured that the result extends to $n\geq3$.  We prove this conjecture
  for $n\in[3,4)$, including the critical exponent $n=3$, for weak solutions
  obtained as limits of strictly positive solutions with a vanishing precursor
  layer: their support is constant in time and the mass of each droplet is
  conserved. Furthermore, we prove a corresponding pinning result for
  solutions of the more general continuity equation $h_t+j_x=0$ if the surface
  energy is bounded and the corresponding transport action is finite assuming
  suitable entropy, slope or H\"older bounds. The proofs are based on
  Lagrangian mass coordinates and on static estimates for the profile.
\end{abstract}

\maketitle

\setcounter{tocdepth}{2}
\tableofcontents

\section{Introduction}\label{sec-introduction}

The motion of a liquid contact line along a solid substrate is a classical
singularity of continuum hydrodynamics. If the liquid satisfies the no-slip
condition at the substrate, a moving contact line produces singular stresses and
infinite viscous dissipation in the classical hydrodynamic
description~\cite{HuhScriven1971}. This is known as the no-slip paradox. Standard
regularizations of this singularity include microscopic slip, precursor films, and intermolecular
forces; see, e.g.,~\cite{BonnEtAl2009, Greenspan1978,OronDavisBankoff1997}. The
thin-film equation provides a particularly simple setting in which the same
issue can be studied at the level of a degenerate free-boundary evolution.

\medskip

In one space dimension we consider the family of thin-film equations
\begin{align} \label{tfe} %
  h_t+(h^nh_{xxx})_x \ = \ 0,
\end{align}
for some mobility exponent $n>0$. This equation is obtained from the viscous
free-surface equations by the lubrication, or long-wave, approximation: the film
thickness $h$ is small compared with the horizontal length scale and surface
tension supplies the leading pressure gradient~\cite{OronDavisBankoff1997}.  The
mobility exponent $n=3$ corresponds to no slip at the substrate, while smaller
mobility exponents $n \in (0,3)$ arise in common slip models, such as
  Navier's slip $n=2$ or Greenspan's slip $n=1$ \cite{Greenspan1978}. For
  $n \in (0,3)$ moving contact lines are part of the classical theory of
  \eqref{tfe}, e.g.\ in the form of spreading source-type solutions and
  traveling waves, while such solutions cease to exist at the threshold $n=3$;
  see Section~\ref{sec-intro-comparison}.

\medskip

The exponent $n=3$ is hence critical for the motion of the contact line, and it
has been conjectured that for $n\geq3$ the support of suitably defined weak
solutions of \eqref{tfe} cannot increase \cite[Section~7]{BertozziPugh1996},
\cite{Bertozzi1998,Grun2003,Grun2004}.  Rigorous results in this direction are,
however, restricted to the strongly degenerate regime $n\geq4$: For the weak
solutions obtained as limits of positive solutions, Beretta, Bertsch, and Dal
Passo \cite{BerettaBertschDalPasso1995} proved that the support is constant if
$n\geq4$, and they conjectured that this remains true for $n\geq3$
\cite[p.~179]{BerettaBertschDalPasso1995}. To our knowledge, for weak solutions
in the range $n\in[3,4)$, and in particular for the no-slip exponent $n=3$, the
problem has remained open. At the same time, the solution concept is essential
for $n=3$: in the limit of vanishing slip one can formally also obtain
solutions with receding support and infinite contact angle
\cite{KnuepferVelazquez2025}. We discuss the literature in more detail in
Section~\ref{sec-intro-comparison}.

\medskip

The purpose of the present paper is to prove pinning of the contact line in the
regime $n\geq3$, including the no-slip exponent $n=3$, and to identify the
dissipation mechanisms which prevent the motion of the boundary of the wet
region.

\medskip

Our approach is based on the two dissipation structures of \eqref{tfe}.
Sufficiently regular solutions of \eqref{tfe} exhibit dissipation of the
\emph{surface energy} $\EE(h):=\frac12\int h_x^2\,dx$, i.e.
\begin{align}\label{energy-diss}
  \frac d{dt}\EE(h) \ %
  &= \ -\int h^nh_{xxx}^2\ dx.
\end{align}
Besides the energy, the thin-film equation has a family of dissipated entropies;
see \cite{BertozziPugh1996, DalPassoGarckeGrun1998}. We consider dissipation of
one particular entropy, i.e., for $n>3$
\begin{align} \label{entropy-diss} %
  \frac d{dt}\int\frac{h^{3-n}}{(n-2)(n-3)}\ dx \ = \ -\int h h_{xx}^2\ dx,
\end{align}
and at $n=3$ the entropy density is $-\ln h$ (see Lemma
\ref{lem-formal-identities}). The thin-film equation \eqref{tfe} also has an
underlying transport structure and can be written as the continuity equation
\begin{equation}\label{eq-maincont}
  h_t+j_x \ = \ 0 \qquad\qquad \text{on $\R$},
\end{equation}
together with the transport action
\begin{align}\label{eq-def-action}
  \AA_n(h,j;0,T)
  \ := \
  \iint_{\R \times [0,T]}\frac{j^2}{h^n}\ dxdt 
\end{align}
 and with the convention that the integrand is zero
if $j=h=0$ and $+\infty$ if $h=0\neq j$. The thin-film equation is a special case of \eqref{eq-maincont} if we also
assume the constitutive relation
\begin{align} \label{const-rel} %
  j  \ = \ h^nh_{xxx} \quad \text{for $h > 0$}, \qquad\qquad
  j \ = \ 0 \quad \text{else.}
\end{align}
In this case, the transport action reduces to the time-integrated dissipation of
energy.

\medskip

We have the following two main results.
\begin{enumerate}
\item Theorem \ref{thm-pinning}: We consider solutions $(h,j)$ of the continuity
  equation \eqref{eq-maincont} with bounded surface energy and finite transport
  action, without using the constitutive relation \eqref{const-rel}. We show that the support is
  constant if $n\geq3$ under one of the additional assumptions of finite entropy
  dissipation, a time-integrable H\"older bound, or a bound on the slope near
  the contact points which may diverge logarithmically, and if $n\geq4$ without
  any additional assumption. Both ranges are optimal in this setting.
\item Theorem \ref{thm-vanwet}: We consider weak solutions of the thin-film equation \eqref{tfe}
  obtained as limits of strictly positive solutions with a precursor layer of
  height $\eps\to0$ on the initially dry region. This is the classical
  construction of weak solutions from \cite{BerettaBertschDalPasso1995,
    BernisFriedman1990,BertozziPugh1996}. We show that the support of these
  solutions is constant in time for $n \geq 3$. This improves the previous
  result from $n\geq4$ \cite{BerettaBertschDalPasso1995} and proves the
  corresponding conjecture in \cite[p.~179]{BerettaBertschDalPasso1995}. As a
  consequence, we obtain a non-rupture result for $n\geq 3$ under a condition on
  the initial energy (Corollary \ref{cor-positivity-energy}).
\end{enumerate}
To prove these results, we combine the dissipation structures with a transport
point of view: We parametrize the film by Lagrangian mass labels and interpret
the energy dissipation as the transport action of these labels. A motion of the
contact line forces all mass labels near the contact point to move by a fixed
distance. On the other hand, the dissipation of energy and entropy forces the
profile to be flat near the contact point, so that these labels are transported
at small height. For $n\geq3$ transport at small height becomes increasingly
expensive, and the action of a moving contact line is infinite; this contradicts
the finite energy dissipation. The strategy is described in more detail in
Section~\ref{sec-strategy}.

\subsection*{Notation}
Throughout the paper, $C,c >0$ denote generic constants which may change from
line to line. Unless stated otherwise, they depend at most on $n$, and we write
$A\lesssim B$ if $A\leq CB$ for such a constant $C$. Further dependencies are
stated at the beginning of the respective section or indicated by an index,
e.g., $C_\eps$ or $c_Q$. Constants never depend on the mass labels $m$, $\mu$,
$q$ or on the times $s$, $t$. Throughout the paper, $T>0$ denotes a fixed
positive time. The notation $\eps \ll 1$ means sufficiently small $\eps > 0$.
Integrals involving derivatives which do not exist are understood as
$+\infty$; e.g., $\int_{\{h>0\}}hh_{xx}^2\,dx:=+\infty$ if
$h\notin H^2_{\rm loc}(\{h>0\})$, and $\iint_{\{h>0\}}h^nh_{xxx}^2\,dxdt:=+\infty$
if $h_{xxx}\notin L^2_{\rm loc}(\{h>0\})$.

\subsection*{Structure of the paper}
In Section~\ref{sec-main} we state the main results, compare them with the
literature and describe the strategy of the proofs. In Section~\ref{sec-prelim} we introduce the energy and entropy structures, the
static profile estimates and the Lagrangian mass coordinates. In
Section~\ref{sec-pinning} we prove Theorem \ref{thm-pinning} and Corollary \ref{cor-energy} for finite-action
pairs of the continuity equation. In Section~\ref{sec-vw} we prove Theorem
\ref{thm-vanwet}: We derive a priori estimates for the approximate solutions
and pass to the limit (Section \ref{sec-vw-existence}), we show the
non-expansion of the support for $n\in[3,4)$ (Section \ref{sec-vw-dry}), and we
combine this with the non-shrinking of the support from
\cite[Theorem~4.1]{BerettaBertschDalPasso1995} (Section \ref{sec-vw-proof}). In
Section~\ref{sec-positivity_energy} we prove the non-rupture result Corollary
\ref{cor-positivity-energy}. The construction of the approximate solutions is
standard and is given in Appendix \ref{app-exist} for the convenience of the
reader.

\section{Main results} \label{sec-main} %

\subsection[Pinning for the continuity equation with finite action]{Pinning for the continuity equation with finite action}\label{sec-intro-pinning}

To formulate the underlying pinning principle, it is useful to separate the
transport structure from the constitutive relation of the thin-film
equation. Instead of only considering weak solutions
$h$ with finite dissipation we look for the more general class of
\emph{finite-action pairs} $(h,j)$ which solve \eqref{eq-maincont} with minimal
regularity conditions and finite action.
\begin{definition}[Finite-action pair] \label{def-admissible} %
  Let $n>0$, $T>0$ and let $h_0\in H^1(\R)$ with $h_0 \geq 0$. A pair
  $(h,j) \in L_{\rm loc}^1((0,T)\times \R)$ is called a \emph{finite-action pair}
  (for given $n$ and initial data $h_0$) if
  \begin{enumerate}
  \item \label{it-def-admissible3} 
    $h\geq0$ and $h\in C^0([0,T];L^1(\R))\cap L^\infty((0,T);H^1(\R))$,
  \item \label{it-def-admissible1}
    $\DS \iint_{\R \times [0,T]}(h\varphi_t+j\varphi_x)\ dxdt
    +\int_\R h_0\varphi(0,\cdot)\ dx \ = \ 0 \qquad \FA{\varphi\in
      C^\infty_c([0,T)\times\R)},$
  \item\label{it-def-admissible2} $\DS \sup_{t\in[0,T]}\int_\R h_x^2\ dx + \AA_n(h,j;0,T)  \ < \ \infty.$
  \end{enumerate}
\end{definition}
A finite-action pair is hence a solution of the continuity equation with bounded
surface energy and finite transport action. Our first main result shows that for
$n\geq3$ the transport, energy, and entropy structures are sufficient for
pinning. Instead of the entropy dissipation one can also assume a bound on the
slope of the profile where the film is thin, i.e., on the contact angles, which
may even diverge logarithmically as $h\to0$, or a H\"older bound. The
constitutive relation \eqref{const-rel} is not required. Furthermore, no
assumption on the structure or boundedness of the positivity set of the
initial data is needed.
\begin{theorem}[Pinning for finite-action pairs] \label{thm-pinning} %
  Let $n\geq3$ and let $(h,j)$ be a finite-action pair as in Definition
  \ref{def-admissible} with initial data $h_0$.
  Suppose that one of the following conditions holds: 
  \begin{enumerate}
  \item\label{it-pin-hoelder} %
    $\displaystyle\int_0^T [h(t)]^{\frac 1{\ang_n}}_{C^{0,\ang_n}(\R)}\,dt<\infty$,
  \quad where $\ang_n:=\max\big\{\tfrac12,\tfrac1{n-2}\big\}$,
\item \label{it-pin-slope} %
    $\DS\int_0^T\Big\|\frac{h_x(t)}{1+|\ln h(t)|}\Big\|_{L^\infty(\R)}\ dt<\infty$,
    \quad 
  \item \label{it-pin-entropy} %
    $\DS\int_0^T\int_{\{h(t)>0\}}h h_{xx}^2\ dxdt<\infty$.
  \end{enumerate}
  Then the support stays constant, i.e.
  \begin{equation}
    \spt h(t)= \spt h_0\quad \text{ for all }t\in [0,T].
  \end{equation}
\end{theorem}
In particular, the wet region can neither spread nor recede, two droplets with
disjoint supports cannot merge, and no dry region of positive length can appear
inside a droplet. The theorem does not exclude the appearance of isolated
touch-down points, which leave the support unchanged. 

\medskip

Condition \ref{it-pin-hoelder} for $n=3$ and $\ang_3=1$ is the
  time-integrated Lipschitz bound $\NNN{h_x}{L^1(L^\infty)}< \infty$, which
  implies the second condition. For $n\in(3,4)$ it relaxes to a H\"older
  condition with exponent $\ang_n=\frac1{n-2}<1$. Condition \ref{it-pin-slope}
  is a slope bound, relaxed by a logarithmic factor where the film is thin; in
particular, it allows for a logarithmic divergence of the slope at the contact
point. Condition \ref{it-pin-entropy} is the finiteness of the
  time-integrated entropy dissipation, cf.\ \eqref{entropy-diss}. By the
  Cauchy--Schwarz inequality,
  $|h(t,x)-h(t,y)|\leq(2\EE(h(t)))^{\frac12}|x-y|^{\frac12}$, and hence every
  finite-action pair satisfies
  \begin{align}\label{eq-hoelder-energy}
    \int_0^T[h(t)]_{C^{0,\frac 12}(\R)}^2\,dt \ %
    \leq \ 2 \int_0^T \EE(h(t)) \ dt \ %
    < \ \infty.
  \end{align}
  Since $\ang_n=\frac12$ for $n\geq4$, condition \ref{it-pin-hoelder}
    hence holds for every finite-action pair if $n\geq4$. This yields the
  following consequence.
  \begin{corollary}[Pinning for $n\geq4$] \label{cor-energy} %
  Let $n\geq4$ and let $(h,j)$ be a finite-action pair as in Definition
  \ref{def-admissible} with initial data $h_0$.
  Then $\spt h(t)=\spt h_0$ \FA{t\in[0,T]}.
\end{corollary}
The next remark shows that the ranges for $n$ in Theorem \ref{thm-pinning} and
Corollary \ref{cor-energy}, the H\"older exponent $\ang_n$ in condition
\ref{it-pin-hoelder} and, for $n=3$, the exponent of the logarithm in condition
\ref{it-pin-slope} are optimal.
\begin{remark}[Optimality] \label{rem-optimal} %
  We consider initial data $h_0$ with $\spt h_0=[0,1]$ which is smooth and
  positive in $(0,1)$ and satisfies for some $\bet>\frac12$ and $\gamma\in\R$,
  \begin{align}
    h_0(x) \ = \ x^\bet\big(1+|\ln x|\big)^\gamma \qquad
    \text{for $0 < x \ll 1$},
  \end{align}
  analogously with $x$ replaced by $1-x$. The rigid translation
  $h(t,x):=h_0(x-t)$ with flux $j:=h$ is a finite-action pair with moving
  support if its action is finite. Finite surface energy requires
  $\bet>\frac12$. Since $\frac{j^2}{h^n}=h^{2-n}$, finite action requires
  $\bet(n-2)<1$, or $\bet(n-2)=1$ and $\gamma(n-2)>1$.  
  \begin{enumerate}
  \item $n \in (0,3)$: Then $\bet=1$ and $\gamma=0$ yields a moving
    finite-action pair with bounded slope and finite entropy dissipation, since
    $h_{xx}=0$ near the contact points. In particular, the conditions
    \ref{it-pin-hoelder}--\ref{it-pin-entropy} of Theorem \ref{thm-pinning} for
    $n=3$, i.e., with $\ang_3=1$, hold.
  \item $n=3$: For $\bet=1$ and $\gamma>1$ we obtain a moving finite-action pair
    with $|h_x|\sim|\ln x|^\gamma$ at the contact points. All conditions
    \ref{it-pin-hoelder}--\ref{it-pin-entropy} of Theorem \ref{thm-pinning}
    fail, but only by logarithmic factors; for condition \ref{it-pin-slope} the
    exponent $\gamma>1$ is arbitrarily close to the critical value $1$.
      \item $n\in(3,4)$: For $\bet\in(\frac12,\frac1{n-2})$ and $\gamma=0$ we
    obtain a moving finite-action pair which is H\"older continuous with
    exponent $\bet$, but not with the exponent $\ang_n=\frac1{n-2}$.
  \item $n\geq4$: The conditions $\bet>\frac12$ and $\bet(n-2)\leq1$ are
    incompatible, so there is no moving example of this form, in accordance
    with Corollary \ref{cor-energy}.
  \end{enumerate}
\end{remark}

\subsection[Pinning of weak solutions]{Pinning of weak solutions}\label{sec-intro-vw}

The finite-action pairs considered in the previous section are not necessarily
solutions of the thin-film equation. In this section, we consider a solution of
the thin-film equation \eqref{tfe}, i.e., we assume that both \eqref{eq-maincont} and
\eqref{const-rel} hold.  This leads to the following notion of weak solution.
\begin{definition}[Weak solutions] \label{def-weak} Let $n>0$. A function
  $h$ is a weak solution of \eqref{tfe} with initial data $h_0$ if for all
  $T>0$ there is $j$ such that
  \begin{enumerate}
  \item \label{weak-form} $(h,j)$ is a finite-action pair on $(0,T)\times\R$
    with initial data $h_0$,
  \item \label{weak-const} $j$ satisfies the constitutive relation
    \eqref{const-rel},
  \item \label{weak-ene} $\DS \frac12\int_\R h_x(T)^2\,dx+\iint_{\{h>0\}}h^nh_{xxx}^2\,dxdt\ \le\ \frac12\int_\R h_{0,x}^2\,dx$.
  \end{enumerate}
\end{definition}
The weak continuity equation implies conservation of mass for all $t\geq0$, see
Lemma \ref{lem-quadratic-transport}. We note that in general, one cannot expect
uniqueness of such weak solutions, and the evolution of the support may depend
on the construction of the solution: For $n\in(0,3)$, \cite[Lemma~5.1,
Theorem~4.1(v)]{BerettaBertschDalPasso1995} show that the
same initial data allows for solutions with constant support as well as for
solutions with expanding support. One reason might be that this definition of
weak solutions does not prescribe an angle condition at the contact line.

\medskip

A classical way to construct weak solutions is to approximate them by
\emph{positive} solutions $h_\eps$ of a regularized equation with positive
initial data $h_{0,\eps}\to h_0$, see, e.g.,
\cite{BerettaBertschDalPasso1995,BernisFriedman1990,BertozziPugh1996}. From the
physical perspective such an approximation can be explained as a limit where the
substrate is wetted with a very thin layer of height $\eps$ which tends to zero
in our macroscopic description.
\begin{definition}[Vanishing-wetting solution] \label{def-vw}%
  Let $n > 0$. Fix $L>0$ and let $I := (-L,L)$. Let $h_0\in H^1(I)$ with $h_0 \geq 0$ and
  $\Ome_0:=\{h_0>0\} \CUS I$. Suppose that for a sequence $\eps\to0$ the following holds:
  \begin{enumerate}
  \item There are smooth strictly positive solutions $h_\eps$ with initial data
    $h_{0,\eps} \in C^\infty(\OL I)$ of
  \begin{align}\label{eq-pde-eps-intro}
    \begin{TC}
        \p_t h_\eps+j_{\eps,x} \ = \ 0,
    \qquad
    j_\eps \ := \ f_\eps(h_\eps)h_{\eps,xxx} \qquad\qquad
    &\text{in }(0,\infty)\times I, \\
  \label{eq-eps-bound-intro}
  h_{\eps,x} \ = \ 0,
  \qquad\qquad \ \ 
  j_\eps \ = \ 0,
  &  \text{on }(0,\infty)\times\p I,
    \end{TC}
  \end{align}
  where
  \begin{equation}\label{eq-mob-intro}
    f_\eps(h):= \frac{h^{n+4}}{\eps^2h^n+h^4} \to h^n \quad \text{ locally uniformly on }(0,\infty)\text{ as }\eps\to 0.
  \end{equation}
  \item $\DS h_{0,\eps}\geq \eps, \ %
    h_{0,\eps} = \eps \ \text{on $I\setminus\Ome_0$}, \ %
    h_{0,\eps} \to h_0 \ \text{in $H^1(I)$}$,
  \item $h_\eps\to h$ locally uniformly in $[0,\infty)\times\OL I$ for some
      $h\in C^0([0,\infty)\times\OL I)$.
  \end{enumerate}
  Then $h$ is called a \emph{vanishing-wetting
    solution}.
\end{definition}
We show that vanishing-wetting solutions have constant support for $n\geq3$. For
this class of solutions we do not need to assume one of the conditions
\ref{it-pin-hoelder}--\ref{it-pin-entropy} of Theorem \ref{thm-pinning}.
\begin{theorem}[Pinning for vanishing-wetting solutions] \label{thm-vanwet} Let
  $n\geq3$ and suppose that $h_0\in H^1(I)$ with $h_0 \geq 0$ and
  $\spt h_0\Subset I$. Then there exists a vanishing-wetting solution $h$ with
  initial data $h_0$.  Every vanishing-wetting solution $h$ with initial data
  $h_0$ has the following properties.
\begin{enumerate}
  \item\label{it-thm-vanwet-weak} %
    The extension of $h$ by zero to $[0,\infty)\times\R$ is a weak solution of
    \eqref{tfe} in the sense of Definition \ref{def-weak} with initial data
    $h_0$ extended by zero.
  \item\label{it-thm-vanwet1b} %
    $\DS \int_J h(t,x)\,dx \ = \ \int_J h_0(x)\,dx$ \qquad\qquad %
    \FA{t \geq 0} and any connected component $J$ of $\spt h_0$.
  \item\label{it-thm-vanwet1} %
    $\DS \spt h(t) \ = \ \spt h_0$ \qquad\qquad \FA{t \geq 0}.
\end{enumerate}
\end{theorem}
No assumption on the structure of the positivity set $\Omega_0$ is needed. In
particular, if $\Omega_0$ consists of several droplets with disjoint closures,
then these droplets do not spread, recede or merge, and they do not exchange
mass. Furthermore, we do not need any assumption on the behavior of $h_0$ near
the contact points besides $h_0\in H^1(I)$; in particular the contact angles of
$h_0$ can be zero, finite or infinite.

\medskip

For general weak solutions, Theorem \ref{thm-pinning} and Corollary
\ref{cor-energy} yield the following result.
\begin{corollary}[Pinning for weak solutions]\label{cor-weak}
  Let $h$ be a weak solution of \eqref{tfe} in the sense of Definition
  \ref{def-weak}. Suppose that either
   \begin{enumerate}
   \item $\DS n\geq3$ and for every $T>0$ one of the conditions
     \ref{it-pin-hoelder}--\ref{it-pin-entropy} of Theorem \ref{thm-pinning} holds, or
   \item $\DS n\geq 4$.
   \end{enumerate}
  Then the support stays constant, i.e.
  \begin{align}
      \spt h(t)=\spt h_0 \qquad \FA{t\geq 0}.
  \end{align}
\end{corollary}
\begin{proof}
  Every weak solution defines a finite-action pair $(h,j)$ with $j$ given by
  \eqref{const-rel}. The assertion then follows from Theorem \ref{thm-pinning} and
  Corollary \ref{cor-energy}.
\end{proof}
The corollary applies to all weak solutions in the sense of Definition
  \ref{def-weak}, independently of their construction. For $n\geq4$, it was
  known that the support of general weak solutions cannot expand and the support
  cannot shrink for limits of positive approximations \cite[Theorem~4.1,
  4.2]{BerettaBertschDalPasso1995}. Here both directions follow from the same
  argument, since the time-reversed pair is again a finite-action pair.  For
  $n\in[3,4)$ we additionally need one of the conditions
  \ref{it-pin-hoelder}--\ref{it-pin-entropy} of Theorem \ref{thm-pinning}. It is
  an open question whether such an assumption is necessary for solutions of
  \eqref{tfe}; by Remark \ref{rem-optimal} it cannot be removed without using
  the constitutive relation.

\medskip

By Theorem \ref{thm-vanwet}\ref{it-thm-vanwet-weak}, vanishing-wetting solutions
are weak solutions of \eqref{tfe} on $\R$. For $n\in[3,4)$ it is open whether
they satisfy one of the conditions \ref{it-pin-hoelder}--\ref{it-pin-entropy} of
Theorem \ref{thm-pinning} in which case pinning would follow directly from
Corollary \ref{cor-weak}. We expect that for $n\in[3,4)$ the entropy dissipation
of vanishing-wetting solutions is finite for almost every time. Since the global
entropy of the approximate solutions diverges as $\eps\to0$, a bound for the
limit cannot be read off directly; one would need to control the transport of
entropy through the precursor layer.

\medskip

The examples in Remark \ref{rem-optimal} are finite-action pairs which
  do not satisfy the constitutive relation \eqref{const-rel}.  In the next
  remark we discuss a travelling solution for \eqref{tfe} with $n=3$: It is a
  pointwise solution of the thin--film equation and has a moving contact point.
  However, its energy dissipation (and hence its action) is infinite, so that it
  is not a weak solution in the sense of Definition \ref{def-weak}. Since this
  divergence is only logarithmic, it is a borderline case for Corollary
  \ref{cor-weak}.
\begin{remark}[Critical traveling wave for $n=3$] \label{rem-tw}%
  Let
  \begin{align}
     h(t,x) \ = \ U(x-Vt)
  \end{align}
  be a traveling-wave solution of \eqref{tfe} for $n=3$ with $U=0$ on
  $(-\infty,0]$ and $U>0$ on $(0,\infty)$, i.e., the contact point $x=Vt$ moves
  with velocity $V \in \R$. After one integration, and assuming vanishing flux
  at the contact point, the profile formally satisfies $U^2 U''' = V$.  This
  formally yields
  \begin{align}
    U(x) \ = \ (3V)^{\frac13}x|\ln x|^{\frac13}\big(1+o(1)\big) \
    = \ c_V\,m^{\frac12}|\ln m|^{\frac16} \big(1+o(1)\big)
    \qquad \text{as $x\downarrow0$},
  \end{align}
  where $m=\int_0^xU\,dy$ are the corresponding mass coordinates.  Positivity of
  the profile requires $V>0$, i.e., the contact line recedes, see, e.g.,
  \cite{KnuepferVelazquez2025}.  We have as $x\downarrow0$ and with $c_1,c_2>0$,
  \begin{align}
    UU_{xx}^2 \ = \ \frac{c_1}{x|\ln x|}\big(1+o(1)\big), \qquad
    U^3U_{xxx}^2 \ = \ \frac{V^2}{U} \ = \ \frac{c_2}{x|\ln x|^{1/3}}\big(1+o(1)\big)
  \end{align}
  Hence, the entropy dissipation and the action (as well as the energy
  dissipation) are both infinite. However, both diverge only logarithmically:
  the corresponding integrals over $(x,\frac12)$ grow like $\ln|\ln x|$ and
  $|\ln x|^{\frac23}$, respectively. Since, in mass coordinates, the profile
    has the same form as the bound in Proposition
    \ref{prp-staticII}\ref{eq-static-estimate}, this estimate is critical for
    receding contact lines at $n=3$.
  \end{remark}

\medskip

As a consequence of Theorem
\ref{thm-vanwet}\ref{it-thm-vanwet1}, we can exclude rupture at certain interior
points if the initial energy is not too large. Note that among all profiles
with given support $[a,b]$ and given mass $M$ the surface energy is minimized
by the parabolic profile
\begin{align}
  h_*(x) \ = \ \frac{6M}{(b-a)^3}(x-a)(b-x) \quad\text{for }x\in [a,b], \qquad
  \EE_{{\rm min}} \ = \ \frac{6M^2}{(b-a)^3}.
\end{align}
For simplicity, we only consider
the case of one wet component.
\begin{corollary}[Non-rupture for vanishing-wetting solutions]\label{cor-positivity-energy}
  Let $n\geq3$ and let $h_0\in H^1(I)$ be nonnegative with
  $\Omega_0:=\{h_0>0\}= (a,b)\Subset I$ and mass $M:=\int_{\Omega_0} h_0\, dx$.
  Let $h$ be a vanishing-wetting solution with initial data $h_0$. If
  $d\in(0,\frac{b-a}2]$ satisfies
  \begin{equation}\label{eq-energy-barrier-interval}
    \EE(h_0) \ < \ \frac{6M^2}{d^3+(b-a-d)^3},
  \end{equation}
  then $h(t,x)>0$ for all $t\geq0$ and $x\in[a+d,b-d]$.
\end{corollary}
The corollary is of interest and new for $n\in[3,\frac72)$. The result does not
yield non-rupture of the profile \emph{for all} $x\in (a,b)$, since for
$d\to0$ the right hand side of \eqref{eq-energy-barrier-interval} converges to
$\EE_{\rm min}$, so that the condition is void, even for the minimum-energy
profile $h_*$. A pointwise version of the corollary is given in Proposition
\ref{prp-nonrupture}.

\subsection[Previous results]{Previous results}\label{sec-intro-comparison}
We relate our results to the existing literature. The mathematical theory of
\eqref{tfe} includes existence of nonnegative weak solutions, entropy
estimates, and finite-speed propagation results; see, e.g.,
\cite{BerettaBertschDalPasso1995,Bernis1996,BernisFriedman1990,BertozziPugh1996,DalPassoGarckeGrun1998},
\cite{Grun2003,Grun2004CPDE} and the survey \cite{Bertozzi1998}; for related
thin-film equations with additional second-order terms we refer to
\cite{BertozziPugh1994,BertozziPugh1998,BertozziPugh2000}. For $n<3$,
spreading self-similar solutions and moving interfaces are part of the
classical thin-film theory, while source-type solutions of this kind disappear
at the threshold $n=3$; see, e.g.,
\cite{BernisFerreira1999,BernisPeletierWilliams1992,FerreiraBernis1997} and
\cite{BernisSingular1996} for the corresponding singular boundary value
problems. Similarly, there are no traveling waves with advancing front for
$n\geq3$, see the discussion in \cite{Bertozzi1998,BertozziPugh1996}. For zero
contact angle and $n<3$, a well-posedness and regularity theory for classical
solutions has been developed in
\cite{GiacomelliGnannKnuepferOtto2014,GiacomelliGnannOtto2013,GnannWisse2025};
for $n\in(\frac32,3)$ these solutions are not smooth at the contact line.

\medskip

The construction of weak solutions by strictly positive approximations goes
back to Bernis and Friedman~\cite{BernisFriedman1990} and was further developed
by Beretta, Bertsch, and Dal Passo~\cite{BerettaBertschDalPasso1995} and by
Bertozzi and Pugh \cite{BertozziPugh1996}. The regularization \eqref{eq-mob-intro} of the mobility
together with a lifting of the initial data goes back to
\cite[Section~6]{BernisFriedman1990}: Since $f_\eps(h)\leq\eps^{-2}h^4$, the
approximate solutions stay strictly positive, cf.
\cite[Theorem~4.1]{BernisFriedman1990} and
\cite[Theorem~3.1]{BertozziPugh1996}. Beretta, Bertsch, and Dal Passo
\cite{BerettaBertschDalPasso1995} use the same approximation: The mobility $f_\eps$ coincides with the
regularization in \cite[(1.6)]{BerettaBertschDalPasso1995} with $\eps$
replaced by $\eps^2$, and the initial data in Definition
\ref{def-vw} satisfy \cite[(1.7)]{BerettaBertschDalPasso1995}. Hence,
vanishing-wetting solutions are solutions in the sense of
\cite[(1.13)]{BerettaBertschDalPasso1995}, and the known results for limits of
positive approximations apply to them.

\medskip

For solutions in the sense of \cite{BerettaBertschDalPasso1995} and hence for
vanishing-wetting solutions, the following is known, see
\cite[Theorem~4.1]{BerettaBertschDalPasso1995}:
\begin{itemize}
\item $n\geq\frac32$: Nondecreasing support $\spt h_0\subset\spt h(t)$.
\item $n\geq2$: $h_0(x) > 0$ implies $h(t,x)>0$ for a.e. $t\geq0$.
\item $n\geq\frac72$: $h_0(x) > 0$ implies $h(t,x)>0$ for all $t\geq 0$.
\item $n\geq4$: The support is constant, $\spt h(t)=\spt h_0$ for all $t\geq0$.
\item $n \in (0,3)$: If the initial data are lifted suitably, the solutions
  become positive on all of $I$ after a finite time, i.e., the support expands.
\end{itemize}
Bernis and Friedman obtained some of these properties for smaller ranges of $n$,
see \cite[p.~178]{BerettaBertschDalPasso1995}; in particular, they showed that
for $n\geq4$ strictly positive initial data lead to strictly positive solutions
\cite{BernisFriedman1990}. For strictly positive initial data, we also refer to
\cite[Theorem~6.1.1]{BertozziBrennerDupontKadanoff1994}.  For $n\geq4$, Beretta,
Bertsch, and Dal Passo also showed that the support of every weak solution
cannot expand \cite[Theorem~4.2]{BerettaBertschDalPasso1995}. For $n<3$ weak
solutions whose support eventually fills the whole domain have been constructed
in \cite{BerettaBertschDalPasso1995,BertozziPugh1996}, and it is noted in
\cite{BertozziPugh1994} that these techniques fail for $n\geq3$. Besides
\cite[p.~179]{BerettaBertschDalPasso1995}, the conjecture that $n=3$ is the
critical exponent for the expansion of the support is stated in
\cite[Section~7]{BertozziPugh1996}, the survey \cite{Bertozzi1998},
\cite[p.~993]{Grun2003}, \cite[p.~256]{Grun2004} and, more recently, in
\cite{CornalbaFischerMaringova2025} and
\cite[Conjecture~3.1]{KnuepferVelazquez2025}. In \cite{KnuepferVelazquez2025} it
is shown that the support is constant for sufficiently regular solutions with
$n\geq3$ under growth conditions on $h$ and $h_t$ at the contact point”
  (Theorem 3.2). Recently, Taranets and Chugunova
  \cite{TaranetsChugunova2026} showed that the contact points are fixed for
  $n\geq3$ if the dissipation near the contact points is controlled, under a
  structural assumption on the profile near the contact points (monotone
  profiles with a two-sided bound on $hh_{xx}/h_x^2$); in particular, this
  covers slopes which are bounded uniformly in time.  Theorem \ref{thm-pinning}
  requires no such structural assumption.

\medskip

The new statement in Theorem \ref{thm-vanwet} with respect to the previous
results is that the support does not expand for $n\in[3,4)$.  This proves the
conjecture in \cite[p.~179]{BerettaBertschDalPasso1995} for the
approximation in Definition \ref{def-vw}. By the last item above, the support
expands for $n<3$ if the initial data are lifted suitably; in this sense the
range $n\geq3$ cannot be improved.

\medskip

Theorem \ref{thm-vanwet} shows that for $n\geq3$ the contact line of
vanishing-wetting solutions is pinned, while the contact angle is not
prescribed. The dynamics of droplets with pinned contact line, in particular
the evolution of the contact angle, have been analysed formally in
\cite{EggersFontelos2025}; for $n=3$ they find that the contact angle changes
only at an exponentially small rate for short times, and that the problem with
prescribed contact angle is ill-posed. Regularizations of the contact line by a
prewetted layer or by a cut-off of the van der Waals interactions have been
studied on the level of traveling waves and of weak solutions in
\cite{BerettaHulshofPeletier1996,BertozziPugh1994}, and a contact-line
condition modelling friction at the contact line in
\cite{ChiricottoGiacomelli2017}.

\medskip

For $n=3$, Theorem \ref{thm-vanwet} is consistent with the asymptotic analysis
of droplet spreading with a precursor layer of height $\eps$ or with slip length
$\eps$. In these models the contact line moves with a speed of order
$|\ln\eps|^{-1}$, which vanishes in the limit $\eps\to0$; see
\cite{BonnEtAl2009,DelgadinoMellet2021,GiacomelliOtto2002,KnuepferVelazquez2025}. Our
proof shows that for the precursor model the mass labels at a fixed mass
distance from the precursor are displaced into the dry region by at most
$C|\ln\eps|^{-\frac16}$ within a fixed time, see Remark \ref{rem-vw-dry}. We
also note that Theorem \ref{thm-vanwet} does not contradict the existence of
solutions with receding support for $n=3$ in \cite{KnuepferVelazquez2025}: The
formal analysis in \cite{KnuepferVelazquez2025} shows that in the limit of
vanishing slip one obtains solutions with receding support, logarithmically
singular profile $h\sim x|\ln x|^{\frac13}$ and infinite contact angle if the
microscopic contact angle diverges with the slip length, while for bounded
microscopic contact angles the contact line moves only on the time scale
  $|\ln\eps|$; see also
  \cite{DelgadinoMellet2021,GiacomelliGnannOtto2016,GiacomelliOtto2002} for
  the relation to Tanner's law.  The receding solutions are thus obtained by a
different limit procedure, and they have infinite energy dissipation near the
contact point.

\medskip

The work closest to ours is the analysis of Delgadino and Mellet
\cite{DelgadinoMellet2021} of the slip regularization with mobility
$h^3+\eps^{3-s}h^s$, $s\in(0,3)$, and zero contact angle. They consider times
of order $|\ln\eps|$, on which the contact line moves with finite speed in the
limit $\eps\to0$, and show that the apparent support is nondecreasing and
spreads at least with the speed given by Tanner's law
\cite[Theorems~1.5 and~1.11]{DelgadinoMellet2021}. As in our proof, the energy
and the entropy dissipation are the essential ingredients, and the regularized
region has to be accounted for on the scale $|\ln\eps|$: In
\cite{DelgadinoMellet2021} the apparent support is defined as $B(h/\eps)/|\ln\eps|$
for a suitable function $B$, which tends to $1$ on the wet region and to $0$
in the slip region. The arguments are, however, different:
\cite{DelgadinoMellet2021} work in Eulerian coordinates and derive an
evolution inequality for the apparent support, which yields lower bounds for
the spreading. Our Lagrangian argument yields an upper bound for the motion of
the contact line, i.e., pinning on time scales of order one, which is
consistent with spreading on the time scale $|\ln\eps|$. We expect that our
method also applies to the slip regularization on time scales of order one;
this is not pursued here.

\medskip

Theorems \ref{thm-pinning} and \ref{thm-vanwet} do not require any flatness of
the initial data near the contact points. This is in contrast to the
waiting-time phenomenon for $n<3$, where the support does not expand locally for
a positivetime provided $h_0$ is sufficiently flat near the contact point
  \cite{DalPassoGiacomelliGrun2001,Grun2004}; see
  \cite{Fischer2014,Fischer2016,DeNittiFischer2022} for upper bounds on waiting
  times and sharp criteria.

\medskip

Concerning rupture, for $n \geq \frac 72$ it is known that droplets cannot rupture
\cite[Theorem~4.1(iii)]{BerettaBertschDalPasso1995}, i.e., positivity of the
solution in $\Omega_0$ is preserved for all times. Recently, King and Bowen
\cite{KingBowen2025} numerically predicted that rupture can occur for $n<2$.
Corollary \ref{cor-positivity-energy} yields non-rupture at interior points
in the intermediate range $n\in[3,\frac72)$ under a condition on the initial energy.

\subsection[Idea of the proofs]{Idea of the proofs}\label{sec-strategy}
In the proofs, we do not use localized entropy and energy estimates. Instead, we
use Lagrangian (mass) coordinates: We write $X(t,m)$ for the position of the
mass label $m$.  In these coordinates, the transport action takes the form
\begin{align}
  \AA(h,j;0,T) \ = \ \iint X_t^2h^{1-n}\,dmdt. 
\end{align}
If the contact point carrying the mass label $m=0$ moves by a distance
$R$ between the times $s$ and $t$, then all sufficiently small mass labels
are displaced by at least $\frac R2$ in the same direction, and the Cauchy--Schwarz inequality yields
\begin{align}\label{eq-intro-cs}
  \frac{R^2}4 \ %
  \leq \ \int_s^t\frac{X_t(r,m)^2}{h(r,X(r,m))^{n-1}}\ dr \ %
  \int_s^th(r,X(r,m))^{n-1}\ dr.
\end{align}
The second factor on the right-hand side of \eqref{eq-intro-cs} is controlled by static estimates for the profile near the
contact point (Proposition \ref{prp-staticII}). The entropy dissipation yields the estimate
\begin{align} \label{entro-height} %
  h(X(m)) \ %
  \lesssim  \ \Big( \int hh_{xx}^2\,dx \Big)^{\frac16}m^{\frac12}|\ln m|^{\frac16}. 
\end{align}
Dividing \eqref{eq-intro-cs} by this factor and integrating in $m$, the
action is bounded below by
\begin{align}
  \AA \ \gtrsim \ R^2\int_0^{1/2}m^{-\frac{n-1}2}|\ln m|^{-\frac{n-1}6}\,dm.
\end{align}
This integral diverges if and only if $n\geq3$ with a logarithmic divergence for
$n = 3$. We note that the energy only yields the weaker estimate
$h(X(m))\lesssim m^{\frac 13}$, for which the corresponding integral diverges if
and only if $n\geq4$. In fact, a corresponding height bound to
\eqref{entro-height} can also be derived from a bound on the slope near the
contact point or Hölder regularity of the profile which leads to the other
conditions in Theorem \ref{thm-pinning}. For the vanishing-wetting
approximations the entropy is not bounded uniformly in $\eps$, since the
precursor layer carries an entropy of order $\eps^{3-n}$, respectively
$|\ln\eps|$ for $n=3$. The above argument still applies if it is carried out for
the wet mass labels next to the precursor on all mass scales between $\eps$ and
$1$: For $n=3$ this gains a factor $|\ln\eps|^{\frac23}$, while the entropy of
the precursor only costs a factor $|\ln\eps|^{\frac13}$.

\section{Preliminaries and profile estimates}\label{sec-prelim} 
In this section, we introduce some notation and preliminary results needed throughout the paper. In addition, we derive some estimates on the profile in physical and Lagrangian coordinates. All constants in this section depend at most on $n$.

\subsection{Energy and entropy}
For $J\subset\R$, open, and a nonnegative function $h$ on $J$ we define
\begin{align} \label{not-1} %
  \MM_J(h) \ &:= \ \int_J h\ dx
  \qquad &&\text{(mass)},\\
  \EE_J(h) \ &:= \ \frac 12\int_J h_x^2\ dx
  \qquad &&\text{(surface energy)},\\
  \DD_J(h) \ &:= \ \int_{J\cap\{h>0\}} h^nh_{xxx}^2\ dx
  \qquad &&\text{(energy dissipation)},
\end{align}
whenever the integrals are defined. For $n\geq3$ we also define
\begin{align} \label{not-2} %
  G_n(s) \ &:= \
  \begin{cases}
    \dfrac{s^{3-n}}{(n-2)(n-3)}, & n>3,\\
    -\ln s, & n=3,
  \end{cases}\\
  \HH_J(h) \ &:= \ \int_{J\cap\{h>0\}}G_n(h)\ dx
  \qquad&&\text{(entropy)},\\
  \KK_J(h) \ &:= \ \int_{J\cap\{h>0\}} h h_{xx}^2\ dx
  \qquad &&\text{(entropy dissipation)},
\end{align}
where, by our convention, $\KK(h)=+\infty$ if $h\notin H^2_{\rm loc}(\{h>0\})$. We use the
convention $G_n(0)=+\infty$; in both cases $G_n''(s)=s^{1-n}$. If $h$ is clear
from the context, we also write $\MM_J$, $\EE_J$, $\DD_J$, $\HH_J$, $\KK_J$. If $J$ is the
whole domain, i.e., $J=\R$ or $J=I$, we drop the index and write e.g.\ $\MM(h)$. The total mass of
the profile under consideration is usually denoted by $M$.

\medskip

The surface energy and entropy provide the two basic dissipation structures of
the equation.
\begin{lemma}[Dissipation identities]  \label{lem-formal-identities} %
  Let $n\geq3$ and let $h\in C^\infty([0,T]\times\OL I)$ be a strictly
  positive solution of \eqref{tfe} on $(0,T)\times I$ with $h_x=0$ and
  $h^nh_{xxx}=0$ on $(0,T)\times\p I$. Then
  \begin{align}
    \frac d{dt}\EE(h)    \ = \    -\DD(h),    \qquad %
     \frac d{dt}\HH(h) \ = \ -\KK(h).
  \end{align}
\end{lemma}
\begin{proof}
  Integration by parts gives
  \begin{align}
    \frac d{dt}\EE(h)
    &\ = \ \int_I h_xh_{xt}\ dx
      \ = \ -\int_I h_{xx}h_t\ dx
      \ = \ \int_I h_{xx}(h^nh_{xxx})_x\ dx
      \ = \ -\DD(h), \\
    \frac d{dt}\HH(h)
    &\ = \ -\int_I G_n'(h)(h^nh_{xxx})_x\ dx
      \ = \ \int_I h h_xh_{xxx}\ dx
      \ = \ -\KK(h)-\int_I h_x^2h_{xx}\ dx
      \ = \ -\KK(h),
  \end{align}
  where we have used $G_n''(h)=h^{1-n}$ and $h_x^2h_{xx}=\frac 13(h_x^3)_x$.
  All boundary terms vanish: The boundary terms in the first line are
  $[h_xh_t]_{\p I}$ and $[h_{xx}h^nh_{xxx}]_{\p I}$, and the boundary terms in
  the second line are $[G_n'(h)h^nh_{xxx}]_{\p I}$, $[hh_xh_{xx}]_{\p I}$ and
  $\frac13[h_x^3]_{\p I}$.
\end{proof}

We collect some basic properties of finite-action pairs.
\begin{lemma}[Basic properties of finite-action pairs] \label{lem-quadratic-transport} %
  Let $(h,j)$ be a finite-action pair. Then
  \begin{enumerate}
  \item \label{eq-fap-regularity} %
    $h(t)\in H^1(\R)$ for every $t\in[0,T]$ with
    $\sup_t\|h_x(t)\|_{L^2(\R)}<\infty$, $h\in C_b^0([0,T]\times\R)$, and
    $j\in L^2((0,T)\times\R)$.
  \item \label{eq-weak-ext} %
    The weak formulation in Definition
      \ref{def-admissible}\ref{it-def-admissible1} holds for all
      $\varphi\in C_b^1([0,T)\times\R)$ with $\varphi=0$ for $t$ near $T$ and
      $\spt\varphi_x$ compact.
  \item \label{eq-mass-conservation} %
    $\MM(h(t)) \ = \ \MM(h_0)$ \FA{t\in[0,T]}.
  \item \label{eq-uniform-height} %
    $\DS \NIL{h}{(0,T)\times \R} \ \lesssim \ \sup_{t\in[0,T]}\EE(h(t))^{\frac 13}\MM(h_0)^{\frac 13}$.
  \end{enumerate}
\end{lemma}
\begin{proof}
  \textit{(i):} Since $h\in C^0([0,T];L^1(\R))$ and
  $\sup_t\|h_x(t)\|_{L^2(\R)}<\infty$, by weak lower semicontinuity
  $h(t)\in H^1(\R)$ with the same bound for every $t\in[0,T]$. By the
  Gagliardo--Nirenberg inequality
  \begin{align} \label{interpol} %
    \|f\|_{L^\infty(\R)} \ \lesssim \ \|f_x\|^{\frac{2}{3}}_{L^2(\R)}\|f\|^{\frac 13}_{L^1(\R)},
  \end{align}
  applied to $f=h(t)$, the function $h$ is bounded. Applied to $f=h(t)-h(s)$,
  it shows $h\in C^0([0,T];C^0_b(\R))$, and since $h(t)$ is
  $\frac12$-Hölder continuous uniformly in $t$, $h$ is continuous on
  $[0,T]\times\R$. With $j^2\leq\NI{h}^n\frac{j^2}{h^n}$ and the finiteness
  of the action we then also have $j\in L^2((0,T)\times\R)$.

  \medskip

  \textit{\ref{eq-weak-ext}:} We test the weak formulation in Definition
  \ref{def-admissible}\ref{it-def-admissible1} with $\varphi\eta_R$, where
  $\eta_R :=\eta(\frac \cdot R)$ for some $\eta\in C_c^\infty(\R)$ with
  $0\leq\eta\leq1$ and $\eta=1$ on $[-1,1]$. Since
  $\NP{\eta_R'}{2}=R^{-\frac12}\NP{\eta'}{2}$ and $j\in L^2$ by (i), the term
  with $j\varphi\eta_R'$ vanishes in the limit $R\to\infty$, and the other
  terms converge by dominated convergence, since $h\in C^0([0,T];L^1(\R))$ and
  $\varphi_x$ has compact support.

  \medskip

  \textit{\ref{eq-mass-conservation}:} By \ref{eq-weak-ext} with
  $\varphi(t,x)=\chi(t)$ for $\chi\in C_c^\infty([0,T))$ we obtain
  $\int_0^T\chi'(t)\MM(h(t))\,dt+\chi(0)\MM(h_0)=0$ for all $\chi$, and
  \ref{eq-mass-conservation} follows from the du Bois-Reymond lemma.

  \medskip

  \textit{(iv):} This follows from (ii) and \eqref{interpol}.
\end{proof}
For a weak solution we can replace $\sup_t\EE(h(t))$ on the right hand side of
(iii) by $\EE(h_0)$.

\begin{remark}[Gradient-flow structure] %
  Formally, \eqref{tfe} is the gradient flow of the surface energy $\EE$ with
  respect to the mobility $f(h)=h^n$: Since $\frac{\delta \EE}{\delta h}=-h_{xx}$,
  we have $h_t=\p_x\big(f(h)\p_x\frac{\delta \EE}{\delta h}\big)$, and the
  corresponding transport cost is the action \eqref{eq-def-action}. For $f(h)=h$
  this is the quadratic Wasserstein structure, and for concave mobilities it
  leads to the generalized Wasserstein distances of
  \cite{DolbeaultNazaretSavare2009}. For $n>1$, however, the density
  $j^2/h^n$ is not jointly convex in $(h,j)$, and these results do not apply.
  We therefore use the action only as an a priori quantity and not as a
  metric. Minimizing-movement schemes based on this structure have been used
  for related thin-film equations in \cite{GladbachJansenLienstromberg2023}.
\end{remark}

\subsection{Static profile estimates} \label{sec-static}

In this section, we estimate the height and slope of the profile in particular in
terms of the entropy dissipation.  The estimates below concern a single spatial
profile and do not use the evolution equation. Throughout this subsection we consider
\begin{align} \label{h-static}
    h\in H^1(\R),\quad h \geq 0,\qquad
    \text{$J=(a,b)$ is a connected component of $\{h>0\}$},
\end{align}
where $-\infty\leq a<b\leq\infty$. Recall the convention
$\KK(h)=+\infty$ if $h\notin H^2_{\rm loc}(\{h>0\})$; all estimates in terms of
$\KK$ are trivially true if $\KK(h)=\infty$. Since $h\in H^1(\R)$ is
continuous and $h(x)\to0$ as $|x|\to\infty$, we have $h(x)\to0$ as $x\to a$
and as $x\to b$, and $\NIL{h}{J}$ is attained in $J$. In particular, for every
$y_*\in J$ the point $x_*:=\sup\{x\in(a,y_*):h(x)=\frac12h(y_*)\}$ is
well defined, and $h(x_*)=\frac12h(y_*)$ and $h\geq\frac12h(y_*)$ on
$[x_*,y_*]$.

\medskip 

The first lemma we prove contains a pointwise estimate of the slope. We note
that the boundedness of $h$ is crucial in the lemma below: For the unbounded
profile $h=Qx$ with $Q \gg 1$ we have $h_x = Q \gg 1$ but $\KK_J = 0$. The
estimate tells us how quickly the profile can bend towards the contact point.
\begin{lemma}[Slope estimate]\label{lem-slope} \text{} %
  \begin{enumerate}
  \item Let $x_*<y_*$ with $h>0$ on $[x_*,y_*]$
    and such that that $h_x = 0$ for at least one point in $[x_*,y_*]$. Then
    \begin{align}\label{eq-slope-local}
      \NIL{h_x}{[x_*,y_*]}^3
      \ \leq \ \frac94\KK_{(x_*,y_*)}(h)
      \ln\frac{\max_{[x_*,y_*]}h}{\min_{[x_*,y_*]}h}.
    \end{align}
  \item Suppose that \eqref{h-static} holds. Then
    \begin{align}
          \label{eq-slope} %
    |h_x(x)|^3 \ \leq \ \frac94\KK_J(h) \ln\frac{\NIL{h}{J}}{h(x)}  \qquad\qquad \FA{x\in J.}
    \end{align}
  \end{enumerate}
\end{lemma}
\begin{proof}
  \textit{(i):} %
  We can assume without loss of generality that $h_x > 0$ on $(x_*,y_*)$ and
  $h_x(y_*) = 0$. Otherwise, the claim follows separately for every component
  where $h$ is strictly monotone and by reflection. With $p_* \ := \ h(x_*)$ and
  $q_* \ := \ h(y_*)$ we then have the coordinate transformation
  \begin{align}
      h :  [x_*,y_*] \to [p_*,q_*], \qquad  x \ \mapsto  \ q := h(x)
  \end{align}
With $s(q):=h_x(x) = \frac{dq}{dx}$, one has
  $\frac d{dx}=s\frac d{dq}$, $dx= \frac 1s  dq$, and $h_{xx}=ss_q$. Hence
  \begin{align}
    \KK_{(x_*,y_*)}(h)
    \ = \
    \int_{x_*}^{y_*} h h_{xx}^2 \ dx
    \ = \
    \int_{p_*}^{q_*}qss_q^2\ dq
    \ = \
    \frac49
    \int_{p_*}^{q_*}
    q\left((s^{\frac32})_q\right)^2\ dq.
  \end{align}
  Since $s(q_*)=0$, Cauchy--Schwarz gives, for every $q\in[p_*,q_*]$,
  \begin{align}
    |s(q)|^{\frac32} \ %
    = \ \int_{q_*}^q (s^{\frac 32})_q \ dq \ %
    \leq \ \left( \frac94\KK_{(x_*,y_*)}(h) \ln\frac{q_*}{q} \right)^{\frac12} \ %
    \leq \ \left( \frac94\KK_{(x_*,y_*)}(h) \ln\frac{q_*}{p_*} \right)^{\frac12}.
  \end{align}
  Taking the supremum over $q\in[p_*,q_*]$ yields \eqref{eq-slope-local}, since
  $p_* = \min_{[x_*,y_*]}h$, $q_* = \max_{[x_*,y_*]}h$.

  \medskip

  \textit{(ii):} %
  Fix $x\in J$. If $h_x(x)=0$, there is nothing to prove. Otherwise, let
  $(x_*,y_*)\subset J$ be the maximal monotonicity interval containing $x$ in
  the direction where $h$ increases, terminating at a point where $h_x=0$ (which
  exists, since $h\to0$ at both ends of $J$).  Applying \eqref{eq-slope-local} gives
  \begin{align}
    |h_x(x)|
    \ \leq \ \Big( \frac94\KK_{(x_*,y_*)}(h) \ln\frac{\max_{[x_*,y_*]}h}{h(x)}  \Big)^{\frac 13}.
  \end{align}
  Since $\KK_{(x_*,y_*)}(h)\leq \KK_J(h)$ and $\max_{[x_*,y_*]}h\leq\NIL{h}{J}$,
  \eqref{eq-slope} follows.
\end{proof}
We next record the following auxiliary result.
\begin{lemma}[Logarithmic inversion]\label{lem-log-inversion}
  Let $c_0>0$, $r>0$ and $0<y\leq1$. Then
  \begin{align}\label{eq-log-assumption}
    c_0y(1+|\ln y|)^{-\frac 13} \leq r
    \qquad\text{implies}\qquad
    y
    \ \leq \
    \max\{1,c_0^{-1}\} r\Big(1+\ln_+\frac1r\Big)^{\frac 13}.
  \end{align}
\end{lemma}
\begin{proof}
   If $y\leq r$, the claim follows with constant $1$. If $y \in (r,1]$, then
    $\ln\frac1y<\ln \frac1r = \ln_+ \frac1r$ and the claim follows with constant
    $c_0^{-1}$.
\end{proof}  
Integrating the slope estimate from Lemma \ref{lem-slope} we can also
control variation of the height:
\begin{proposition}[Height estimates I]\label{prp-static} 
  Suppose that \eqref{h-static} holds.
  \begin{enumerate}
  \item \label{it-height-local} %
    Let $x_*, y_*\in J$ with $h(x_*)=\frac12h(y_*)$ and
    $h\geq\frac12h(y_*)$ between $x_*$ and $y_*$. Then
    \begin{align}
      \label{prp-lifted-static11} %
      h(y_*)  \ %
      \lesssim \ \KK_{J}(h)^{\frac 13} |y_*-x_*|
      \Big(
      1+\ln_+ \frac{\NIL{h}{J}}{\KK_{J}(h)^{\frac 13} |y_*-x_*|}
      \Big)^{\frac 13}.
    \end{align}
  \item \label{it-maximum} %
    $\NIL{h}{J}^2 \ \lesssim \ \KK_J(h)^{\frac13} \MM_J(h)$.
  \end{enumerate}
\end{proposition}
\begin{proof}
  \textit{\ref{it-height-local}:} By reflection we may assume $x_*<y_*$. Then $[x_*,y_*]\subset J$ and
  \begin{align} \label{d-e} %
    \frac {h(y_*)}2 \ %
    = \int_{x_*}^{y_*} h_x \ dx \ %
    \leq \ |y_* - x_*| \NIL{h_x}{[x_*,y_*]}.
  \end{align}
  Since $h\geq\frac {h(y_*)}2$ on $[x_*,y_*]$, \eqref{eq-slope} gives
  \begin{align}\label{eq-height-preliminary}
    |y_*-x_*| \ %
     \lupref{d-e}\geq \  \frac {h(y_*)}{2\NIL{h_x}{[x_*,y_*]}}
    \lupref{eq-slope}\geq \ ch(y_*) \KK_J^{-\frac13}
    \Big( \ln\frac{2\NIL{h}{J}}{h(y_*)} \Big)^{-\frac13}.
  \end{align}
  With the notation $y:=\frac{h(y_*)}{2\NIL{h}{J}}\in(0,\frac12]$ and
  $r:=\KK_J^{\frac13}|y_*-x_*|\NIL{h}{J}^{-1}$, \eqref{eq-height-preliminary}
  reads
  \begin{align}
      r \ \geq \ cy|\ln y|^{-\frac13}\geq cy(1+|\ln y|)^{-\frac13}.
  \end{align}
  Applying Lemma \ref{lem-log-inversion} yields
  $y\leq Cr(1+\ln_+ \frac 1{r})^{\frac13}$. Multiplying by $2\NIL{h}{J}$
  yields \eqref{prp-lifted-static11}.

  \medskip

  \textit{\ref{it-maximum}:} Since $h$ is continuous and vanishes at the
  boundary of $J$ (resp.\ tends to $0$ at $\pm\infty$), as in
    \ref{it-height-local} there is $x_*, y_*\in J$ with $h(y_*)=H:=\NIL{h}{J}$
    and $h\geq\frac H2$ in $[x_*,y_*]$. Hence, $\frac H2|y_*-x_*|\leq
    \MM_J$. The logarithm in \eqref{eq-height-preliminary} equals $\ln2$ so
    that $|y_*-x_*|\geq cH\KK_J^{-\frac13}$. Together, this yields the
    claim.
\end{proof}

\subsection{Lagrangian coordinates}\label{sec-lagrange}
In Lagrangian coordinates we follow the position of fluid ``particles'' during
the evolution. In one space dimension this is particularly convenient, since
the particles stay ordered. We label a particle by the mass $m$ to its left. By
conservation of mass we can use the same interval $(0,M)$ of labels at all
times. Formally, a particle moves with the velocity $v=\frac jh$, i.e.,
$X_t=v(X)$, and $X_m=\frac1{h(X)}$. Hence, the transport action reads
\begin{align}
  \AA_n(h,j;0,T) \ = \ \int_0^T\int_0^M\frac{X_t^2}{h(X)^{n-1}}\ dmdt,
\end{align}
see Proposition \ref{prp-quantile-dynamics}. A dry component carries no mass,
so the map $m\mapsto X(t,m)$ jumps across it, and the left contact point is the
limit of $X(t,m)$ as $m\downarrow0$, see Figure \ref{fig-lagrange}.
\begin{figure}[t]
  \centering
\begin{tikzpicture}[x=1.15cm,y=1.3cm,>=stealth,font=\small]
  \fill[blue!15] plot coordinates {(-1.780,0.000) (-1.780,0.952) (-1.753,0.939) (-1.726,0.925) (-1.699,0.909) (-1.672,0.893) (-1.645,0.874) (-1.618,0.854) (-1.592,0.833) (-1.565,0.810) (-1.538,0.786) (-1.511,0.761) (-1.484,0.734) (-1.457,0.705) (-1.430,0.675) (-1.403,0.644) (-1.376,0.611) (-1.350,0.577) (-1.323,0.541) (-1.296,0.504) (-1.269,0.465) (-1.242,0.425) (-1.215,0.384) (-1.188,0.341) (-1.161,0.297) (-1.134,0.251) (-1.108,0.204) (-1.081,0.155) (-1.054,0.105) (-1.027,0.053) (-1.000,0.000) (-1.000,0.000)} -- cycle;
  \fill[blue!15] plot coordinates {(1.000,0.000) (1.000,0.000) (1.027,0.048) (1.054,0.095) (1.080,0.141) (1.107,0.186) (1.134,0.230) (1.161,0.274) (1.188,0.317) (1.214,0.358) (1.241,0.399) (1.268,0.439) (1.295,0.479) (1.322,0.517) (1.349,0.554) (1.375,0.591) (1.402,0.627) (1.429,0.662) (1.456,0.696) (1.483,0.729) (1.509,0.761) (1.536,0.793) (1.563,0.823) (1.590,0.853) (1.617,0.882) (1.643,0.910) (1.670,0.937) (1.697,0.963) (1.724,0.989) (1.751,1.013) (1.777,1.037) (1.777,0.000)} -- cycle;
  \draw[->] (-3.6,0) -- (4.7,0) node[right] {$x$};
  \draw[thick] plot[smooth] coordinates {(-3.000,0.000) (-2.959,0.080) (-2.918,0.157) (-2.878,0.230) (-2.837,0.300) (-2.796,0.367) (-2.755,0.430) (-2.714,0.490) (-2.673,0.546) (-2.633,0.600) (-2.592,0.650) (-2.551,0.696) (-2.510,0.740) (-2.469,0.780) (-2.429,0.816) (-2.388,0.850) (-2.347,0.880) (-2.306,0.906) (-2.265,0.930) (-2.224,0.950) (-2.184,0.966) (-2.143,0.980) (-2.102,0.990) (-2.061,0.996) (-2.020,1.000) (-1.980,1.000) (-1.939,0.996) (-1.898,0.990) (-1.857,0.980) (-1.816,0.966) (-1.776,0.950) (-1.735,0.930) (-1.694,0.906) (-1.653,0.880) (-1.612,0.850) (-1.571,0.816) (-1.531,0.780) (-1.490,0.740) (-1.449,0.696) (-1.408,0.650) (-1.367,0.600) (-1.327,0.546) (-1.286,0.490) (-1.245,0.430) (-1.204,0.367) (-1.163,0.300) (-1.122,0.230) (-1.082,0.157) (-1.041,0.080) (-1.000,0.000)};
  \draw[thick] plot[smooth] coordinates {(1.000,0.000) (1.061,0.108) (1.122,0.211) (1.184,0.310) (1.245,0.405) (1.306,0.495) (1.367,0.580) (1.429,0.661) (1.490,0.738) (1.551,0.810) (1.612,0.877) (1.673,0.940) (1.735,0.999) (1.796,1.053) (1.857,1.102) (1.918,1.147) (1.980,1.188) (2.041,1.223) (2.102,1.255) (2.163,1.282) (2.224,1.304) (2.286,1.322) (2.347,1.336) (2.408,1.345) (2.469,1.349) (2.531,1.349) (2.592,1.345) (2.653,1.336) (2.714,1.322) (2.776,1.304) (2.837,1.282) (2.898,1.255) (2.959,1.223) (3.020,1.188) (3.082,1.147) (3.143,1.102) (3.204,1.053) (3.265,0.999) (3.327,0.940) (3.388,0.877) (3.449,0.810) (3.510,0.738) (3.571,0.661) (3.633,0.580) (3.694,0.495) (3.755,0.405) (3.816,0.310) (3.878,0.211) (3.939,0.108) (4.000,0.000)};
  \node at (-2,1.15) {$h$};
  \draw[very thick,red!70!black] (-1,0) -- (1,0);
  \node[below] at (0,0) {$D$};
  \foreach \p/\l in {-1/c,1/d} \draw (\p,0.06) -- (\p,-0.06) node[below] {$\l$};
  \draw[dashed] (-1.780,0) -- (-1.780,-0.06) node[below] {$x_\mu^-$};
  \draw[dashed] (1.777,0) -- (1.777,-0.06) node[below] {$x_\mu^+$};
  \node at (-1.5,0.33) {\scriptsize$\mu$};
  \node at (1.5,0.33) {\scriptsize$\mu$};
  \draw[<->] (-1.780,-0.55) -- node[below] {$L_\mu$} (1.777,-0.55);
  \begin{scope}[yshift=-4.6cm]
    \draw[->] (-3.6,0) -- (4.7,0) node[right] {$x$};
    \draw[->] (-3.6,0) -- (-3.6,2.718) node[above] {$m$};
    \draw[thick] plot[smooth] coordinates {(-3.500,0.000) (-3.450,0.000) (-3.399,0.000) (-3.349,0.000) (-3.299,0.000) (-3.248,0.000) (-3.198,0.000) (-3.148,0.000) (-3.097,0.000) (-3.047,0.000) (-2.997,0.000) (-2.947,0.002) (-2.896,0.006) (-2.846,0.012) (-2.796,0.021) (-2.745,0.033) (-2.695,0.046) (-2.645,0.061) (-2.594,0.078) (-2.544,0.097) (-2.494,0.117) (-2.443,0.139) (-2.393,0.162) (-2.343,0.186) (-2.292,0.210) (-2.242,0.236) (-2.192,0.262) (-2.142,0.289) (-2.091,0.317) (-2.041,0.344) (-1.991,0.372) (-1.940,0.399) (-1.890,0.427) (-1.840,0.454) (-1.789,0.481) (-1.739,0.507) (-1.689,0.532) (-1.638,0.557) (-1.588,0.580) (-1.538,0.603) (-1.487,0.624) (-1.437,0.644) (-1.387,0.662) (-1.336,0.678) (-1.286,0.693) (-1.236,0.705) (-1.186,0.716) (-1.135,0.724) (-1.085,0.729) (-1.035,0.733) (-0.984,0.733) (-0.934,0.733) (-0.884,0.733) (-0.833,0.733) (-0.783,0.733) (-0.733,0.733) (-0.682,0.733) (-0.632,0.733) (-0.582,0.733) (-0.531,0.733) (-0.481,0.733) (-0.431,0.733) (-0.381,0.733) (-0.330,0.733) (-0.280,0.733) (-0.230,0.733) (-0.179,0.733) (-0.129,0.733) (-0.079,0.733) (-0.028,0.733) (0.022,0.733) (0.072,0.733) (0.123,0.733) (0.173,0.733) (0.223,0.733) (0.274,0.733) (0.324,0.733) (0.374,0.733) (0.425,0.733) (0.475,0.733) (0.525,0.733) (0.575,0.733) (0.626,0.733) (0.676,0.733) (0.726,0.733) (0.777,0.733) (0.827,0.733) (0.877,0.733) (0.928,0.733) (0.978,0.733) (1.028,0.734) (1.079,0.736) (1.129,0.741) (1.179,0.749) (1.230,0.758) (1.280,0.770) (1.330,0.783) (1.381,0.799) (1.431,0.816) (1.481,0.836) (1.531,0.857) (1.582,0.879) (1.632,0.903) (1.682,0.929) (1.733,0.956) (1.783,0.984) (1.833,1.013) (1.884,1.044) (1.934,1.075) (1.984,1.108) (2.035,1.141) (2.085,1.175) (2.135,1.210) (2.186,1.246) (2.236,1.282) (2.286,1.318) (2.336,1.355) (2.387,1.392) (2.437,1.429) (2.487,1.466) (2.538,1.504) (2.588,1.541) (2.638,1.578) (2.689,1.615) (2.739,1.652) (2.789,1.688) (2.840,1.724) (2.890,1.759) (2.940,1.793) (2.991,1.827) (3.041,1.860) (3.091,1.892) (3.142,1.923) (3.192,1.953) (3.242,1.982) (3.292,2.009) (3.343,2.036) (3.393,2.061) (3.443,2.084) (3.494,2.106) (3.544,2.126) (3.594,2.144) (3.645,2.161) (3.695,2.175) (3.745,2.188) (3.796,2.199) (3.846,2.207) (3.896,2.213) (3.947,2.217) (3.997,2.218) (4.047,2.218) (4.097,2.218) (4.148,2.218) (4.198,2.218) (4.248,2.218) (4.299,2.218) (4.349,2.218) (4.399,2.218) (4.450,2.218) (4.500,2.218)};
    \node[above left] at (3.6,2.146) {$F$};
    \draw[very thick,red!70!black] (-1,0.733) -- (1,0.733);
    \foreach \m/\l/\xx in {0.8833/m_*-\mu/-1.7798,1.3333/m_*/-1,1.7833/m_*+\mu/1.7774} {
      \draw[dotted] (-3.6,0.55*\m) node[left] {$\l$} -- (\xx,0.55*\m) -- (\xx,0);
    }
    \draw (-3.6,2.218) node[left] {$M$} -- (-3.5,2.218);
    \draw[dotted] (1,0.733) -- (1,0);
    \foreach \p/\l in {-1/c,1/d} \draw (\p,0.06) -- (\p,-0.06) node[below] {$\l$};
    \draw[dashed] (-1.780,0) -- (-1.780,-0.06) node[below] {$x_\mu^-$};
    \draw[dashed] (1.777,0) -- (1.777,-0.06) node[below] {$x_\mu^+$};
  \end{scope}
\end{tikzpicture}
  \caption{A profile $h$ with a dry component $D=(c,d)$ (top) and its
    cumulative mass $F$ (bottom). Since $F=m_*$ on $D$, the mass coordinate
    $X(m)$ jumps across $D$. The labels $m_*\pm\mu$ are located at
    $x_\mu^\pm$; each shaded region carries the mass $\mu$.}
  \label{fig-lagrange}
\end{figure}
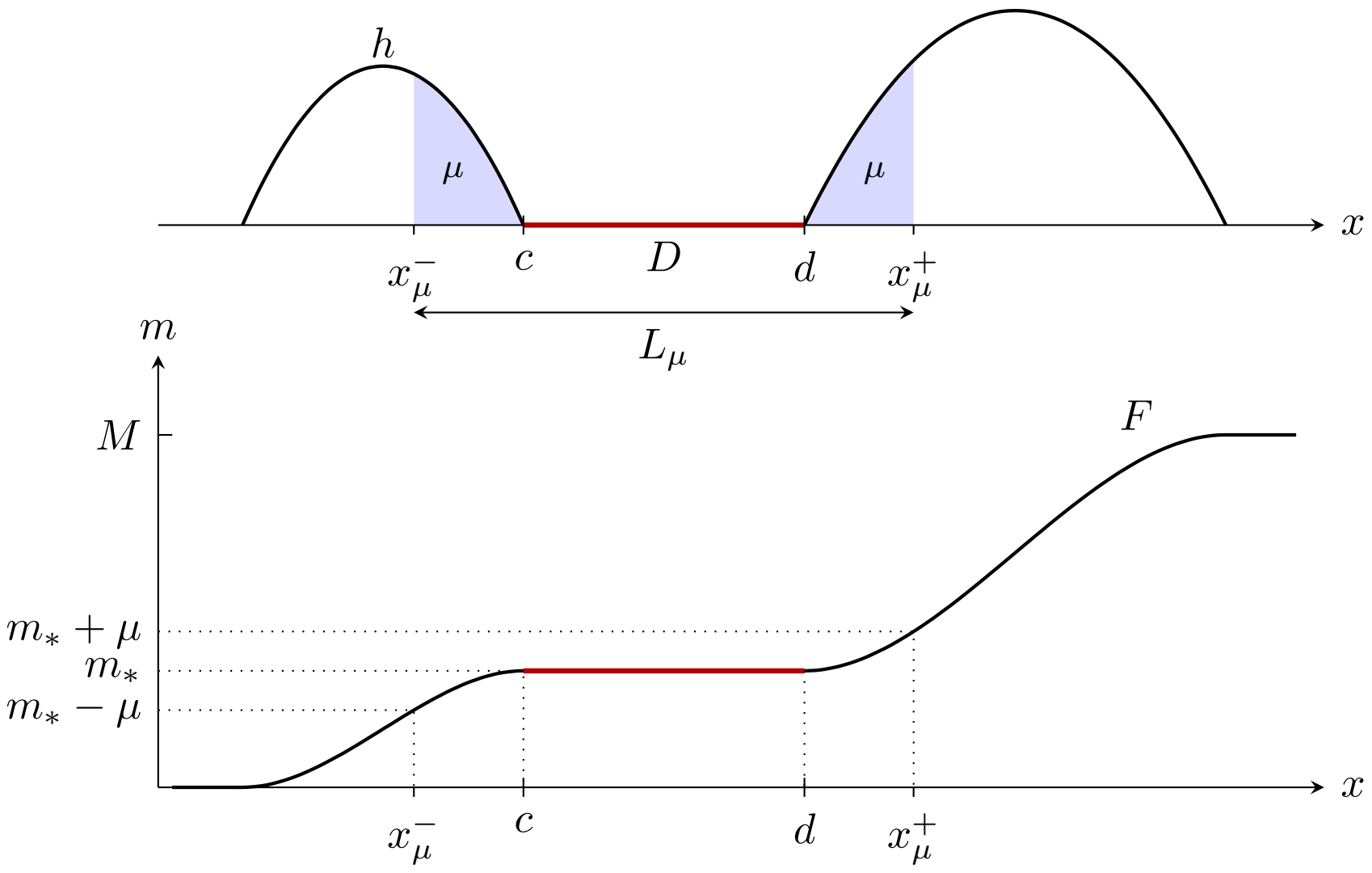
\begin{definition}[Lagrangian mass coordinates] \label{def-lagrange} %
  Let $(h,j)$ be a finite-action pair on $(0,T)\times\R$ with initial data
  $h_0$ and let $M:=\MM(h_0)=\MM(h(t))$, see Lemma \ref{lem-quadratic-transport}. We define
  \begin{enumerate}
  \item $\DS F(t,x) \ := \ \int_{-\infty}^x h(t,y)\ dy,$
  \item \label{eq-quantile} %
    $\DS X(t,m) \ := \ \inf\{x\in\R:F(t,x)\geq m\}, \qquad 0<m<M.$
  \end{enumerate}
\end{definition}
Thus $F(t,x)$ is the mass to the left of $x$ and $X(t,m)$ is the position of the
fixed mass label $m$. By definition and since $h$ is continuous (Lemma
\ref{lem-quadratic-transport}\ref{eq-fap-regularity}) we have
\begin{itemize}
\item $0\leq F \leq M$ pointwise, $F(t,\cdot)$ is nondecreasing in $x$,
\item   $F \in C^0([0,T] \times \R)$ and $F(t,\cdot) \in C^1$.
\end{itemize}
For a finite-action pair $(h,j)$, it is also useful to define the particle velocity by
\begin{align} \label{def-vel} %
   v \ := \ \frac jh \qquad \text{ on $\{h>0\}$ \qquad and $v:=0$ else}.
\end{align}
By the convention in \eqref{eq-def-action}, finiteness of the action implies
  $j=0$ a.e. on $\{h=0\}$, i.e., $j=hv$ a.e. We next collect properties of the
mass label map $X$. 
\begin{proposition}[Lagrangian identities]
  \label{prp-quantile-dynamics}
  Let $n \geq 1$. Let $(h,j)$ be a finite-action pair, let $v$ be defined by \eqref{def-vel}. Let $F$
  and $X$ be defined as above. Then we have
  \begin{enumerate}
  \item \label{eq-quant1} %
    $\DS\int_\R f(x)\,h(t,x)\ dx \ = \ \int_0^M f\big(X(t,m)\big)\ dm$ \qquad\qquad%
     \FA{t\in[0,T]} and any measurable  $f\geq0$.
   \item \label{eq-quant-reg} %
     $X(t,\cdot)$ is strictly increasing
     \FA{t\in[0,T]}. Moreover, $X$ has a representative such that
     $X(\cdot,m) \in W^{1,2}(0,T)\subset C^0([0,T])$ for a.e.\ $m\in(0,M)$ and
    \begin{align}\label{eq-quant-rep}
      F(t,X(t,m)) \ = \ m \qquad \FA{t\in[0,T]}.
    \end{align}
  \item \label{eq-quant-deriv} %
    For every $t\in[0,T]$ and a.e.\ $m\in(0,M)$, and for a.e.\
    $(t,m)\in(0,T)\times(0,M)$, respectively,
    \begin{align}
      X_m(t,m) \ = \ \frac1{h(t,X(t,m))}, \qquad\qquad
      X_t(t,m) \ = \ v(t,X(t,m)).
    \end{align}
  \item \label{eq-quant5} %
    $\DS \AA_n(h,j;0,T) \ = \ \int_0^T\int_0^M
    \frac{X_t(t,m)^2}{h(t,X(t,m))^{n-1}} \ dm dt.$
  \end{enumerate}
\end{proposition}

\begin{proof}
  \textit{\ref{eq-quant1}:} Since $F(t,\cdot)$ is continuous and nondecreasing,
  we have $X(t,m)\leq x$ if and only if $m\leq F(t,x)$. Hence
  $\mathcal L^1(\{m\in(0,M):X(t,m)\leq x\})=F(t,x)=\int_{-\infty}^xh(t,y)\,dy$
  for all $x\in\R$, i.e., $X(t,\cdot)$ pushes the Lebesgue measure on $(0,M)$
  forward to $h(t,\cdot)\,dx$. This is \ref{eq-quant1}.

  \medskip
  \textit{\ref{eq-quant-reg}}: \textit{Step 1: Monotonicity and uniform
    bounds.} Fix $t\in[0,T]$. Since $F(t,\cdot)$ is continuous, we have
  $F(t,X(t,m))=m$ for all $m\in(0,M)$, and hence $X(t,\cdot)$ is strictly
  increasing. Since $h\in C^0([0,T];L^1(\R))$ is bounded, $F$ is continuous on
  $[0,T]\times\R$. By Lemma
  \ref{lem-quadratic-transport}\ref{eq-mass-conservation}, $F(t,x)\to M$ as
  $x\to\infty$ and $F(t,x)\to0$ as $x\to-\infty$ for every $t$,
  monotonically in $x$. By Dini's theorem both limits are uniform in
  $t\in[0,T]$. Hence, for every $\delta\in(0,\frac M2)$ there are $L_1<L_2$
  with $F(t,L_1)<\delta$ and $F(t,L_2)>M-\delta$ for all $t\in[0,T]$. Since
  $F(t,\cdot)$ is nondecreasing, this implies
  \begin{align}\label{eq-quant-bound}
    \{x\in\R:\delta\leq F(t,x)\leq M-\delta\} \ \subset \ (L_1,L_2) \qquad
    \FA{t\in[0,T]};
  \end{align}
  in particular, $L_1<X(t,m)\leq L_2$ for all
  $(t,m) \in [0,T] \times [\delta,M-\delta]$.

  \medskip

  \textit{Step 2: Time derivative.} For $\varphi\in C_c^\infty((0,T)\times\R)$
  we apply Lemma \ref{lem-quadratic-transport}\ref{eq-weak-ext} to
  $\Phi(t,y):=\int_y^\infty\varphi(t,x)\,dx$ and obtain by Fubini
  \begin{align}
    \iint F\varphi_t\ dxdt \ %
    = \ \iint h\Phi_t\ dydt \ %
    = \ -\iint j\Phi_y\ dydt \ %
    = \ \iint j\varphi\ dxdt,
  \end{align}
  i.e., $F_t=-j$ in the sense of distributions.

  Let $\psi\in C_c^\infty((0,M))$ with $\spt\psi\subset[\delta,M-\delta]$ and
  let $\Psi(s):=\int_0^s\psi\,dr$. With $L_1<L_2$ from Step~1, we have
  $\Psi(F(t,x))=0$ for $x\leq L_1$ and $\Psi(F(t,x))=\Psi(M)$ for $x\geq L_2$
  and all $t\in[0,T]$. By
  \ref{eq-quant1} and an integration by parts,
  \begin{align}
    \int_0^MX(t,m)\psi(m)\ dm \ %
    &= \ \int_{L_1}^{L_2}x\,\psi(F(t,x))\,h(t,x)\ dx \ %
    = \ \int_{L_1}^{L_2}x\,\p_x\big[\Psi(F(t,x))\big]\ dx \\ %
    &= \ L_2\Psi(M)-\int_{L_1}^{L_2}\Psi(F(t,x))\ dx.
  \end{align}
  By $F_t=-j = - hv$ and \ref{eq-quant1}, we get in the sense of distributions
  on $(0,T)$
  \begin{align}
    \frac d{dt}\int_0^MX(t,m)\psi(m)\ dm \ %
    &= \ -\int_{L_1}^{L_2}\psi(F(t,x))\,F_t(t,x)\ dx \ %
    = \ \int_0^M\psi(m)\,v(t,X(t,m))\ dm.
  \end{align}
  Hence, $X_t=v(t,X)$ in the sense of distributions on $(0,T)\times(0,M)$. By
  \ref{eq-quant1} and since $n\geq1$,
  \begin{align}\label{eq-quant-g}
    \int_0^T\int_0^Mv(t,X(t,m))^2\ dmdt \ %
    = \ \int_0^T\int_{\{h>0\}}\frac{j^2}{h}\ dxdt \ %
    \leq \ \NI{h}^{n-1}\AA_n(h,j;0,T) \ %
    < \ \infty.
  \end{align}
  Since $X$ is locally bounded and $X_t\in L^2((0,T)\times(0,M))$, for a.e.\
  $m\in(0,M)$ there is $\tilde X(\cdot,m)\in W^{1,2}(0,T)$ with $\tilde X=X$
  a.e. in $(0,T)\times(0,M)$ and $\tilde X_t(\cdot,m)=v(\cdot,X(\cdot,m))$
  a.e.\ in $(0,T)$.

  \medskip

  \textit{Step 3: Continuous representative.} Let $Q\subset[0,T]$ be countable
  and dense such that $\tilde X(t,\cdot)=X(t,\cdot)$ a.e. in $(0,M)$ for all
  $t\in Q$; this is possible, since this holds for a.e. $t$. Then there is a
  null set $Z\subset(0,M)$ such that for all $m\in(0,M)\setminus Z$ the
  function $\tilde X(\cdot,m)$ is continuous and $F(t,\tilde X(t,m))=m$ for all
  $t\in Q$. Since $F$ is continuous on $[0,T]\times\R$, we get
  $F(t,\tilde X(t,m))=m$ for all $t\in[0,T]$. Moreover,
  $X(t,m)\leq\tilde X(t,m)\leq\sup\{x:F(t,x)\leq m\}$, and since $X(t,\cdot)$
  has at most countably many jumps, $\tilde X(t,\cdot)=X(t,\cdot)$ except for
  countably many $m$, for every $t\in[0,T]$. Hence, $\tilde X$ is a
  representative of $X$ with the asserted properties.
  
  \medskip

  \textit{\ref{eq-quant-deriv}:} Fix $t\in[0,T]$. If $h(t,X(t,m))>0$, then
  $F(t,\cdot)$ is a $C^1$-diffeomorphism near $X(t,m)$ with $F_x=h(t)$, and
  $X(t,\cdot)$ is its inverse near $m$, which yields the formula for $X_m$. The
  set of all $m$ with $h(t,X(t,m))=0$ is contained in the set of critical values
  of $F(t,\cdot)\in C^1(\R)$, which is a null set by Sard's lemma. The formula
  $X_t(t,m)=v(t,X(t,m))$ for a.e.\ $(t,m)$ has been shown in Step 2 of the
  proof of \ref{eq-quant-reg}.

  \medskip

  \textit{\ref{eq-quant5}:} Since $j= h v$ a.e., by \ref{eq-quant1}, for
  a.e. $t\in(0,T)$ we have
  \begin{align}\label{eq-quant12}
    \int_\R\frac{j(t,x)^2}{h(t,x)^n}\ dx \ %
    = \ \int_{\{h(t)>0\}}\frac{v(t,x)^2}{h(t,x)^{n-1}}\,h(t,x)\ dx \ %
    \stackrel{\ref{eq-quant1}}= \ \int_0^M \frac{X_t(t,m)^2}{h(t,X(t,m))^{n-1}}\ dm.
  \end{align}
  The assertion follows by integration in time.
\end{proof}

In the sequel we always use the representative from Proposition \ref{prp-quantile-dynamics}\ref{eq-quant-reg}. By
\eqref{eq-quant-rep} the mass to the left of $X(t,m)$ is $m$ for every $t$, so
the static estimate in Proposition \ref{prp-staticII} below applies to
$h(t,X(t,m))$ for every $t\in[0,T]$.

\medskip

The next estimate bounds the height of the profile at a point $x$ in terms of
the mass between $x$ and a point $z$ where the profile is low. Typically, $z$
is a contact point, but in Section \ref{sec-pinning} we also use it for a point
in a thin film between two droplets, see Figure \ref{fig-halfheight}.
\begin{figure}[t]
  \centering
\begin{tikzpicture}[x=1.3cm,y=1.6cm,>=stealth,font=\small]
  \fill[blue!12] plot coordinates {(0.900,0.000) (0.900,0.133) (0.958,0.142) (1.015,0.153) (1.073,0.168) (1.131,0.186) (1.188,0.207) (1.246,0.229) (1.303,0.254) (1.361,0.279) (1.419,0.306) (1.476,0.334) (1.534,0.363) (1.592,0.392) (1.649,0.423) (1.707,0.454) (1.764,0.487) (1.822,0.521) (1.880,0.557) (1.937,0.595) (1.995,0.634) (2.053,0.675) (2.110,0.718) (2.168,0.762) (2.225,0.807) (2.283,0.854) (2.341,0.901) (2.398,0.949) (2.456,0.996) (2.514,1.043) (2.571,1.090) (2.629,1.135) (2.686,1.179) (2.744,1.221) (2.802,1.261) (2.859,1.300) (2.917,1.336) (2.975,1.370) (3.032,1.401) (3.090,1.430) (3.147,1.457) (3.205,1.482) (3.263,1.504) (3.320,1.525) (3.378,1.544) (3.436,1.561) (3.493,1.576) (3.551,1.590) (3.608,1.602) (3.666,1.613) (3.724,1.623) (3.781,1.631) (3.839,1.639) (3.897,1.646) (3.954,1.652) (4.012,1.658) (4.069,1.663) (4.127,1.667) (4.185,1.671) (4.242,1.674) (4.300,1.677) (4.300,0.000)} -- cycle;
  \fill[blue!30] (2.264,0) rectangle (4.3,0.839);
  \draw[->] (-0.1,0) -- (5.3,0) node[right] {$y$};
  \draw[thick] plot[smooth] coordinates {(0.000,0.200) (0.063,0.197) (0.127,0.194) (0.190,0.189) (0.253,0.183) (0.316,0.177) (0.380,0.169) (0.443,0.160) (0.506,0.151) (0.570,0.143) (0.633,0.136) (0.696,0.130) (0.759,0.127) (0.823,0.128) (0.886,0.132) (0.949,0.140) (1.013,0.153) (1.076,0.169) (1.139,0.189) (1.203,0.212) (1.266,0.237) (1.329,0.265) (1.392,0.294) (1.456,0.324) (1.519,0.355) (1.582,0.388) (1.646,0.421) (1.709,0.456) (1.772,0.492) (1.835,0.530) (1.899,0.570) (1.962,0.611) (2.025,0.656) (2.089,0.702) (2.152,0.750) (2.215,0.799) (2.278,0.850) (2.342,0.902) (2.405,0.954) (2.468,1.006) (2.532,1.058) (2.595,1.108) (2.658,1.157) (2.722,1.205) (2.785,1.250) (2.848,1.292) (2.911,1.332) (2.975,1.370) (3.038,1.404) (3.101,1.436) (3.165,1.465) (3.228,1.491) (3.291,1.515) (3.354,1.536) (3.418,1.556) (3.481,1.573) (3.544,1.588) (3.608,1.602) (3.671,1.614) (3.734,1.624) (3.797,1.634) (3.861,1.642) (3.924,1.649) (3.987,1.656) (4.051,1.661) (4.114,1.666) (4.177,1.671) (4.241,1.674) (4.304,1.678) (4.367,1.680) (4.430,1.683) (4.494,1.685) (4.557,1.687) (4.620,1.689) (4.684,1.690) (4.747,1.691) (4.810,1.693) (4.873,1.694) (4.937,1.694) (5.000,1.695)};
  \node[above] at (4.9,1.694) {$h$};
  \draw[dashed] (4.3,0) -- (4.3,1.677);
  \draw[dotted] (-0.1,1.677) node[left] {$h(x)$} -- (4.3,1.677);
  \draw[dotted] (-0.1,0.839) node[left] {$\frac12h(x)$} -- (2.264,0.839);
  \foreach \p/\l in {0.9/z,2.264/x_*,4.3/x} \draw (\p,0.04) -- (\p,-0.04) node[below] {$\l$};
  \draw[dashed] (0.9,0) -- (0.9,0.133);
  \node at (1.582,0.17) {$q$};
  \draw[<->] (2.264,-0.35) -- node[below] {$|x-x_*|\leq\frac{2q}{h(x)}$} (4.3,-0.35);
\end{tikzpicture}
  \caption{The half-height argument in Proposition~\ref{prp-staticII}. The
    dark rectangle has the area $\frac12h(x)|x-x_*|$ and lies below the graph
    of $h$ between $z$ and $x$. Hence its area is at most the mass $q$.}
  \label{fig-halfheight}
\end{figure}
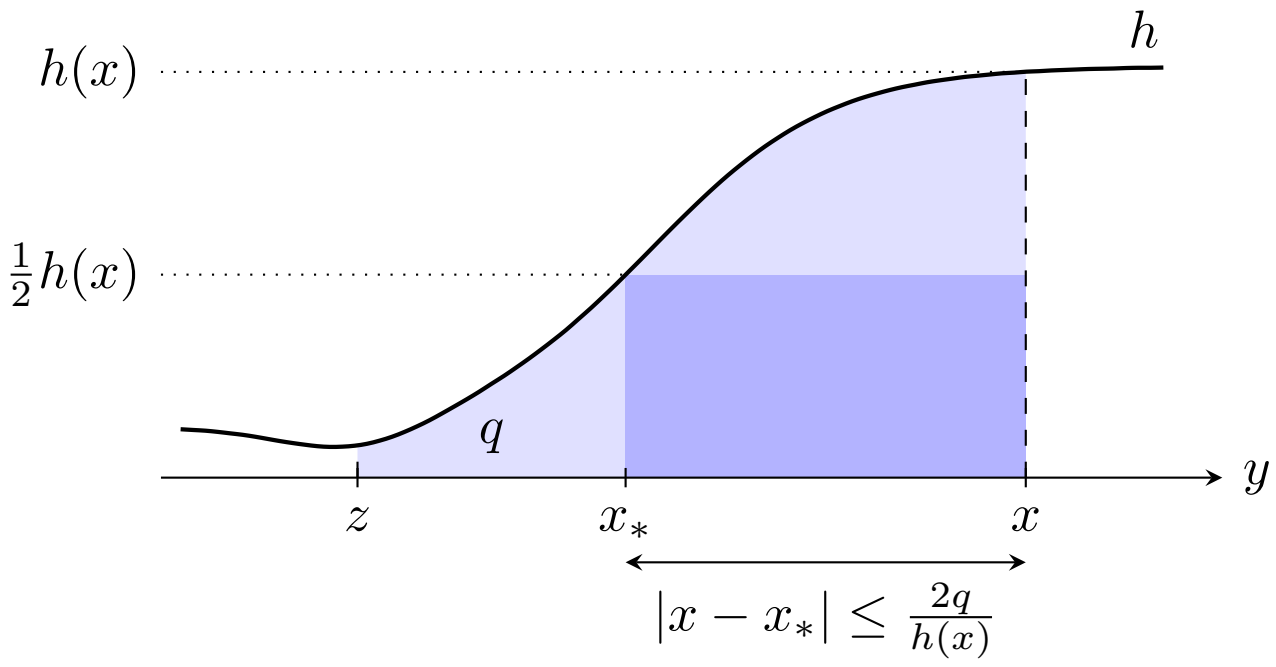
\begin{proposition}[Height estimates II]\label{prp-staticII}
  Suppose that \eqref{h-static} holds and $M:=\MM(h)<\infty$. Let $x\in J$ and
  $z\in\R$ with $h(z)\leq\frac12h(x)$, and let
  \begin{align}
    q \ := \ \Big|\int_z^xh\ dy\Big|
  \end{align}
  be the mass between $z$ and $x$. Then
  \begin{enumerate}
  \item \label{eq-energy-height} %
    $h(x)^3 \ \leq \ 16\,\EE(h)\,q$,
  \item \label{eq-static-estimate} %
    $\DS h(x) \ \lesssim \ \KK(h)^{\frac 16} q^{\frac 12}
    \Big(1+\ln\frac{M}{q} \Big)^{\frac 16}$.
  \end{enumerate}
  In particular, if the mass of $h$ in $(-\infty,X(m))$ is $m\in(0,M)$, then
  \ref{eq-energy-height}, \ref{eq-static-estimate} hold for $x=X(m)$ with $q$
  replaced by $m$.
\end{proposition}
\begin{proof}
  Let $x_*$ be the point between $z$ and $x$ closest to $x$ with
  $h(x_*)=\frac{h(x)}2$. Then $h\geq\frac{h(x)}2$ between $x_*$ and $x$, and
  hence (see Figure \ref{fig-halfheight})
  \begin{align} \label{intmass} %
    |x-x_*| \ \leq \ \frac {2q}{h(x)}.
  \end{align}

  \textit{\ref{eq-energy-height}:} By the Cauchy--Schwarz inequality and
  \eqref{intmass},
  \begin{align}
    \frac{h(x)}2 \ = \ \Big|\int_{x_*}^xh_x\ dy\Big| \ %
    \leq \ \big(2\EE\,|x-x_*|\big)^{\frac12} \ %
    \lupref{intmass}\leq \ \Big(\frac{4q\EE}{h(x)}\Big)^{\frac12}.
  \end{align}
  Squaring and multiplying by $4h(x)$ yields \ref{eq-energy-height}.

  \medskip

  \textit{\ref{eq-static-estimate}:} Let $H:=\NIL{h}{J}$. By Proposition
  \ref{prp-static}\ref{it-height-local} with $y_*=x$, by \eqref{intmass} and since
  $r\mapsto r(1+\ln_+\frac Ar)^{\frac13}$ is nondecreasing, we get
  \begin{align}
    h(x)  \ %
    \lesssim \ \KK_J^{\frac13}\frac{q}{h(x)}
    \Big(1+\ln_+\frac{H\,h(x)}{\KK_J^{\frac13}q}\Big)^{\frac13}.
  \end{align}
  Since $h(x)\leq H$ and $H^2\lesssim\KK_J^{\frac13}\MM_J$ by Proposition
  \ref{prp-static}\ref{it-maximum}, the argument of the logarithm is at most
  $\frac{CM}q$, and since $q\leq M$ we have
  $1+\ln_+\frac{CM}q\lesssim1+\ln\frac Mq$. Multiplying by
  $h(x)$, taking the square root and using $\KK_J\leq \KK$ yields
  \ref{eq-static-estimate}.

  \medskip

  For the last assertion we may assume $h(X(m))>0$. Let $x:=X(m)\in J$. Since
  $h(a)=0$ if $a>-\infty$, and $h(y)\to0$ as $y\to-\infty$ otherwise, there is
  $z<x$ with $h(z)\leq\frac12h(x)$. Then $q\leq m$, and the assertion follows,
  since the right hand sides of \ref{eq-energy-height} and
  \ref{eq-static-estimate} are nondecreasing in $q\in(0,M]$.
\end{proof}
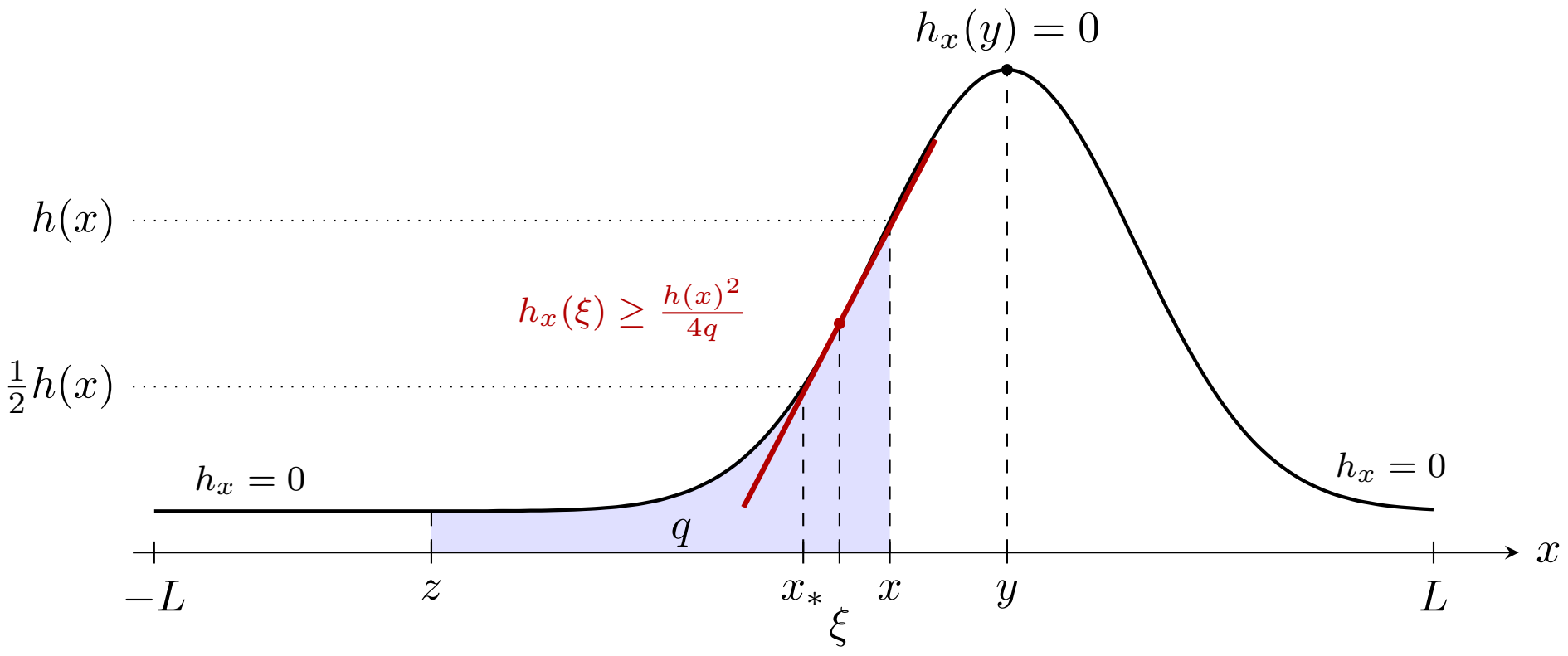
\begin{figure}[t]
  \centering
  \begin{tikzpicture}[x=1.7cm,y=2.2cm,>=stealth,font=\small]
  \fill[blue!12] plot coordinates {(1.300,0.000) (1.300,0.150) (1.336,0.150) (1.373,0.150) (1.409,0.150) (1.446,0.150) (1.482,0.150) (1.519,0.150) (1.555,0.150) (1.592,0.151) (1.628,0.151) (1.664,0.151) (1.701,0.151) (1.737,0.151) (1.774,0.152) (1.810,0.152) (1.847,0.153) (1.883,0.153) (1.919,0.154) (1.956,0.155) (1.992,0.156) (2.029,0.157) (2.065,0.159) (2.102,0.161) (2.138,0.163) (2.175,0.166) (2.211,0.169) (2.247,0.173) (2.284,0.177) (2.320,0.182) (2.357,0.188) (2.393,0.195) (2.430,0.203) (2.466,0.212) (2.503,0.222) (2.539,0.233) (2.575,0.246) (2.612,0.261) (2.648,0.278) (2.685,0.296) (2.721,0.316) (2.758,0.339) (2.794,0.364) (2.831,0.391) (2.867,0.421) (2.903,0.453) (2.940,0.488) (2.976,0.525) (3.013,0.565) (3.049,0.608) (3.086,0.653) (3.122,0.701) (3.158,0.750) (3.195,0.802) (3.231,0.856) (3.268,0.912) (3.304,0.969) (3.341,1.027) (3.377,1.085) (3.414,1.144) (3.450,1.203) (3.450,0.000)} -- cycle;
  \draw[->] (-0.1,0) -- (6.4,0) node[right] {$x$};
  \draw[thick] plot[smooth] coordinates {(0.000,0.150) (0.050,0.150) (0.101,0.150) (0.151,0.150) (0.202,0.150) (0.252,0.150) (0.303,0.150) (0.353,0.150) (0.403,0.150) (0.454,0.150) (0.504,0.150) (0.555,0.150) (0.605,0.150) (0.655,0.150) (0.706,0.150) (0.756,0.150) (0.807,0.150) (0.857,0.150) (0.908,0.150) (0.958,0.150) (1.008,0.150) (1.059,0.150) (1.109,0.150) (1.160,0.150) (1.210,0.150) (1.261,0.150) (1.311,0.150) (1.361,0.150) (1.412,0.150) (1.462,0.150) (1.513,0.150) (1.563,0.150) (1.613,0.151) (1.664,0.151) (1.714,0.151) (1.765,0.152) (1.815,0.152) (1.866,0.153) (1.916,0.154) (1.966,0.155) (2.017,0.157) (2.067,0.159) (2.118,0.162) (2.168,0.165) (2.218,0.170) (2.269,0.175) (2.319,0.182) (2.370,0.190) (2.420,0.201) (2.471,0.213) (2.521,0.227) (2.571,0.245) (2.622,0.265) (2.672,0.289) (2.723,0.317) (2.773,0.349) (2.824,0.386) (2.874,0.427) (2.924,0.473) (2.975,0.524) (3.025,0.579) (3.076,0.640) (3.126,0.706) (3.176,0.776) (3.227,0.850) (3.277,0.927) (3.328,1.006) (3.378,1.087) (3.429,1.168) (3.479,1.249) (3.529,1.328) (3.580,1.403) (3.630,1.474) (3.681,1.539) (3.731,1.598) (3.782,1.648) (3.832,1.689) (3.882,1.720) (3.933,1.740) (3.983,1.749) (4.034,1.747) (4.084,1.734) (4.134,1.710) (4.185,1.676) (4.235,1.632) (4.286,1.579) (4.336,1.518) (4.387,1.451) (4.437,1.378) (4.487,1.302) (4.538,1.222) (4.588,1.141) (4.639,1.060) (4.689,0.979) (4.739,0.901) (4.790,0.825) (4.840,0.752) (4.891,0.684) (4.941,0.620) (4.992,0.560) (5.042,0.506) (5.092,0.457) (5.143,0.412) (5.193,0.373) (5.244,0.338) (5.294,0.308) (5.345,0.281) (5.395,0.258) (5.445,0.239) (5.496,0.222) (5.546,0.208) (5.597,0.197) (5.647,0.187) (5.697,0.180) (5.748,0.173) (5.798,0.168) (5.849,0.164) (5.899,0.161) (5.950,0.158) (6.000,0.156)};
  \draw (0,0.04) -- (0,-0.04) node[below] {$-L$};
  \draw (6,0.04) -- (6,-0.04) node[below] {$L$};
  \foreach \p/\l in {1.3/z,3.044/x_*,3.45/x,4.0/y} \draw (\p,0.04) -- (\p,-0.04) node[below] {$\l$};
  \draw (3.214,0.04) -- (3.214,-0.04) node[below=6pt] {$\xi$};
  \draw[dashed] (1.3,0) -- (1.3,0.150);
  \draw[dashed] (3.044,0) -- (3.044,0.601);
  \draw[dashed] (3.214,0) -- (3.214,0.830);
  \draw[dashed] (3.45,0) -- (3.45,1.203);
  \draw[dashed] (4.0,0) -- (4.0,1.750);
  \draw[dotted] (-0.1,1.203) node[left] {$h(x)$} -- (3.45,1.203);
  \draw[dotted] (-0.1,0.601) node[left] {$\frac12h(x)$} -- (3.044,0.601);
  \draw[very thick,red!70!black] (2.764,0.164) -- (3.664,1.496);
  \fill[red!70!black] (3.214,0.830) circle (1.3pt);
  \node[red!70!black,left,font=\scriptsize] at (2.864,0.880) {$h_x(\xi)\geq\frac{h(x)^2}{4q}$};
  \fill (4.0,1.750) circle (1.3pt) node[above] {$h_x(y)=0$};
  \node at (2.472,0.07) {$q$};
  \node[above,font=\scriptsize] at (0.45,0.150) {$h_x=0$};
  \node[above,font=\scriptsize] at (5.8,0.196) {$h_x=0$};
\end{tikzpicture}
\caption{Proof of Proposition~\ref{lem-half-height}: Between the low point $z$ and $x$
  the profile rises from below $\frac12h(x)$ to $h(x)$. By the mean value
  theorem its slope is at least $\frac{h(x)^2}{4q}$ at some
  $\xi\in(x_*,x)$. Following the profile upwards, the slope vanishes at some
  $y$, which is an interior maximum or, by the Neumann condition, a point of
  $\p I$. The slope estimate on $[\xi,y]$ then bounds $h_x(\xi)$ in terms of the
  entropy dissipation.}
  \label{fig-halfheight-pos}
\end{figure}
We next adapt Proposition~\ref{prp-staticII} to strictly positive profiles
on a bounded interval $I$ with Neumann boundary conditions; this variant is
needed for the approximate solutions in Section \ref{sec-vw}. For such
profiles there is no contact point, and the maximal height is not controlled by the entropy dissipation and
the mass. Therefore, the logarithm in the estimate below contains
$\NIL{h}{I}|I|$ instead of the mass.
\begin{proposition}[Height estimates III] \label{lem-half-height} %
  Let $I\CUS \R$ be an open interval.  Let $h\in H^2(I)$ with $h>0$ on
  $\OL I$ and $h_x=0$ on $\p I$. Let $x,z\in\OL I$, let $q:=|\int_z^xh\ d\xi|$
  be the mass between $z$ and $x$ and suppose that $h(z)\leq\eta$. Then
  \begin{align}\label{eq-half-height} %
    h(x) \ %
    \leq \ 2\eta+\frac q{|I|} + 3\KK(h)^{\frac 16}q^{\frac 12}
    \Big(1+\ln\frac{\NIL{h}{I}|I|}{q}\Big)^{\frac 16}.
  \end{align}
\end{proposition}
\begin{proof}
  Let $H:=\NIL{h}{I}$ and assume $h(x)>2\eta$ and
  $h(x)\geq\frac q{|I|}$, since otherwise there is nothing to prove; see
  Figure \ref{fig-halfheight-pos} for the following construction. By reflection
  we may assume $z<x$. Let
  $x_*:=\max\{\xi\in[z,x]:h(\xi)=\frac{h(x)}2\}$, which exists since
  $h(z)\leq\eta<\frac{h(x)}2$. Then $h\geq\frac{h(x)}2$ on $[x_*,x]$
  and hence $\frac{h(x)}2|x-x_*|\leq q$. By the mean value theorem there is
  $\xi\in(x_*,x)$ with
  \begin{align} \label{hcHq} %
    h_x(\xi) \ = \ \frac{h(x)}{2|x-x_*|} \ \geq \ \frac{h(x)^2}{4q} \ > \ 0.
  \end{align}
  Let $y\geq\xi$ be the first zero of $h_x$ to the right of $\xi$, which exists
  since $h_x=0$ on $\p I$. Then $h_x>0$ on $[\xi,y)$ and
  $\frac{h(x)}2\leq h(\xi)\leq h(y)\leq H$. By Lemma~\ref{lem-slope} on
  $[\xi,y]$ we get
  \begin{align}
    \Big(\frac{h(x)^2}{4q}\Big)^3 \ %
    \lupref{hcHq}\leq \ h_x(\xi)^3 \ %
    \lupref{eq-slope-local}\leq \ \frac 94 \KK(h)\ln\frac{2H}{h(x)} \ %
    \leq \ \frac 94 \KK(h)\ln\frac{2H|I|}{q},
  \end{align}
  also using $q\leq h(x)|I|$. Since $\ln(2s)\leq1+\ln_+s$ and
  $2(\frac 94)^{\frac16}\leq3$, this yields \eqref{eq-half-height}.
\end{proof}
Propositions \ref{prp-static} and \ref{prp-staticII} show that the height of
the profile near a contact point is controlled by the entropy dissipation. The idea of our proof is that finite
entropy dissipation forces the profile to be flat near the contact point, and
that moving such a flat profile requires an infinite amount of action. The
critical traveling wave in Remark \ref{rem-tw} shows that the estimate in
Proposition \ref{prp-staticII}\ref{eq-static-estimate} is attained by a moving
profile, whose action diverges only logarithmically.

\section[Pinning for the continuity equation]{Pinning for the continuity equation}\label{sec-pinning}

In this section, we consider the continuity equation $h_t+j_x=0$ for
finite-action pairs $(h,j)$ in the sense of Definition \ref{def-admissible}, and
we prove Theorem \ref{thm-pinning} and Corollary \ref{cor-energy}. We write
\begin{align}
  H_*:=\NIL{h}{(0,T)\times\R}, \qquad\qquad %
  \EE_*:=\sup_{t\in[0,T]}\EE(h(t)), 
\end{align}
noting that $H_*$ is finite by Lemma \ref{lem-quadratic-transport}. Note that in
this section we do not assume the constitutive relation so that, in general, the
energy does not decrease which explains the notation $\EE_*$. Throughout this
section, the constants $C,c$ may depend on $n$, $T$, $M$, $\EE_*$, and
the integrals in condition \ref{it-pin-hoelder} or \ref{it-pin-slope} of
  Theorem \ref{thm-pinning}, on $\NPL{\KK}{1}{(0,T)}$ in the case of condition
  \ref{it-pin-entropy}, and on the dry component under consideration, but not
on the mass labels and on the times.  In Proposition \ref{prp-dry} they may
depend on $k$, $\alpha$, $\sigma_0$ and $\NPL{A}{1}{(0,T)}$.

\medskip

\begin{lemma}[Reduction] \label{lem-reduction} %
  Let $(h,j)$ be a finite-action pair for some $n>0$. Then for $0<k\leq n$
  \begin{align}\label{eq-reduction}
    \AA_k(h,j;0,T) \ \leq \ H_*^{n-k}\AA_n(h,j;0,T).
  \end{align}
  In particular, $(h,j)$ is a finite-action pair for any $k \in (0,n)$.
\end{lemma}
\begin{proof}
  Since $0\leq h\leq H_*$, we have
  $\frac{j^2}{h^k}\leq H_*^{n-k}\frac{j^2}{h^n}$, and integration yields
  \eqref{eq-reduction}. The other conditions in Definition
  \ref{def-admissible} do not depend on $n$.
\end{proof}

We first record the displacement estimate in Lagrangian coordinates. This
is the first point where time dependence enters.
\begin{lemma}[Lagrangian displacement] \label{lem-time-height} %
  Let $n\geq 1$ and $(h,j)$ be a finite-action pair. Then for
  a.e. $m\in(0,M)$ and for every $0\leq s< t\leq T$ we have
  \begin{align}\label{eq-lagrangian-displacement-cost}
    |X(t,m)-X(s,m)|^2 \ \leq \ \int_s^t
    \frac{X_t(r,m)^2}{h(r,X(r,m))^{n-1}} \ dr \int_s^th(r,X(r,m))^{n-1}\ dr.
  \end{align}
\end{lemma}
\begin{proof}
  For a.e. $m$, $X(\cdot,m)$ is
  absolutely continuous by Proposition
  \ref{prp-quantile-dynamics}\ref{eq-quant-reg}. Hence, the assertion follows
  from  the Cauchy--Schwarz inequality together with
  \begin{align}
      X(t,m)-X(s,m)=\int_s^tX_t(r,m)\,dr.
  \end{align}
\end{proof}
The second factor in \eqref{eq-lagrangian-displacement-cost} is
controlled by static height bounds. All criteria in Theorem
\ref{thm-pinning} lead to bounds of the same form, see
\eqref{eq-height-cond} and Lemma \ref{lem-height-cond} below. For
$\alpha\in[0,1]$ we let
\begin{align}\label{eq-def-Phi}
  \Phi_\alpha(q) \ := \ q\Big(1+\ln\frac Mq\Big)^{\alpha}
  \qquad\qquad \text{for $q\in(0,M]$.}
\end{align}
Since $\alpha\leq1$, $\Phi_\alpha$ is nondecreasing with $\Phi_\alpha(q)\geq q$,
$\Phi_\alpha(2q)\leq2\Phi_\alpha(q)$ for $q\in(0,\frac M2]$ and
\begin{align} \label{Phinfty} %
  \int_0^{m_0}\frac{dq}{\Phi_\alpha(q)} \ = \ \infty  \qquad\qquad %
  \FA{m_0\in(0,M]}.
\end{align}
Using such a height bound, we now show that the
dry regions of $h_0$ remain dry. This includes unbounded dry components,
i.e., the outer contact points cannot move.
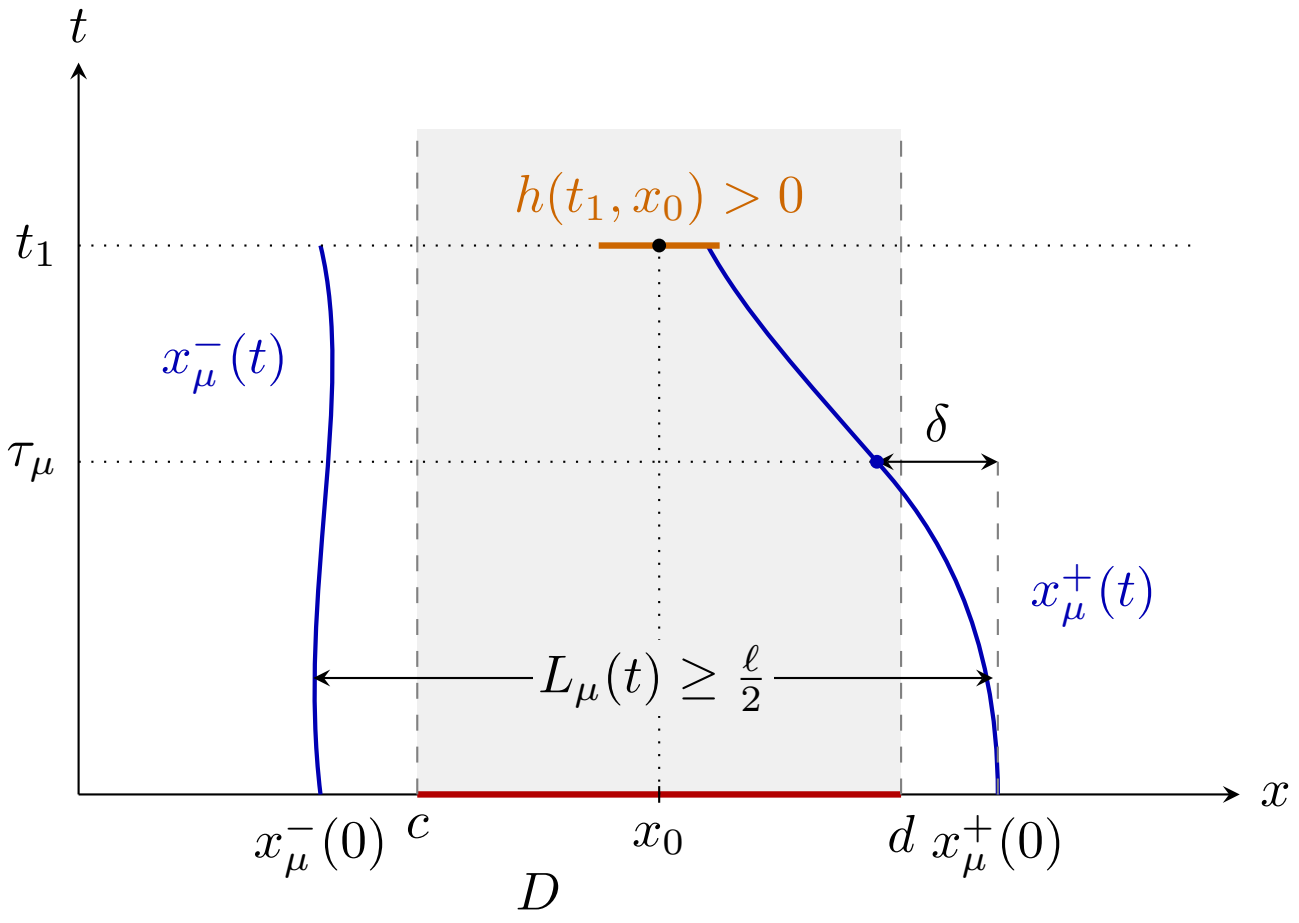
\begin{figure}[t]
  \centering
\begin{tikzpicture}[x=1.6cm,y=1.1cm,>=stealth,font=\small]
  \fill[gray!12] (-1,0) rectangle (1,4);
  \draw[->] (-2.4,0) -- (2.4,0) node[right] {$x$};
  \draw[->] (-2.4,0) -- (-2.4,4.4) node[above] {$t$};
  \draw[very thick,red!70!black] (-1,0) -- (1,0);
  \node[below] at (-0.5,-0.35) {$D$};
  \foreach \p/\l in {-1/c,1/d} {\draw[dashed,gray] (\p,0) -- (\p,4); \node[below] at (\p,0) {$\l$};}
  \draw[thick,blue!70!black] (-1.4,0) .. controls (-1.5,1.2) and (-1.25,2.4) .. (-1.4,3.3);
  \node[left,blue!70!black] at (-1.45,2.6) {$x_\mu^-(t)$};
  \draw[thick,blue!70!black] (1.4,0) .. controls (1.4,1) and (1.15,1.6) .. (0.9,2.0)
                         .. controls (0.6,2.5) and (0.35,2.9) .. (0.2,3.3);
  \node[right,blue!70!black] at (1.45,1.2) {$x_\mu^+(t)$};
  \draw[dotted] (-2.4,2.0) node[left] {$\tau_\mu$} -- (0.9,2.0);
  \draw[<->] (0.9,2.0) -- node[above] {$\delta$} (1.4,2.0);
  \draw[dashed,gray] (1.4,0) -- (1.4,2.0);
  \fill[blue!70!black] (0.9,2.0) circle (1.3pt);
  \draw[dotted] (-2.4,3.3) node[left] {$t_1$} -- (2.2,3.3);
  \draw[very thick,orange!80!black] (-0.25,3.3) -- (0.25,3.3);
  \fill (0,3.3) circle (1.3pt);
  \node[above,orange!80!black] at (0,3.3) {$h(t_1,x_0)>0$};
  \draw (0,0.05) -- (0,-0.05) node[below] {$x_0$};
  \draw[dotted] (0,0) -- (0,3.3);
  \draw[<->] (-1.43,0.7) -- node[fill=gray!12,inner sep=1pt] {$L_\mu(t)\geq\frac\ell2$} (1.38,0.7);
  \node[below] at (-1.4,0) {$x_\mu^-(0)$};
  \node[below] at (1.4,0) {$x_\mu^+(0)$};
\end{tikzpicture}
  \caption{Proof of Proposition~\ref{prp-dry}. If $h(t_1,x_0)>0$
    for some $x_0\in D$, the label $m_*+\mu$ enters $D$ (Step 1). Up to the time
    $\tau_\mu$ at which it has moved by $\d$, the two labels have distance
    $L_\mu\geq\frac\ell2$. Hence the height bound of Step 2 applies, and the
    displacement $\d$ costs the action $\frac{\d^2}{C\Phi_\alpha(\mu)}$ (Step 3).}
  \label{fig-dry}
\end{figure}
\begin{proposition}[Dry regions remain dry]\label{prp-dry}
 Let $n\geq2$ and let $(h,j)$ be a finite-action pair with
    $h_0\not\equiv0$. Suppose that there are $k\in[2,n]$,
    $\alpha\in[0,1]$, $\sigma_0>0$ and $A\in L^1(0,T)$ such that for a.e.\
  $t\in(0,T)$ and all $x,z\in\R$ with $h(t,z)\leq\min\{\frac12h(t,x),\sigma_0\}$
  we have
  \begin{align}\label{eq-height-cond}
    h(t,x)^{k-1} \ \leq \ A(t)\,\Phi_\alpha(q), \qquad\qquad
    \text{where} \quad q \ := \ \Big|\int_z^xh(t,y)\ dy\Big|.
  \end{align}
  Then
  \begin{align}
    \spt h(t) \ \SUS \ \spt h_0 \qquad\qquad \FA{t\in[0,T]}.
  \end{align}
  \end{proposition}
\begin{proof}
  By Lemma \ref{lem-reduction}, $(h,j)$ is a finite-action pair for $k$, i.e.,
  $\AA_k(h,j;0,T)<\infty$. Since $\spt h_0$ is closed, it suffices to show
    that $h(t)=0$ on every connected component $D$ of $\R\setminus\spt h_0$.
  We first give the proof for a bounded dry component and afterwards explain the
  changes for unbounded dry components. Recall that the constants below do
    not depend on the time or on the mass labels.
  
  \medskip

  \textit{Bounded dry components.} Let $D=(c,d)$ be a bounded connected
  component of $\R\setminus\spt h_0$ (see Figure \ref{fig-lagrange}), let $\ell:=d-c$ and $m_*:=F(0,c)$. Since
  there is mass to the left and to the right of $D$, we have $m_*\in(0,M)$.
  Let $\mu_0:=\frac12\min\{m_*,M-m_*\}$. For $\mu\in(0,\mu_0)$ we consider the
  two label trajectories next to $D$   and their distance,
  \begin{align}
    x_\mu^-(t) \ := \ X(t,m_*-\mu), \qquad
    x_\mu^+(t) \ := \ X(t,m_*+\mu), \qquad
    L_\mu(t):=x_\mu^+(t)-x_\mu^-(t). 
  \end{align}
  The interval $[x_\mu^-(t),x_\mu^+(t)]$ carries the mass $2\mu$. Since
  $F(0,\cdot)=m_*$ on $D$, we have $x_\mu^-(0)<c<d<x_\mu^+(0)$, in particular
  $L_\mu(0)>\ell$, see Figure \ref{fig-dry}.

  \medskip

  \textit{Step 1: A label enters the dry component $D$}. Suppose that
  $h(t_1,x_0)>0$ for some $t_1\in(0,T]$ and $x_0\in D$. Choose $\eta>0$ so small that
  $[x_0-\eta,x_0+\eta]\subset D$ and that the mass $\mu_1$ below satisfies
  $\mu_1<2\mu_0$, and define
  \begin{align}
    \mu_1 \ := \ \int_{x_0-\eta}^{x_0+\eta}h(t_1,x)\ dx \ \in \ (0,2\mu_0).
  \end{align}
  Then
  \begin{align}
    F(t_1,x_0+\eta)\geq m_*+\frac{\mu_1}2 \qquad\qquad \text{or} \qquad
  F(t_1,x_0-\eta)\leq m_*-\frac{\mu_1}2. 
  \end{align}
  By reflection we assume the first case. Let
  $\d:=\min\{d-x_0-\eta,\frac\ell4\}>0$.  We then have
  \begin{align}
    x_\mu^+(t_1)\leq x_0+\eta\leq d-\d \qquad\qquad %
    \text{for $\mu\in(0,\frac{\mu_1}2)$,}
  \end{align}
  i.e., the label $m_*+\mu$ has moved by at least $\d$ until the time $t_1$.
  By Proposition \ref{prp-quantile-dynamics}\ref{eq-quant-reg}, for a.e.\
    such $\mu$ the trajectories $x_\mu^\pm$ are continuous, and we let
  $\tau_\mu \in (0,t_1]$ be the first time at which one of them has moved by
  $\d$.  On $[0,\tau_\mu]$ both labels have moved by at most $\d$, and hence
  \begin{align}
    L_\mu(r) \ \geq \ L_\mu(0)-2\d \ \geq \ \frac\ell2
    \qquad\qquad \FA{r\in[0,\tau_\mu]}.
  \end{align}

  \medskip

  \textit{Step 2: Height bound.} Let
  $\mu_2:=\min\{\frac{\mu_1}2,\frac{\sigma_0\ell}4\}$. We claim
  \begin{align}\label{eq-dry-time-height}
    \int_0^{\tau_\mu}h(r,x_\mu^\pm(r))^{k-1}\ dr \ \leq \ C\,\Phi_\alpha(\mu)
    \qquad\qquad \FA{\mu\in(0,\mu_2).}
  \end{align}
  Let $r\in[0,\tau_\mu]$ be such that \eqref{eq-height-cond} holds at the time
  $r$. Since the interval $[x_\mu^-(r),x_\mu^+(r)]$ has mass $2\mu$ and length
  at least $\frac\ell2$, it contains a point $z$ with
  $h(r,z)\leq\frac{4\mu}\ell\leq\sigma_0$, and the mass between $z$ and
  $x_\mu^\pm(r)$ is at most $2\mu$. Hence, either
  $h(r,x_\mu^\pm(r))\leq\frac{8\mu}\ell$, or \eqref{eq-height-cond} applies with
  $q\leq2\mu$. Since $k\geq2$, $\Phi_\alpha$ is nondecreasing,
  $\Phi_\alpha(2\mu)\leq2\Phi_\alpha(\mu)$ and $\mu\leq\Phi_\alpha(\mu)$, in both
  cases
  \begin{align}
    h(r,x_\mu^\pm(r))^{k-1} \ \leq \ C\big(1+A(r)\big)\,\Phi_\alpha(\mu).
  \end{align}
  Since $A\in L^1(0,T)$, integration in time yields \eqref{eq-dry-time-height}.

  \medskip

  \textit{Step 3: Conclusion.}  For a.e.\ $\mu\in(0,\mu_2)$, at the time
  $\tau_\mu$ one of the labels $m_*\pm\mu$ has moved by $\d$. Since the estimate
  below is symmetric in the two labels, we may assume that this is the label
  $m_*+\mu$, i.e., $|x_\mu^+(\tau_\mu)-x_\mu^+(0)|=\d$. By Lemma
  \ref{lem-time-height} with $k$ in place of $n$ on
  $[0,\tau_\mu]$ and by \eqref{eq-dry-time-height} we have
  \begin{align}
    \d^2 \ %
    &= \ |x_\mu^+(\tau_\mu)-x_\mu^+(0)|^2 \ %
    \leq \ \int_0^{\tau_\mu}h(r,x_\mu^+(r))^{k-1}\ dr \int_0^{\tau_\mu}\frac{X_t(r,m_*+\mu)^2}{h(r,x_\mu^+(r))^{k-1}}\ dr
     \\ %
    &\upref{eq-dry-time-height}\leq \ C\Phi_{\alpha}(\mu)\int_0^{\tau_\mu}\frac{X_t(r,m_*+\mu)^2}{h(r,x_\mu^+(r))^{k-1}}\ dr.
  \end{align}
  In particular,
  \begin{align}
    \int_0^T\frac{X_t(r,m_*-\mu)^2}{h(r,x_\mu^-(r))^{k-1}}\ dr
    +\int_0^T\frac{X_t(r,m_*+\mu)^2}{h(r,x_\mu^+(r))^{k-1}}\ dr
    \ \geq \ \frac{\d^2}{C\Phi_{\alpha}(\mu)}.
  \end{align}
  We integrate over $\mu\in(0,\mu_2)$. By Proposition
  \ref{prp-quantile-dynamics}\ref{eq-quant5} with $k$ in place of $n$ and
  by \eqref{Phinfty} we get
  \begin{align}
    \AA_{k}(h,j;0,T) \ %
    = \ \int_0^T\int_0^M
    \frac{X_t(t,m)^2}{h(t,X(t,m))^{k-1}} \ dm dt \ %
    \geq \ c\,\d^2\int_0^{\mu_2}\frac{d\mu}{\Phi_{\alpha}(\mu)}
    \ = \ \infty,
  \end{align}
  which contradicts the finiteness of the action.

  \medskip

  \textit{Unbounded dry components.} Let $D=(-\infty,d)$ be a dry component,
    i.e., $d=\min\spt h_0$; a dry component $(c,\infty)$ is treated by
    reflection. Then $m_*=0$, and we only consider the labels
  $x_\mu^+(t):=X(t,\mu)$. In Step 1 we only require
    $[x_0-\eta,x_0+\eta]\subset D$, only the first case occurs, since $F\geq0$,
  and we let $\tau_\mu$ be the first time at which $x_\mu^+$ has moved by
  $\d:=d-x_0-\eta$. We consider $\mu\in(0,\frac{\mu_1}2)$. The mass to the left
  of $x_\mu^+(r)$ is $\mu$ for all $r$, and $h(r,z)\to0$ as
  $z\to-\infty$. Hence, \eqref{eq-height-cond} with $z$ far to the left yields
  $h(r,x_\mu^+(r))^{k-1}\leq A(r)\Phi_\alpha(\mu)$, and
  \eqref{eq-dry-time-height} follows by integration in time. The rest of the
  proof is the same, with only the label $\mu$ instead of the two labels
  $m_*\pm\mu$.
\end{proof}
The criteria in Theorem \ref{thm-pinning} yield
the height bound \eqref{eq-height-cond}.
\begin{lemma}[Height bounds] \label{lem-height-cond} %
  Let $(h,j)$ be a finite-action pair.
  \begin{enumerate}
  \item \label{it-height-hoelder} %
    If $\DS\int_0^T[h(t)]_{C^{0,\ang}(\R)}^{\frac 1\ang}\,dt<\infty$ for some
    $\ang\in[\frac12,1]$, then
    \eqref{eq-height-cond} holds with $k=2+\frac1\ang$, with $\alpha=0$,
    with every $\sigma_0>0$ and with
    $A:=2^{1+1/\ang}[h]_{C^{0,\ang}(\R)}^{1/\ang}$.
  \item \label{it-height-slope} %
    Suppose that there are $\alpha\in[0,1]$, $\sigma>0$ and $S\in L^1(0,T)$
    such that for a.e.\ $t\in(0,T)$
    \begin{align}\label{eq-slope-cond-sigma}
      |h_x(t,x)| \ \leq \ S(t)\Big(1+\ln\frac{\sigma}{h(t,x)}\Big)^{\alpha}
      \qquad\qquad \text{for a.e.\ $x\in\R$ with $0<h(t,x)<\sigma$.}
    \end{align}
    Then \eqref{eq-height-cond} holds with $k=3$, the same $\alpha$,
    $A:=C(1+S)$ and $\sigma_0:=\frac\sigma2$, where $C$ also depends on
    $\sigma$ and $H_*$. In particular, this applies if condition
    \ref{it-pin-slope} of Theorem \ref{thm-pinning} holds, with $\alpha=1$,
    $\sigma=1$ and
    $S(t):=\big\|h_x(t)/(1+|\ln h(t)|)\big\|_{L^\infty(\R)}$.
  \item \label{it-height-entropy} %
    If condition \ref{it-pin-entropy} of Theorem \ref{thm-pinning} holds, then \eqref{eq-height-cond}
    holds with $k=3$, $\alpha=\frac13$, $A:=C\KK(h)^{\frac13}$ and every
    $\sigma_0>0$.
  \end{enumerate}
\end{lemma}
\begin{proof}
  Let $t\in(0,T)$, let $x,z\in\R$ with
  $h(t,z)\leq\min\{\frac12h(t,x),\sigma_0\}$, and let $q$ be the mass of
  $h(t)$ between $z$ and $x$. We may assume $h(t,x)>0$.

  \medskip

  \textit{\ref{it-height-hoelder}:} The function
  $t\mapsto[h(t)]_{C^{0,\ang}(\R)}$ is lower semicontinuous, since $h$ is
  continuous, and hence measurable. Let $x_*$ be the point between $z$ and $x$
  closest to $x$ with $h(t,x_*)=\frac12h(t,x)$. Then $|x-x_*|\leq\frac{2q}{h(t,x)}$
  by \eqref{intmass}, and hence
  \begin{align}
    \frac12h(t,x) \ \leq \ [h(t)]_{C^{0,\ang}(\R)}|x-x_*|^\ang \ %
    \leq \ [h(t)]_{C^{0,\ang}(\R)}\Big(\frac{2q}{h(t,x)}\Big)^\ang.
  \end{align}
  This yields
  $h(t,x)^{1+1/\ang}\leq2^{1+1/\ang}[h(t)]_{C^{0,\ang}(\R)}^{1/\ang}q=A(t)\Phi_0(q)$,
  i.e., \eqref{eq-height-cond} with $k=2+\frac1\ang$.

  \medskip

  \textit{\ref{it-height-slope}:} Let $t$ be such that \eqref{eq-slope-cond-sigma}
  holds and $S(t)<\infty$, and let $y:=\min\{h(t,x),\sigma\}$; then
  $h(t,z)\leq\frac y2$. Let $x_2$ be the point between $z$ and $x$ closest to
  $z$ with $h(t,x_2)=y$, and let $x_1$ be the point between $z$ and $x_2$
  closest to $x_2$ with $h(t,x_1)=\frac y2$. Between $x_1$ and $x_2$ we have
  $\frac y2<h(t,\cdot)<y\leq\sigma$, and hence $\ln\frac\sigma{h(t,\cdot)}\leq\ln\frac{2\sigma}y$
  there. Since $h(t)\in H^1(\R)$, the function $h(t)^2$ is absolutely
  continuous, and by \eqref{eq-slope-cond-sigma} we get
  \begin{align}
    \frac34y^2 \ = \ \big|h(t,x_2)^2-h(t,x_1)^2\big| \ %
    \leq \ 2\,\Big|\int_{x_1}^{x_2}h|h_x|\ d\xi\Big| \ %
    \leq \ 2S(t)\Big(1+\ln\frac{2\sigma}y\Big)^{\alpha}q.
  \end{align}
  If $y\geq\frac{2\sigma q}M$, then $\frac{2\sigma}y\leq\frac Mq$ and hence
  $y^2\leq\frac83S(t)\Phi_\alpha(q)$. Otherwise,
  $y^2<\frac{4\sigma^2}{M^2}q^2\leq\frac{4\sigma^2}Mq\leq\frac{4\sigma^2}M\Phi_\alpha(q)$.
  Since $h(t,x)\leq\kappa y$ with $\kappa:=\max\{1,\frac{H_*}\sigma\}$, we get
  $h(t,x)^2\leq C(1+S(t))\Phi_\alpha(q)$.

  \medskip

  \textit{\ref{it-height-entropy}:} If $\KK(h(t))<\infty$, which holds for a.e.\
  $t$, then Proposition \ref{prp-staticII}\ref{eq-static-estimate} applied to
  $h(t)$ yields $h(t,x)^2\leq C\KK(h(t))^{\frac13}\Phi_{1/3}(q)$. Since
  $\KK(h)^{\frac13}\in L^3(0,T)\subset L^1(0,T)$, this proves the claim.
\end{proof}

We can now give the proof of Theorem~\ref{thm-pinning} and Corollary~\ref{cor-energy}.
\begin{proof}[Proof of Theorem~\ref{thm-pinning}]
  By conservation of mass we may assume $h_0\not\equiv0$. By Lemma
    \ref{lem-height-cond}, the height bound \eqref{eq-height-cond} holds with
    $k=2+\frac1{\ang_n}=\min\{n,4\}$ under condition \ref{it-pin-hoelder} (part
    \ref{it-height-hoelder} with $\ang=\ang_n$), and with $k=3$ under condition
    \ref{it-pin-slope} or \ref{it-pin-entropy} (parts \ref{it-height-slope},
    \ref{it-height-entropy}). In all cases $k\in[3,\min\{n,4\}]\subset[2,n]$.
  By Proposition \ref{prp-dry} we have $\spt h(t)\subset\spt h_0$ for all
  $t\in[0,T]$. For the converse inclusion we use time reversal: For fixed
  $t\in(0,T]$ let $\tilde{h}(\tau,x):=h(t-\tau,x)$ and
  $\tilde{j}(\tau,x):=-j(t-\tau,x)$ for $\tau\in [0,t]$. Then
  $(\tilde{h}, \tilde{j})$ is a finite-action pair on $(0,t)\times\R$ with
  initial data $h(t)$ and each of the conditions
  \ref{it-pin-hoelder}--\ref{it-pin-entropy} of Theorem \ref{thm-pinning} holds
  for $(\tilde h,\tilde j)$ if it holds for $(h,j)$, since these conditions are
  invariant under time reversal. Hence, by Lemma \ref{lem-height-cond} the
  height bound \eqref{eq-height-cond} also holds for $(\tilde h,\tilde
  j)$. Proposition \ref{prp-dry} applied to $(\tilde h,\tilde j)$ yields
  $\spt h_0=\spt\tilde h(t)\subset\spt\tilde h(0)=\spt h(t)$.
\end{proof}
\begin{proof}[Proof of Corollary~\ref{cor-energy}]
  By \eqref{eq-hoelder-energy} and since $\ang_n=\frac12$ for $n\geq4$,
    condition \ref{it-pin-hoelder} of Theorem \ref{thm-pinning} holds, and the
    assertion follows from Theorem \ref{thm-pinning}.
\end{proof}

\section[Pinning for vanishing-wetting solutions]{Pinning for vanishing-wetting solutions}\label{sec-vw}

In this section, we prove Theorem \ref{thm-vanwet} concerning pinning of
vanishing-wetting solutions to the thin-film equation with mobility exponent
$n\geq3$. The proof proceeds in several steps: In Section \ref{sec-vw-existence}
we derive a priori estimates for the approximate solutions $h_\eps$ and pass to
the limit $\eps\to0$; this also yields the existence of a vanishing-wetting
solution. In Section \ref{sec-vw-dry} we show non-expansion of the support for
$n\in[3,4)$, i.e., dry regions remain dry; this is the main new step. In
Section \ref{sec-vw-proof} we give the proof of Theorem \ref{thm-vanwet}, using
the non-shrinking of the support from
\cite[Theorem~4.1]{BerettaBertschDalPasso1995}. The construction of the approximate solutions
$h_\eps$ is standard and is given in Appendix \ref{app-exist}. Throughout this
section, we fix $T>0$.  All constants below may depend on $T$, $I$, $n$, $h_0$,
and the dry component under consideration, but not on $\eps$, the mass labels
or the times. Further dependencies are indicated by an index.

\subsection{Approximate solutions and their limits}\label{sec-vw-existence}

Let  $h_0\in H^1(I)$ be nonnegative as in Theorem
\ref{thm-vanwet}. If $h_0\equiv0$, the assertions of Theorem \ref{thm-vanwet}
are trivial. In Sections \ref{sec-vw-existence} and \ref{sec-vw-dry} we hence
assume
\begin{align}\label{eq-vw-geom}
  h_0\not\equiv0, \qquad \spt h_0\Subset I=(-L,L),
  \qquad
  \Omega_0:=\{h_0>0\}.
\end{align}
We do not need an assumption on the entropy of $h_0$.

\medskip

The precursor will have the constant height $\eps\in (0,1)$ on
$I\setminus\Omega_0$.  We construct positive approximate solutions for
$n\geq3$ and identify their vanishing-wetting limits. We use a regularization of
the mobility given by
\begin{align}\label{eqmobeps}
  f_\eps(s) \ %
  := \ \frac{s^{n+4}}{\eps^2 s^n+s^4} \ %
  = \ \Big(\frac1{s^n}+\frac{\eps^2}{s^4} \Big)^{-1}.
\end{align}
In particular, $0<f_\eps(s)\leq s^n$ and $f_\eps(s)\to s^n$ locally uniformly on
$(0,\infty)$ as $\eps\to 0$.  We consider
\begin{align}\label{eq-pde-eps}
  \begin{TC}
    \p_t h_\eps+j_{\eps,x} \ = \ 0,
    \quad
    j_\eps \ = \ f_\eps(h_\eps)h_{\eps,xxx}
  &\text{in }(0,\infty)\times I, \\
  \label{eq-pde-eps-bc}
  h_{\eps,x} \ = \ 0,
    \quad
    j_\eps \ = \ 0,
  &\text{on }(0,\infty)\times\p I,
  \end{TC}
\end{align}
and $h_\eps(0)=h_{0,\eps}$ for some regularized initial data. The regularized
equation still has adapted energy and entropy dissipation identities. We define
\begin{align}\label{def-DHG-eps}
  \DD_{\eps,I}(h_\eps,j_\eps) \ %
  &:= \ \int_I\frac{|j_\eps|^2}{f_\eps(h_\eps)}\ dx, \\
  \HH_{\eps,I}(h_\eps) \ %
  &:= \ \int_I G_\eps(h_\eps) \ dx \qquad \text{where} \quad %
    G_\eps(s) \ %
    := \ G(s) +\frac{\eps^2}{2s}.
\end{align}
We write $G:=G_n$ for the entropy density from Section \ref{sec-prelim}, i.e.,
$G(s)=\frac{s^{3-n}}{(n-2)(n-3)}$ for $n>3$ and $G(s)=-\ln s$ for $n=3$. For notational convenience, we also
write $\DD_\eps$ and $\HH_\eps$ for $\DD_{\eps,I}$ and $\HH_{\eps,I}$. The
approximation consists of smooth positive solutions with an exactly flat
precursor of height $\eps$ on the initially dry region.
\begin{lemma}[Approximation of the initial  data] \label{lem-startapprox} %
  Let $n\geq3$ and suppose that $h_0$ satisfies \eqref{eq-vw-geom}. Then for
  $\eps \in (0,1)$ there is a family of functions $h_{0,\eps}\in\ciiL{\OL I}$
  such that
  \begin{enumerate}
  \item \label{eq-vw-initheight} %
    $h_{0,\eps}\geq\eps$ \text{ on } I \text{ and } $h_{0,\eps} \ = \ \eps$ \ \text{on
    }$I\setminus\Omega_0$, \qquad
  \item \label{eq-vw-initcon} As $\eps\to 0$, we have
  \begin{equation}
    h_{0,\eps}\to h_0 \quad \text{ in }H^1(I) \quad \text{ and } \quad \EE(h_{0,\eps}) \to \EE(h_0).
  \end{equation}
  \end{enumerate}
  Moreover, for $\eps\in (0,\frac1e)$ every function $h_{0,\eps}$ with $h_{0,\eps}\geq\eps$ on $I$ satisfies $\HH_{\eps,I}(h_{0,\eps}) \leq C\omega_\eps$, where $C$ only depends on $n$ and $I$ and
  \begin{align}\label{eq-def-omega}
    \omega_\eps \ := \ \eps^{3-n} \quad\text{if $n>3$,} \qquad\qquad %
    \omega_\eps \ := \ |\ln\eps| \quad\text{if $n=3$.}
  \end{align}
\end{lemma}
\begin{proof}
  For $\d>0$ the function $(h_0-\d)_+$ belongs to $H^1(I)$, its support
  $\{h_0\geq\d\}$ is a compact subset of the open set $\Omega_0$, and
  $(h_0-\d)_+\to h_0$ in $H^1(I)$ as $\d\to0$. By mollification we can hence
  choose nonnegative functions
  $g_k\in C_c^\infty(\Omega_0)$ such that
  \(g_k\to h_0\) in \(H^1(I)\).
  We choose $k=k(\eps)$ with
  \(
    \|g_{k(\eps)}-h_0\|_{H^1(I)}\leq\eps
  \) and set
  \(
    h_{0,\eps}:=\eps+g_{k(\eps)}.
  \)
  Since $g_{k(\eps)}\geq0$ and
  $g_{k(\eps)}\in C_c^\infty(\Omega_0)$, we have that the properties in \ref{eq-vw-initheight} hold.
  Moreover, as $\eps\to 0$ we have
  \begin{align}
    \|h_{0,\eps}-h_0\|_{H^1(I)}
    &\leq
    \|g_{k(\eps)}-h_0\|_{H^1(I)}
    +\eps |I|^{1/2}
    \to 0,\\
    \EE(h_{0,\eps})
    &=\frac12\int_I |g_{k(\eps),x}|^2\,dx
    \to 
    \frac12\int_I |h_{0,x}|^2\,dx
    =\EE(h_0).
  \end{align}
Finally, since $h_{0,\eps}\geq\eps$ on $I$ and $G_\eps$ is decreasing,
\begin{align}
  \HH_{\eps,I}(h_{0,\eps})
  &=\int_I G_\eps(h_{0,\eps})\,dx
  \leq |I|G_\eps(\eps)
  =|I|\Big(
    \frac{\eps^{3-n}}{(n-2)(n-3)}
    +\frac{\eps}{2}
  \Big)
  \leq C\eps^{3-n},
\end{align}
where we have used $0<\eps<1$ and $n>3$. For $n=3$ we have $G_\eps(\eps)=|\ln\eps|+\frac\eps2\leq2|\ln\eps|$ for $\eps\in(0,\frac1e)$. This completes the proof.
\end{proof}
Note that the global entropy $\HH_{\eps,I}(h_{0,\eps})$ is not bounded as
$\eps\to0$, since the contribution of the flat precursor is of order
$\omega_\eps$.

\medskip

In the following we consider a sequence $\eps\to0$, initial data
  $h_{0,\eps}\in\ciiL{\OL I}$ which satisfy \ref{eq-vw-initheight} and
  \ref{eq-vw-initcon} of Lemma \ref{lem-startapprox}, and smooth, strictly
  positive solutions $h_\eps$ of \eqref{eq-pde-eps} with $h_\eps(0)=h_{0,\eps}$
  and flux $j_\eps=f_\eps(h_\eps)h_{\eps,xxx}$; here and below, $\eps$ always ranges over this sequence. We
  call $h_\eps$ \emph{approximate solutions} for $h_0$. Since convergence in
  $H^1(I)$ implies convergence of the energy, this is precisely the setting of
  Definition \ref{def-vw}, and the results of this section apply to every
  vanishing-wetting solution and not only to the one constructed below. For the
  non-expansion of the support in Section \ref{sec-vw-dry} we need two of the
  following estimates: a uniform bound on the transport action and a bound on
  the entropy dissipation, which is not uniform in $\eps$, since the precursor
  carries an entropy of order $\omega_\eps$.
\begin{proposition}[A priori estimates] \label{lem-vw-est}
  Let $n\geq3$ and let $h_\eps$ be approximate solutions for $h_0$. Then for every $T>0$ and $\eps\in(0,\frac1e)$ we
  have
  \begin{enumerate}
  \item\label{eq-Meps} $\MM(h_\eps(T)) \ = \ \MM(h_{0,\eps})$,
  \item\label{eq-diss-eps}
    $\DS \EE(h_\eps(T))+\int_0^T\DD_\eps(h_\eps(t),j_\eps(t))\ dt \ = \
    \EE(h_{0,\eps})$,
  \item\label{eq-entdiss-eps}
    $\DS \HH_\eps(h_\eps(T))+\int_0^T\KK(h_\eps(t))\ dt \ = \ \HH_\eps(h_{0,\eps})$,
  \item\label{eq-supbound}
    $\DS \NIL{h_\eps}{(0,T)\times I} +\|\p_t h_\eps\|_{L^2(0,T;H^1(I)^*)} +\NPL{j_\eps}{2}{(0,T)\times I}\ \leq
    \ C$,
  \item\label{eq-eps-action}
    $\DS \AA_n(h_\eps,j_\eps;0,T) \ \leq \ C$,
  \item\label{eq-eps-K}
    $\DS \int_0^T\KK(h_\eps(t))\ dt \ \leq \ C\omega_\eps$ with $\omega_\eps$
    from \eqref{eq-def-omega}.
  \end{enumerate}
  Here $C$ does not depend on $\eps$ and $T$.
\end{proposition}
\begin{proof}
  \textit{\ref{eq-Meps}--\ref{eq-entdiss-eps}:} Since $h_\eps$ is smooth and
  strictly positive, the identities follow as in Lemma
  \ref{lem-formal-identities} by integrating the equation and by testing with
  $-h_{\eps,xx}$ and $G_\eps'(h_\eps)$, since
  $G_\eps''(s)=\frac{s}{f_\eps(s)}$; all boundary terms vanish by
  \eqref{eq-pde-eps}.

  \medskip

  \textit{\ref{eq-supbound}:} We have
  $|h(x)|\leq|I|^{-1}|\int_Ih\,dx|+|I|^{\frac12}\NPL{h_x}{2}{I}$ for
  $h\in H^1(I)$, and $\MM(h_{0,\eps})$ and $\EE(h_{0,\eps})$ are bounded uniformly
  in $\eps$ by \ref{eq-vw-initcon} of Lemma \ref{lem-startapprox}. Hence,
  \ref{eq-Meps} and \ref{eq-diss-eps} yield
  \begin{align}
    H_* \ := \ \sup_\eps\NIL{h_\eps}{(0,\infty)\times I} \ < \ \infty.
  \end{align}
  Since $f_\eps(s)\leq s^n$, we get
  \begin{align}
    \int_0^T\int_Ij_\eps^2\ dxdt \ %
    \leq \ \NIL{f_\eps(h_\eps)}{(0,\infty)\times I}\int_0^T\DD_\eps(h_\eps,j_\eps)\ dt \ %
    \leq \ H_*^n\EE(h_{0,\eps}).
  \end{align}
  This is also a bound for $\p_th_\eps$, since
  $\langle\p_t h_\eps,\varphi\rangle=\int_Ij_\eps\varphi_x\,dx$ for
  $\varphi\in H^1(I)$.

  \medskip

  \textit{\ref{eq-eps-action}:} Since $f_\eps(s)\leq s^n$, by
  \ref{eq-diss-eps} we have
  \begin{align}
    \AA_n(h_\eps,j_\eps;0,T)
    \ = \
    \iint_{I \times [0,T]}\frac{|j_\eps|^2}{h_\eps^n}\ dx\ dt
    \ \leq \
    \int_0^T\DD_\eps(h_\eps(t),j_\eps(t))\ dt
    \ \leq \
    \EE(h_{0,\eps}) \ \leq \ C.
  \end{align}

  \medskip

  \textit{\ref{eq-eps-K}:} By \ref{eq-entdiss-eps} we have
  $\NPL{\KK(h_\eps)}{1}{(0,T)} = \HH_{\eps,I}(h_{0,\eps})-\HH_{\eps,I}(h_\eps(T))$, and
  $\HH_{\eps,I}(h_{0,\eps})\leq C\omega_\eps$ by Lemma
  \ref{lem-startapprox}. For $n>3$ we have
  $G_\eps\geq0$ and hence $\HH_{\eps,I}(h_\eps(T))\geq0$. For $n=3$ we have
  $G_\eps(s)\geq-\ln s$ and hence
  $\HH_{\eps,I}(h_\eps(T))\geq-|I|\ln_+\NIL{h_\eps(T)}{I}\geq-C$ by
  \ref{eq-supbound}. Since $\omega_\eps\geq1$, the assertion follows.
\end{proof}
The existence of the approximate solutions is standard:
\begin{proposition}[Existence of approximate solutions] \label{prp-vw-exist}
  Let $n\geq3$, $\eps\in(0,1)$ and let $h_{0,\eps}\in\ciiL{\OL I}$ with
  $h_{0,\eps}\geq\eps$ on $I$ be constant in a neighbourhood of $\p I$. Then
  problem \eqref{eq-pde-eps} with
  $h_\eps(0)=h_{0,\eps}$ has a solution
  $h_\eps\in C^\infty([0,\infty)\times\OL I)$ which is strictly positive: There
  is $c_\eps>0$ with $h_\eps\geq c_\eps$ on $[0,\infty)\times\OL I$.
\end{proposition}
Proposition \ref{prp-vw-exist} applies in particular to the initial data from
Lemma \ref{lem-startapprox}, since $\spt h_0\Subset I$. The construction is the
one of \cite[Sections~2, 4 and 6]{BernisFriedman1990}, see also
\cite[Section~3]{BertozziPugh1996} for periodic boundary conditions and
\cite[Section~1, p.~181]{BerettaBertschDalPasso1995}, where the same regularization is
used. For the convenience of the reader we give the proof in Appendix
\ref{app-exist}.

\medskip

We now pass to the limit $\eps\to0$.
\begin{proposition}[Compactness and limit] \label{thm-vw-vsol} %
 
  Let $n\geq3$ and let $h_\eps$ be approximate solutions for $h_0$. Then there are a subsequence $\eps\to0$ and functions $h$,
  $j$ on $(0,\infty)\times I$ such that for all $T>0$ we have
  \begin{enumerate}
  \item \label{eq-compactness} %
    $\DS h_\eps\to h \ %
    \text{in }C([0,T] \times \OL I), \quad h_\eps\wtos h \ %
    \text{in }L^\infty(0,T;H^1(I)), \quad j_\eps\wto j \ %
    \text{in }L^2((0,T)\times I)$.
  \item \label{eq-compactness2} %
    $h_\eps\wto h$ in $L_t^2H_x^3(Q)$ for every compact $Q\CUS\{h>0\}$.
  \item \label{eq-limcont} %
    $j \ = \ h^n h_{xxx}$ a.e. on $\{h>0\}$ and $j=0$ a.e. on $\{h=0\}$.
  \item \label{eq-limweak} %
    $h\geq0$, $h\in C^0([0,T];L^1(I))\cap L^\infty(0,T;H^1(I))$ and
    \begin{align}\label{eq-limweak-form}
      \iint_{I \times [0,T]}(h\varphi_t+j \varphi_x)\ dxdt
      +\int_Ih_0\varphi(0,\cdot)\ dx \ = \ 0 \qquad \FA{\varphi\in C_c^\infty([0,T)\times\OL I)}.
    \end{align}
  \item \label{eq-limene} %
    $\DS \frac12\int_I h_x(T)^2\,dx+\iint_{\{h>0\}}h^nh_{xxx}^2\,dxdt\ \le\ \frac12\int_I h_{0,x}^2\,dx$.
  \end{enumerate}
  In particular, $h$ is a vanishing-wetting solution in the sense of
  Definition \ref{def-vw} with initial data $h_0$.
\end{proposition}
\begin{proof}
  \textit{\ref{eq-compactness}:} By Proposition
  \ref{lem-vw-est}\ref{eq-diss-eps},\ref{eq-supbound} the sequence $h_\eps$ is
  bounded in $L^\infty(0,T;H^1(I))$, $\p_th_\eps$ is bounded in
  $L^2(0,T;H^1(I)^*)$ and $j_\eps$ is bounded in $L^2((0,T)\times I)$. Since
  $H^1(I)\CUS C^0(\OL I)\subset H^1(I)^*$, the assertion follows from
  \cite[Corollary~4]{Simon1987} and a diagonal argument in $T\in\N$.

  \medskip

  \textit{\ref{eq-compactness2}, \ref{eq-limcont}:} Let $Q\CUS\{h>0\}$ be
  compact. Since $h_\eps\to h$ uniformly, there is $c_Q>0$ such that
  $h_\eps\geq c_Q$ on $Q$ for all $\eps \ll 1$. Hence
  $f_\eps(h_\eps)\geq c_Q'$ on $Q$. The energy dissipation therefore gives
  \begin{align}
    \int_Q|h_{\eps,xxx}|^2\ dx dt \ \leq \ C_Q.
  \end{align}
  Together with the uniform $H^1$ bound this yields \ref{eq-compactness2}.
  Moreover, $f_\eps(h_\eps)\to h^n$ uniformly on $Q$, and therefore
  $j_\eps \ = \ f_\eps(h_\eps)h_{\eps,xxx} \ \wto \ h^nh_{xxx}$ weakly in
  $L^2(Q)$.  Comparison with the weak limit of $j_\eps$ proves $j=h^nh_{xxx}$
  a.e. on $Q$. Since $Q\CUS\{h>0\}$ was arbitrary, the first assertion in
  \ref{eq-limcont} follows. For the second assertion let $\eta>0$ and
  $U_\eta:=\{(t,x)\in(0,T)\times I:h(t,x)<\eta\}$. For $\eps \ll 1$ we have
  $h_\eps<2\eta$ on $U_\eta$ and hence, since $f_\eps(s)\leq s^n$,
  \begin{align}
    \iint_{U_\eta}j_\eps^2\ dxdt \ %
    \leq \ (2\eta)^n\int_0^T\DD_\eps(h_\eps,j_\eps)\ dt \ %
    \leq \ (2\eta)^n\EE(h_{0,\eps}).
  \end{align}
  By weak lower semicontinuity,
  \begin{align}
    \iint_{\{h=0\}}j^2\,dxdt\leq\iint_{U_\eta}j^2\,dxdt\leq C\eta^n 
  \end{align}
  for all $\eta>0$, and hence $j=0$ a.e. on $\{h=0\}$.

  \medskip

  \textit{\ref{eq-limweak}:} Nonnegativity and the regularity of $h$ follow
  from \ref{eq-compactness}. Since $h_\eps$ is a
  smooth solution of \eqref{eq-pde-eps} with $j_\eps=0$ on $\p I$, for all
  $\varphi\in C_c^\infty([0,T)\times\OL I)$ we have
  \begin{align}
    \iint_{I \times [0,T]}(h_\eps\varphi_t+j_\eps \varphi_x)\ dxdt
    +\int_Ih_{0,\eps}\varphi(0,\cdot)\ dx \ = \ 0.
  \end{align}
  By \ref{eq-compactness}, \ref{eq-limcont} and $h_{0,\eps}\to h_0$ we can pass
  to the limit and get \eqref{eq-limweak-form}.

  \medskip

  \textit{\ref{eq-limene}:} Let $Q\CUS\{h>0\}\cap((0,T)\times I)$ be
  compact. Since $f_\eps(h_\eps)^{\frac12}\to h^{\frac n2}$ uniformly on $Q$ and
  $h_{\eps,xxx}\wto h_{xxx}$ in $L^2(Q)$, and since
  $h_\eps(T)\wto h(T)$ in $H^1(I)$, by weak lower semicontinuity and
  Proposition \ref{lem-vw-est}\ref{eq-diss-eps} we get
  \begin{align}
    \EE(h(T))+\iint_Qh^nh_{xxx}^2\ dxdt \ %
    &\leq \ \liminf_{\eps\to0}\Big(\EE(h_\eps(T))+\int_0^T\DD_\eps(h_\eps,j_\eps)\ dt\Big) \\
    &= \ \lim_{\eps\to0}\EE(h_{0,\eps}) \ = \ \EE(h_0).
  \end{align}
  Taking the supremum over $Q$ yields \ref{eq-limene}. Finally,
  the conditions of Definition \ref{def-vw} hold by the definition of
  approximate solutions and by \ref{eq-compactness}.
\end{proof}
Proposition \ref{thm-vw-vsol} has two consequences. First, with the initial data
from Lemma \ref{lem-startapprox} and the solutions from Proposition
\ref{prp-vw-exist} it yields the existence of a vanishing-wetting solution with
initial data $h_0$. Second, if $h$ is any vanishing-wetting solution with
initial data $h_0$, then the functions $h_\eps$ in Definition \ref{def-vw} are
approximate solutions for $h_0$ with $h_\eps\to h$ uniformly. Hence, $h$ is
the limit in Proposition \ref{thm-vw-vsol}, and
\ref{eq-compactness}--\ref{eq-limene} hold for $h$ and the corresponding flux
$j$.

\subsection{Non-expansion of the support}\label{sec-vw-dry}

In this section, we show that the limit $h$ from Proposition \ref{thm-vw-vsol}
vanishes on the initially dry region $I\setminus\spt h_0$. This open set is
the union of at most countably many disjoint open intervals,
\begin{equation}\label{eq-vw-dry-blocks}
  I\setminus\spt h_0 \ = \ \bigcup_kD_k.
\end{equation}
Two of these dry components touch $\p I$, namely $(-L,\min\spt h_0)$ and
$(\max\spt h_0,L)$; we call them boundary dry components. All other dry
components are called internal. We treat each dry component separately, so
that no assumption on their number is needed.
The idea is the same as in the proof of Proposition
\ref{prp-dry}: If the limit
$h(t_1)$ is positive at some point of $D_k$, then for $\eps \ll 1$ a fixed
amount of mass has entered $D_k$ at time $t_1$. Hence, all \emph{wet} mass
labels with mass distance $\mu\in(0,\mu_1)$ from the precursor on one side of
$D_k$ are displaced by a fixed distance. We estimate the action of these
labels from below. In contrast to Section \ref{sec-pinning}, the entropy
dissipation is not bounded uniformly in $\eps$, see Proposition
\ref{lem-vw-est}\ref{eq-eps-K}, and the height of the profile at the
labels is controlled in terms of
the mass $q_\mu$ between them, which contains the precursor mass
  $\eps|D_k|$.
For $n\in(3,4)$ the resulting integral over the mass labels is dominated by
$\mu\sim\eps$ and diverges algebraically as $\eps\to0$. For $n=3$ it diverges
only logarithmically, and all mass scales between $\eps$ and $1$ contribute.
We give the proof for the critical case $n=3$ and then describe the changes
for $n\in(3,4)$. Moreover,
the case
$n\in(3,4)$ cannot be reduced to $n=3$ by Lemma \ref{lem-reduction}, since the
bound on the entropy dissipation of the approximate solutions in Proposition
\ref{lem-vw-est}\ref{eq-eps-K} deteriorates like $\eps^{3-n}$; this is compensated only
by the full $n$-action.

\medskip

We use the notation
$H_* := \sup_\eps\NIL{h_\eps}{(0,\infty)\times I} \ < \ \infty$. We also
introduce
\begin{align}\label{eq-vw-lam}
  \Psi(q) \ := \ q\,\lam(q)^{\frac13}, \qquad\qquad %
  \text{where} \quad %
  \lam(q) \ := \ 1+\ln_+\frac{H_*|I|}{q}.
\end{align}
The function $\Psi$ replaces the function $\Phi_{1/3}$ from \eqref{eq-def-Phi} in the case
$n=3$. We note that $\Psi$ is
nondecreasing. Furthermore, since
$\frac{d}{dq}\lam(q)^{\frac23}=-\frac2{3\Psi(q)}$ for $q\in(0,H_*|I|)$, we have
\begin{align}\label{eq-vw-Psi-int}
  \int_{q_1}^{q_2}\frac{dq}{\Psi(q)} \ %
  = \ \frac32\Big(\lam(q_1)^{\frac23}-\lam(q_2)^{\frac23}\Big)
  \qquad\qquad \text{for $0<q_1<q_2\leq H_*|I|$.}
\end{align}

\begin{table}[t]
  \centering
  \renewcommand{\arraystretch}{1.3}
  \begin{tabular}{l|l|l}
    & Proposition \ref{prp-dry}, entropy case & Proposition \ref{prp-vw-dry} \\ \hline
    profiles & finite-action pair $(h,j)$ on $\R$ & smooth $h_\eps>0$ on $I = (-L,L)$ \\
    region $D$ & dry: $h_0=0$ & precursor: $h_{0,\eps}=\eps$ \\
    $F$ resp.\ $F_\eps$ on $D$ & constant $m_*$, $X$ jumps & slope $\eps$, $X_\eps$ smooth \\
    labels & $m_*-\mu$, $m_*+\mu$ & $A_\eps-\mu$, $B_\eps+\mu$ \\
    mass between labels & $2\mu$ & $q_\mu=2\mu+\eps\ell$ \\
    height estimate & Proposition \ref{prp-staticII} & Proposition \ref{lem-half-height} \\
    entropy dissipation & $\int_0^T\KK\,dt\leq C$ & $\int_0^T\KK\,dt\leq C|\ln\eps|$ \\
    height bound & $\int_0^{\tau_\mu}h^2\,dt\leq C\Phi_{\frac 13}(\mu)$
      & $\int_0^{\tau_\mu}h_\eps^2\,dt\leq C|\ln\eps|^{\frac13}\Psi(q_\mu)$ \\
    contradiction & $\int_0\frac{d\mu}{\Phi_{\frac 13}(\mu)}=\infty$
      & $|\ln\eps|^{-\frac13}\int_{\eps\ell}\frac{dq}{\Psi(q)}\to\infty$
  \end{tabular}
  \medskip
  \caption{Comparison of the proofs of Propositions \ref{prp-dry} and \ref{prp-vw-dry} for $n=3$.}
  \label{tab-dry-comparison}
\end{table}
\begin{proposition}[Dry regions remain dry] \label{prp-vw-dry}
  Let $n\in[3,4)$ and let $h$ be a vanishing-wetting solution with initial
    data $h_0$, with approximate solutions $h_\eps\to h$ as in Definition
    \ref{def-vw}. Then
  \begin{align}\label{eq-vw-dry}
    \spt h(t) \ \SUS \ \spt h_0 \qquad\qquad \FA{t\in[0,T]}.
  \end{align}
\end{proposition}
\begin{proof}
  The proof has the same three steps as the proof of Proposition
  \ref{prp-dry}. The differences are that the gap between the two label
  trajectories carries the mass $\eps\ell$ of the precursor, and that the
  entropy dissipation is of order $|\ln\eps|$. We give the proof for $n=3$ in
  Steps 1--4; the changes for $n\in(3,4)$ are described in Step 5.

  \medskip

  \textit{Setting.} Since $\spt h_0$ is closed, it suffices to show that
    $h(t)=0$ on every dry component in \eqref{eq-vw-dry-blocks}. Let $D=(c,d)$
  be one of the dry components in \eqref{eq-vw-dry-blocks} and $\ell:=d-c$. We
  first assume that $D$ is an internal dry component and set
  \begin{equation}\label{eq-vw-AB}
    A_\eps:=\int_{-L}^c h_{0,\eps}(x)\, dx,\qquad  B_{\eps}:=\int_{-L}^d  h_{0,\eps}(x)\, dx \ = \ A_\eps+\eps\ell.
  \end{equation}
  Let $F_\eps(t,x):=\int_{-L}^xh_\eps(t,y)\,dy$ and let $X_\eps(t,\cdot)$ be the
  inverse of $F_\eps(t,\cdot):\OL I\to[0,\MM(h_{0,\eps})]$. Since $h_\eps$ is smooth and strictly
  positive with $j_\eps=0$ on $\p I$, the Lagrange map $X_\eps$ is smooth with
  $\p_tX_\eps=\frac{j_\eps}{h_\eps}(t,X_\eps)$ and $\p_mX_\eps=\frac1{h_\eps(t,X_\eps)}$, and
  the action identity in Proposition~\ref{prp-quantile-dynamics}\ref{eq-quant5} and
  Lemma \ref{lem-time-height} hold for $X_\eps$ on $I$ by direct calculation. Let
  \begin{align}
      \mu_0 \ := \ \frac18\min \Big\{\int_{-L}^ch_0\,dx,\int_d^Lh_0\,dx \Big \} \ > \ 0
  \end{align}
  and let $\eps \ll 1$ so that $A_\eps-\mu, B_\eps+\mu$ $\in (0,\MM(h_{0,\eps}))$ for
  $\mu\in(0,\mu_0]$. For such $\mu$ we define
  \begin{align}
    x_\mu^-(t) := X_\eps(t,A_\eps-\mu), \quad
    x_\mu^+(t) := X_\eps(t,B_\eps+\mu), \quad
    L_\mu(t) := x_\mu^+(t)-x_\mu^-(t), \quad
    q_\mu := 2\mu+\eps\ell.
  \end{align}
  Then $q_\mu$ is the mass of $h_\eps(t)$ in $[x_\mu^-(t),x_\mu^+(t)]$.
  Furthermore, $x_\mu^-(0)<c< d < x_\mu^+(0)$, and in particular
  $L_\mu(0)>\ell$, cf.\ Figure \ref{fig-dry}. Since $h_\eps$ is smooth and
  positive, the functions $x_\mu^\pm$ are continuous in time.

  \medskip

  \textit{Step 1: A label enters the dry component $D$.} Arguing by contradiction
  we assume $h(t_1,x_0)>0$ for some $t_1\in(0,T]$ and $x_0\in D$. Then there is
  $\eta>0$ with $h(t_1)>0$ on $[x_0-\eta,x_0+\eta]\subset D$. Let
  \begin{align}
    \mu_1 \ := \ \int_{x_0-\eta}^{x_0+\eta}h(t_1,x)\ dx \ > \ 0.
  \end{align}
  After decreasing $\eta$ we may assume $\mu_1\leq8\mu_0$. We set
  $m_1^\eps:=F_\eps(t_1,x_0-\eta)$ and $m_2^\eps:=F_\eps(t_1,x_0+\eta)$. By the
  uniform convergence $h_\eps\to h$ we have $m_2^\eps-m_1^\eps\geq\frac{\mu_1}2$
  for $\eps \ll 1$. Since $B_\eps-A_\eps=\eps\ell<\frac{\mu_1}4$ for
  $\eps \ll 1$, we have
  \begin{align}
    m_2^\eps\geq B_\eps+\frac{\mu_1}8 \qquad\qquad \text{or} \qquad
    m_1^\eps\leq A_\eps-\frac{\mu_1}8.
  \end{align}
  By reflection we assume the first case. Let
  $\d:=\min\{d-x_0-\eta,\frac\ell4\}>0$. By the monotonicity of
  $X_\eps(t_1,\cdot)$ we then have
  \begin{align}
    x_\mu^+(t_1) \ \leq \ X_\eps(t_1,m_2^\eps) \ = \ x_0+\eta \ \leq \ d-\d
    \ < \ x_\mu^+(0)-\d
    \qquad\qquad \text{for $\mu\in(0,\tfrac{\mu_1}8)$,}
  \end{align}
  i.e., the label $B_\eps+\mu$ has moved by more than $\d$ until the time
  $t_1$. We let $\tau_\mu\in(0,t_1]$ be the first time at which one of the
  two trajectories $x_\mu^\pm$ has moved by $\d$. On $[0,\tau_\mu]$ both labels
  have moved by at most $\d$, and hence
  \begin{align}\label{eq-vw-gap}
    L_\mu(s) \ \geq \ L_\mu(0)-2\d \ \geq \ \frac\ell2
    \qquad\qquad \FA{s\in[0,\tau_\mu]}.
  \end{align}
  In particular, the precursor region between the two labels is not
  compressed to less than half of its length before the time $\tau_\mu$.

  \medskip

  \textit{Step 2: Height bound.} We claim that there is $C_*<\infty$ such that
  for $\eps \ll 1$ we have
  \begin{align}\label{eq-vw-height-wet}
    \int_0^{\tau_\mu}h_\eps(s,x_\mu^\pm(s))^2\ ds \ %
    \leq \ C_*\,|\ln\eps|^{\frac13}\Psi(q_\mu)
    \qquad\qquad \FA{\mu\in(0,\tfrac{\mu_1}8)}.
  \end{align}
  Let $s\in[0,\tau_\mu]$. By \eqref{eq-vw-gap} the interval
  $[x_\mu^-(s),x_\mu^+(s)]$ has mass $q_\mu$ and length at least
  $\frac\ell2$. Hence, it contains a point $z$ with
  $h_\eps(s,z)\leq\frac{2q_\mu}\ell$. We apply Proposition
  \ref{lem-half-height} with $x=x_\mu^\pm(s)$, $\eta=\frac{2q_\mu}{\ell}$ and
  with the mass $q\leq q_\mu$ between $z$ and $x$. Since
  $\NIL{h_\eps(s)}{I}\leq H_*$, and by the monotonicity of
  $q\mapsto q^{\frac12}\lam(q)^{\frac16}$, this yields
    \begin{align}\label{eq-vw-height-pointwise}
    h_\eps(s,x_\mu^\pm(s)) \ %
    \lupref{eq-half-height}\leq \ \Big(\frac4\ell+\frac1{|I|}\Big)q_\mu
    +3\KK(h_\eps(s))^{\frac16}q_\mu^{\frac12}\lam(q_\mu)^{\frac16}.
    \end{align}
    Application of H\"older's inequality with exponent $3$ and Proposition
    \ref{lem-vw-est}\ref{eq-eps-K} then yields
  \begin{align} \label{daffor} %
    \int_0^{\tau_\mu}h_\eps(s,x_\mu^\pm(s))^2\ ds \ %
    \lupref{eq-vw-height-pointwise}\leq \ CTq_\mu^2
    +C\,T^{\frac23}\NPL{\KK(h_\eps)}{1}{(0,T)}^{\frac13}\Psi(q_\mu) \ %
    \leq \ C_*\,|\ln\eps|^{\frac13}\Psi(q_\mu),
  \end{align}
  since $q_\mu^2\leq C\Psi(q_\mu)$ for $q_\mu\leq H_*|I|$ and since
  $|\ln\eps|\geq1$.

  \medskip

  \textit{Step 3: Conclusion.} Let $\mu\in(0,\frac{\mu_1}8)$. At the time
  $\tau_\mu$ one of the labels $A_\eps-\mu$ and $B_\eps+\mu$ has moved by
  $\d$. Since the estimate below is symmetric in the two labels, we may assume
  that this is the label $B_\eps+\mu$. By Lemma
  \ref{lem-time-height} with $n=3$ on
  $[0,\tau_\mu]$ and by \eqref{eq-vw-height-wet} we have
  \begin{align}
    \d^2 \ %
    = \ |x_\mu^+(\tau_\mu)-x_\mu^+(0)|^2 \ %
    \lupref{daffor}\leq \ C_*\,|\ln\eps|^{\frac13}\Psi(q_\mu)
    \int_0^{\tau_\mu}\frac{X_{\eps,t}(s,B_\eps+\mu)^2}{h_\eps(s,x_\mu^+(s))^2}\ ds.
  \end{align}
  In particular,
  \begin{align}\label{eq-vw-two-labels}
    \int_0^T\frac{X_{\eps,t}(s,A_\eps-\mu)^2}{h_\eps(s,x_\mu^-(s))^2}\ ds
    +\int_0^T\frac{X_{\eps,t}(s,B_\eps+\mu)^2}{h_\eps(s,x_\mu^+(s))^2}\ ds \ %
    \geq \ \frac{\d^2}{C_*\,|\ln\eps|^{\frac13}\Psi(q_\mu)}.
  \end{align}
  We integrate \eqref{eq-vw-two-labels} over $\mu\in(0,\frac{\mu_1}8)$. By the
  action identity from Proposition \ref{prp-quantile-dynamics}, by Proposition
  \ref{lem-vw-est}\ref{eq-eps-action} and with the substitution
  $q=q_\mu=2\mu+\eps\ell$ we get
  \begin{align}\label{eq-vw-action-lower}
    C \ %
    \geq \ \AA_3(h_\eps,j_\eps;0,T) \ %
    \geq \ \frac{\d^2}{2C_*}\,|\ln\eps|^{-\frac13}
      \int_{\eps\ell}^{\eps\ell+\frac{\mu_1}4}\frac{dq}{\Psi(q)} \ %
    \geq \ \frac{\d^2}{2C_*}\,|\ln\eps|^{-\frac13}
      \int_{\eps\ell}^{\frac{\mu_1}4}\frac{dq}{\Psi(q)}.
  \end{align}
  We have $\frac{\mu_1}4\leq2\mu_0\leq \MM(h_0)\leq H_*|I|$. By
  \eqref{eq-vw-Psi-int} and since $\lam(\eps\ell)\geq|\ln\eps|-C$, we get
  \begin{align}\label{eq-vw-div}
    |\ln\eps|^{-\frac13}\int_{\eps\ell}^{\frac{\mu_1}4}\frac{dq}{\Psi(q)} \ %
    \geq \ \frac32|\ln\eps|^{-\frac13}
    \Big((|\ln\eps|-C)^{\frac23}-\lam(\tfrac{\mu_1}4)^{\frac23}\Big)
    \ \to \ \infty \qquad\qquad \text{as $\eps\to0$}.
  \end{align}
  This contradicts \eqref{eq-vw-action-lower} and proves $h=0$ on
    $[0,T]\times D$.

  \medskip

  \textit{Step 4: Boundary dry components.} Let $D=(-L,d)$ with
  $d:=\min\spt h_0$; the other boundary dry component is treated by
  reflection. Let $\ell:=d+L$, $A_\eps:=0$ and $B_\eps:=\eps\ell$. We only
  consider the labels $x_\mu^+(t):=X_\eps(t,B_\eps+\mu)$ for
  $\mu\in(0,\mu_0]$ with $\mu_0:=\frac18\int_d^Lh_0\,dx$, and we set
  $L_\mu(t):=x_\mu^+(t)+L$ and $q_\mu:=\mu+\eps\ell$. Then
  $[-L,x_\mu^+(t)]$ carries the mass $q_\mu$, and $L_\mu(0)>\ell$. In Step 1
  only the first case occurs, since $m_1^\eps\geq0$, and we let $\tau_\mu$ be
  the first time at which $x_\mu^+$ has moved by $\d$. The rest of the proof
  is the same with the single label $B_\eps+\mu$ instead of the two labels.

  \medskip

  \textit{Step 5: The case $n\in(3,4)$.} The proof is the same with the weight
  $h_\eps^{n-1}$ instead of $h_\eps^2$, with the action $\AA_n$ instead of
  $\AA_3$, and with $\Psi$ replaced by
  $\Psi_n(q):=q^{\frac{n-1}2}\lam(q)^{\frac{n-1}6}$. Only two points change.
  First, in Step 2 we take the power $n-1\in(2,3)$ of
  \eqref{eq-vw-height-pointwise}, integrate over $(0,\tau_\mu)$ and use
  H\"older's inequality with exponent $\frac6{n-1}>1$. Since
  $\NPL{\KK(h_\eps)}{1}{(0,T)}\leq C\eps^{3-n}$ by Proposition
  \ref{lem-vw-est}\ref{eq-eps-K}, we get
  \begin{align}
    \int_0^{\tau_\mu}h_\eps(s,x_\mu^\pm(s))^{n-1}\ ds \ %
    &\leq \ CTq_\mu^{n-1}
    +C\,T^{\frac{7-n}6}\NPL{\KK(h_\eps)}{1}{(0,T)}^{\frac{n-1}6}\Psi_n(q_\mu) \\
    &\leq \ C_*\,\eps^{-\frac{(n-3)(n-1)}6}\Psi_n(q_\mu).
  \end{align}
  Hence, \eqref{eq-vw-height-wet}, \eqref{eq-vw-two-labels} and
  \eqref{eq-vw-action-lower} hold with $|\ln\eps|^{\frac13}\Psi$ replaced by
  $\eps^{-\frac{(n-3)(n-1)}6}\Psi_n$. Second, instead of \eqref{eq-vw-div} we
  use the monotonicity of $\Psi_n$ and
  $\lam(2\eps\ell)\leq C(1+|\ln\eps|)$ to get
  \begin{align} \label{34-use} %
    \eps^{\frac{(n-3)(n-1)}6}\int_{\eps\ell}^{\frac{\mu_1}4}\frac{dq}{\Psi_n(q)} \ %
    \geq \ \eps^{\frac{(n-3)(n-1)}6}\frac{\eps\ell}{\Psi_n(2\eps\ell)} \ %
    \geq \ c\,\eps^{-\frac{(n-3)(4-n)}6}(1+|\ln\eps|)^{-\frac{n-1}6}
    \ \to \ \infty,
  \end{align}
  where we have used $\frac{(n-3)(n-1)}6+1-\frac{n-1}2=-\frac{(n-3)(4-n)}6$.
  In contrast to the case $n=3$, the divergence is due to the single mass
  scale $q\sim\eps$.
\end{proof}

  \begin{remark}[Quantitative bound and other approximations] \label{rem-vw-dry} \text{} %
  \begin{enumerate}
  \item The proof of Proposition \ref{prp-vw-dry} is quantitative: Let
      $\bar\mu\in(0,\mu_0]$. For $\eps\ll1$, the mass labels at mass distance
      $\mu\geq\bar\mu$ from the precursor enter the dry region within the time
      $T$ by at most $C_{\bar\mu}|\ln\eps|^{-\frac16}$ if $n=3$ and by at most
      $C_{\bar\mu}\eps^{\frac{(n-3)(4-n)}{12}}|\ln\eps|^{\frac{n-1}{12}}$ if
      $n\in(3,4)$. Indeed, since $X_\eps$ is increasing in $m$, if one of these
      labels has entered the dry region by some distance, then so have all
      labels at mass distance in $(0,\bar\mu)$, and the proof applies with
      $\frac{\mu_1}8$ replaced by $\bar\mu$.
    \item Proposition \ref{prp-vw-dry} does not exclude a receding contact line: A
    film of mass $\eps^{p}$, $p>0$, which is left behind is not seen by the
    argument. Receding is excluded by
    \cite[Theorem~4.1(i)]{BerettaBertschDalPasso1995}.
  \item The proof of Proposition \ref{prp-vw-dry} only uses the following
    properties of the approximation: $f_\eps(s)\leq s^n$, the uniform bounds on
    the energy and the height, the bound
    $\int_0^T\KK(h_\eps)\,dt\leq C\omega_\eps$ with $\omega_\eps$ from
    \eqref{eq-def-omega}, and that the mass $\pi_\eps$ of $h_{0,\eps}$ in the
    dry region is so small that the lower bound in \eqref{eq-vw-div} if $n=3$,
    resp.\ in \eqref{34-use} if $n\in(3,4)$, with $\eps\ell$ replaced by
    $\pi_\eps$ still diverges. The last two conditions hold, e.g., if
    $h_{0,\eps}\geq\eps$ and $\pi_\eps\leq\eps^p$ with $p>0$ if $n=3$ and
    $p>\frac{n-1}3$ if $n\in(3,4)$. In particular, the precursor does not need
    to be flat.
  \end{enumerate}
\end{remark}

\subsection{Conclusion of the proof} \label{sec-vw-proof} For $n\in[3,4)$ it
remains to show that the support of $h$ cannot shrink; for $n\geq4$ the
constancy of the support is known
\cite[Theorem~4.1(iv)]{BerettaBertschDalPasso1995}. The time-reversal argument
from the proof of Theorem \ref{thm-pinning} is not available here, since we do
not know whether the limit satisfies one of the conditions
  \ref{it-pin-hoelder}--\ref{it-pin-entropy} of Theorem \ref{thm-pinning}.
Instead, we use that vanishing-wetting solutions are a special case of the
solutions constructed in \cite[Section~1]{BerettaBertschDalPasso1995}, for which
the non-shrinking of the support is known for $n\geq\frac32$
\cite[Theorem~4.1(i)]{BerettaBertschDalPasso1995}.

\begin{lemma}[Relation to the solutions of \cite{BerettaBertschDalPasso1995}] \label{lem-vw-bbdp}
  Let $n\geq3$, let $h_0\not\equiv0$ be as in Theorem \ref{thm-vanwet} and let
  $h$ be a vanishing-wetting solution with initial data $h_0$. Then $h$ is a
  solution in the sense of \cite[(1.13)]{BerettaBertschDalPasso1995}. In
  particular, \cite[Theorem~4.1]{BerettaBertschDalPasso1995} applies to $h$:
  We have
  \begin{align}
    \spt h_0\subset\spt h(t) \quad\FA{t\geq0} \qquad \text{and} \qquad %
    \spt h(t)=\spt h_0 \quad\FA{t\geq0} \text{ if $n\geq4$}.
  \end{align}
\end{lemma}
\begin{proof}
  Let $h_{0,\eps}$ and $h_\eps$ be as in Definition \ref{def-vw}. The mobility $f_\eps$ in
  \eqref{eqmobeps} coincides with the mobility $s^4s^n/(\eps s^n+s^4)$ in
  \cite[(1.6)]{BerettaBertschDalPasso1995} with $\eps$ replaced by $\eps^2$. The initial data satisfy
  $h_{0,\eps}\in\ciiL{\OL I}$, $h_{0,\eps}>0$ and $h_{0,\eps}\to h_0$ in
  $H^1(I)$, and since $h_{0,\eps}=\eps$ in a neighbourhood of $\p I$, the
  compatibility conditions $h_{0,\eps,x}=h_{0,\eps,xxx}=0$ on $\p I$ hold,
  i.e., \cite[(1.7)]{BerettaBertschDalPasso1995} is satisfied. Finally,
  $h_\eps$ is the unique positive smooth solution of
  \cite[Problem~I$_\eps$]{BerettaBertschDalPasso1995}, and $h$ is a uniform
  limit of $h_\eps$ along a sequence $\eps\to0$. The assertions on the support
  are \cite[Theorem~4.1(i),(iv)]{BerettaBertschDalPasso1995}.
\end{proof}

\begin{proof}[Proof of Theorem~\ref{thm-vanwet}]
  Let $n\geq3$. If $h_0\equiv0$, then $h_{0,\eps}\equiv\eps$ in Definition
  \ref{def-vw}, hence $h_\eps\equiv\eps$ and $h\equiv0$, and there is nothing
  to prove. Let $h_0\not\equiv0$.

  \medskip

  We first note that by Lemma \ref{lem-startapprox}, Proposition
  \ref{prp-vw-exist} and Proposition \ref{thm-vw-vsol} there is a
  vanishing-wetting solution with initial data $h_0$, see the discussion after
  Proposition \ref{thm-vw-vsol}.  In the following let $h$ be any
  vanishing-wetting solution with initial data $h_0$. Then $h$ is the limit of
  approximate solutions, and the assertions of Proposition \ref{thm-vw-vsol}
  hold for $h$ and the corresponding flux $j$.

  \medskip

  We first prove \ref{it-thm-vanwet1}, which is used in the proofs of
  \ref{it-thm-vanwet-weak} and \ref{it-thm-vanwet1b}.

  \medskip

  \textit{\ref{it-thm-vanwet1}: Support.} Let $t\in[0,T]$. For $n\in[3,4)$,
  Proposition \ref{prp-vw-dry} yields $\spt h(t)\subset\spt h_0$. For $n\geq4$ the same inclusion holds by
  Lemma \ref{lem-vw-bbdp}. The converse inclusion $\spt h_0\subset\spt h(t)$
  holds by Lemma \ref{lem-vw-bbdp}. Since $T>0$ was arbitrary, this proves
  that the support is constant in time.

  \medskip

  \textit{\ref{it-thm-vanwet1b}: Mass of the droplets.} Let $J$ be a connected component of
  $\spt h_0$. Since $h=0$ and hence $j=0$ a.e.\ on $I\setminus\spt h_0$ by
  Proposition \ref{thm-vw-vsol}\ref{eq-limcont}, testing the weak formulation
  \eqref{eq-limweak-form} with $\varphi(t,x)=\chi(t)\psi_k(x)$, where
  $\psi_k\in C_c^\infty(I)$ are cut-offs with $\psi_k=1$ on $J$, with
  $\psi_{k,x}$ supported in $I\setminus\spt h_0$ and with
  $\psi_k\to\mathbf 1_J$ pointwise, yields
  \begin{align}
      \int_Jh(t)\,dx=\int_Jh_0\,dx \qquad\qquad \FA{t \geq0}.
  \end{align}

  \medskip

  \textit{\ref{it-thm-vanwet-weak}: Weak solution on $\R$.} By \ref{it-thm-vanwet1} and since
  $\spt h_0\Subset I$, $h(t)$ vanishes in a fixed neighbourhood of $\p I$ for
  all $t\geq0$. Hence, the extensions of $h$, $j$ and $h_0$ by zero satisfy
  $h(t)\in H^1(\R)$, and the conditions of Definition \ref{def-weak} follow from
  Proposition \ref{thm-vw-vsol}\ref{eq-compactness2}--\ref{eq-limene}: The
  restriction of $\varphi\in C_c^\infty([0,T)\times\R)$ to $[0,T)\times\OL I$ is
  admissible in \eqref{eq-limweak-form}, and the energy inequality
  \ref{eq-limene} also bounds $\sup_t\EE(h(t))$ and the action $\AA_n(h,j;0,T)$.
\end{proof}

\section[Non-rupture under an energy condition]{Non-rupture under an energy condition}\label{sec-positivity_energy}
For $n\geq\frac72$ vanishing-wetting solutions are positive in $\Omega_0$ for
all times by \cite[Theorem~4.1(iii)]{BerettaBertschDalPasso1995}. In this
section, we show that for $n\geq3$ the profile cannot rupture at a given
point $\tilde x\in \Omega_0$ at any time $t\geq 0$ if the initial energy
satisfies a smallness condition which depends on $\tilde x$. This condition basically states that the initial
droplet cannot be too far away from the equilibrium state that minimizes the
surface energy.

\medskip

Throughout this section, we assume for simplicity that the initial profile $h_0$ satisfies the conditions of Theorem \ref{thm-vanwet} and $\Omega_0=\{h_0>0\}=(a,b)$ consists of only one wet component with mass $M$. We first record the following elementary Poincaré-type inequality; see, e.g., \cite[Chapter V]{PolyaSzego1951} or \cite[Remark 2.3]{Brasco2014}. For convenience of the reader, we include the short proof.
\begin{lemma}[Poincar\'e-type inequality] \label{lem-fixed-mass-energy}
Let $a<b$ and $u\in H_0^1(a,b)$.  Then
\begin{equation}\label{eq-fixed-mass-energy}
  \frac12\int_a^b |u_x|^2\,dx
  \ge
  \frac{6}{(b-a)^3}
  \left(\int_a^b u\,dx\right)^2.
\end{equation}
Equality holds if and only if $u$ is a multiple of $(x-a)(b-x)$.
\end{lemma}

\begin{proof}
Set
\(
  \phi(x):=\frac12(x-a)(b-x).
\)
Then $\phi''=-1$, $\phi(a)=\phi(b)=0$, and hence
\[
  \int_a^b u\,dx
  =
  \int_a^b u_x\phi_x\,dx.
\]
Since
\[
  \int_a^b|\phi_x|^2\,dx
  =
  \frac{(b-a)^3}{12},
\]
the Cauchy--Schwarz inequality gives the result.
\end{proof}
Corollary \ref{cor-positivity-energy} is part \ref{it-nonrupture-interval} of
the following proposition.
\begin{proposition}[Non-rupture] \label{prp-nonrupture} %
  Let $n\geq3$ and let $h$ be a vanishing-wetting solution with initial data
  $h_0$ as above.
  \begin{enumerate}
  \item \label{it-nonrupture-point} %
    If $\tilde x\in\Omega_0$ satisfies
    \begin{equation}\label{eq-cor-energy_condition}
      \EE(h_0) \ < \ \frac{6 M^2}{(\tilde{x}-a)^3+(b-\tilde{x})^3},
    \end{equation}
    then $h(t,\tilde{x})>0$ for all $t\geq 0$.
  \item \label{it-nonrupture-interval} %
    If $d\in(0,\frac{b-a}2]$ satisfies \eqref{eq-energy-barrier-interval},
    then $h(t,x)>0$ for all $t\geq0$ and $x\in[a+d,b-d]$.
  \end{enumerate}
\end{proposition}
\begin{proof}
  \textit{\ref{it-nonrupture-point}:} Fix $\tilde{x}\in(a,b)$ and suppose that \( h(t_0,\tilde{x})=0 \) for some
  $t_0\ge0$. By Theorem~\ref{thm-vanwet}\ref{it-thm-vanwet1} and the continuity
  of the solution, we also have \( h(t_0,a)=h(t_0,b)=0.  \) Hence
  \( h(t_0)|_{(a,\tilde{x})}\in H_0^1(a,\tilde{x}), \) and
  \( h(t_0)|_{(\tilde{x},b)}\in H_0^1(\tilde{x},b).  \) Let $\MM_{(a, \tilde{x})}$
  and $\MM_{(\tilde{x},b)}$ be the mass in the intervals $(a, \tilde{x})$ and
  $(\tilde{x},b)$ at time $t_0$, respectively. By
  Theorem~\ref{thm-vanwet}\ref{it-thm-vanwet1b} we have
  $\MM_{(a, \tilde{x})}+\MM_{(\tilde{x},b)}=M$. By Lemma~\ref{lem-fixed-mass-energy}
  applied to the two subintervals, we obtain
\begin{align}
  \EE_{(a,b)}(h(t_0))
  &\ge
  6\frac{\MM_{(a, \tilde{x})}^2}{(\tilde{x}-a)^3}
  +
  6\frac{\MM_{(\tilde{x},b)}^2}{(b-\tilde{x})^3}.
  \label{eq-rupture-split-energy}
\end{align}
Moreover, the Cauchy--Schwarz inequality yields
\[
  M^2
  \leq
  \bigg(
    \frac{\MM_{(a, \tilde{x})}^2}{(\tilde{x}-a)^3}
    +
    \frac{\MM_{(\tilde{x},b)}^2}{(b-\tilde{x})^3}
  \bigg)
  \big(
    (\tilde{x}-a)^3+(b-\tilde{x})^3
  \big).
\]
Consequently,
\begin{equation}\label{eq-rupture-energy-lower}
  \EE_{(a,b)}(h(t_0))
  \ge
  \frac{6M^2}
  {(\tilde{x}-a)^3+(b-\tilde{x})^3}.
\end{equation}
On the other hand, the energy inequality gives
\[
  \EE_{(a,b)}(h(t_0))\le \EE_{(a,b)}(h_0).
\]
This contradicts \eqref{eq-cor-energy_condition}. Hence
$h(t,\tilde{x})>0$ for every $t\ge0$.

\medskip

\textit{\ref{it-nonrupture-interval}:} Let $\Lambda:=b-a$, $x\in[a+d,b-d]$ and
$s:=x-a$. Then $s\in[d,\Lambda-d]$. Since $s^3+(\Lambda-s)^3$ is symmetric
about $\frac\Lambda2$ and increasing away from $\frac\Lambda2$, we have
\begin{align}
  (x-a)^3+(b-x)^3
  \ = \ s^3+(\Lambda-s)^3
  \ \leq \ d^3+(\Lambda-d)^3.
\end{align}
Therefore, \eqref{eq-energy-barrier-interval} implies
\eqref{eq-cor-energy_condition} with $\tilde x=x$, and
\ref{it-nonrupture-point} yields $h(t,x)>0$ for every $t\geq0$.
\end{proof}

We discuss the interpretation of the above non-rupture result.
The condition \eqref{eq-energy-barrier-interval} in Corollary~\ref{cor-positivity-energy} can be
expressed directly in terms of the distance of the initial profile from the
minimum-energy equilibrium. With $\Lambda:=b-a$ we define
\begin{equation}\label{eq-equilibrium-cap}
  h_*(x)
  :=
  \frac{6M}{\Lambda^3}(x-a)(b-x),
  \qquad x\in[a,b].
\end{equation}
By Lemma~\ref{lem-fixed-mass-energy}, $h_*$ is the unique minimizer of
$\EE_{(a,b)}$ in $H_0^1(a,b)$ with mass $M$, and
\begin{equation}\label{eq-equilibrium-min-energy}
  \EE_{\min}
  :=
  \EE_{(a,b)}(h_*)
  =
  \frac{6M^2}{\Lambda^3}.
\end{equation}

More precisely, if $u\in H_0^1(a,b)$ satisfies
$\int_a^b u\,dx=M$, then
\begin{equation}\label{eq-energy-excess-cap}
  \EE_{(a,b)}(u)-\EE_{\min}
  =
  \frac12\int_a^b|u_x-h_{*,x}|^2\,dx.
\end{equation}
Indeed, for $v:=u-h_*$ one has
$v\in H_0^1(a,b)$, $\int_a^b v\,dx=0$, and
$h_{*,xx}=-12M/\Lambda^3$, so that
\[
  \int_a^b h_{*,x}v_x\,dx
  =
  -\int_a^b h_{*,xx}v\,dx
  =0.
\]

Consequently, the energy condition
\eqref{eq-energy-barrier-interval} is equivalent to
\begin{equation}\label{eq-distance-condition-interval}
  \frac12
  \int_a^b|h_{0,x}-h_{*,x}|^2\,dx
  <
  6M^2
  \left(
    \frac{1}{d^3+(\Lambda-d)^3}
    -
    \frac{1}{\Lambda^3}
  \right).
\end{equation}
Thus \eqref{eq-distance-condition-interval} gives explicitly how far the
initial profile may deviate, in surface energy, from the equilibrium profile
while still guaranteeing positivity on $[a+d,b-d]$ for all times.

\medskip

If we only wish to exclude rupture at the middle point of the interval (corresponding to $d=\Lambda/2$), then the energy condition in Corollary \ref{cor-positivity-energy} becomes \(\EE_{(a,b)}(h_0)<4\EE_{\min}\) or equivalently
\begin{align}
  \frac12  \int_a^b|h_{0,x}-h_{*,x}|^2\,dx  <  3\EE_{\min}.
\end{align}
On the other hand, we have 
  $\frac{6M^2}{d^3+(\Lambda-d)^3}
  \to
  \frac{6M^2}{\Lambda^3}
  =
  \EE_{\min}$
 as $d\downarrow0$.
Hence, we cannot exclude rupture at points arbitrarily close to
the contact points unless $\EE_{(a,b)}(h_0)=\EE_{\min}$. By \eqref{eq-energy-excess-cap}, this is equivalent to $h_0=h_*$. In this
case, conservation of mass and the energy inequality imply
$\EE_{(a,b)}(h(t))=\EE_{\min}$ \FA{t\geq 0}, and by uniqueness of the minimizer
we get $h(t)=h_*$ \FA{t\geq0}.

\subsection*{Acknowledgements}
HK and JJLV would like to thank Lorenzo Giacomelli, and HK would like to thank
Tim Laux, for many interesting and helpful discussions.

\subsection*{Data availability} All data needed are contained in the manuscript.

\subsection*{Conflict of interest} The authors have no competing interests to declare that are relevant to the content of this article.

\subsection*{AI Statement}
  \begin{itemize}
  \item The underlying ideas of the paper have been devised without the help of
    AI.
  \item The pinning statement for $n \geq 3$ for finite-action pairs with
    finite entropy dissipation and for $n > 3$ for vanishing-wetting solutions has been proved with only limited help
    from ChatGPT. In this stage of the work, we have used AI mainly to explore
    ideas and to check estimates.
  \item The extension to the $n = 3$ case for the vanishing-wetting solutions
    has been completed by Claude Fable 5.2: It was used to extend Theorem
    \ref{thm-vanwet} to the critical exponent from $n > 3$ to $n=3$; the
    modified argument (Section \ref{sec-vw-dry}) is now used for the whole range
    $n\in[3,4)$.  Furthermore, the variant of the pinning result which only uses
    the energy (Corollary \ref{cor-energy}) was obtained with the
    model. The pinning result under a H\"older or a slope condition (Theorem
    \ref{thm-pinning}\ref{it-pin-hoelder}, \ref{it-pin-slope}) and the unified structure of the proof
    in Section \ref{sec-pinning} were developed with Claude in the finalization
    stage.
  \item Claude and ChatGPT were also used in the finalization of the manuscript to optimize
    the structure of the proofs and the arguments, and to revise the
    presentation. Also the figures have been created with the help of AI.
  \item The authors have verified all arguments and take full responsibility for
    the content of the paper.
  \end{itemize}

\appendix
\section{Existence of the approximate solutions}\label{app-exist}

In this appendix we give the proof of Proposition \ref{prp-vw-exist}. The
construction follows \cite[Sections~2, 4 and 6]{BernisFriedman1990}. Here
$\eps\in(0,1)$ is fixed. Constants with index $\eps$ may depend on $\eps$ and
$h_{0,\eps}$, but not on the regularization parameter $\d$ or on the time.
\begin{proof}[Proof of Proposition \ref{prp-vw-exist}]
  We extend the mobility to $\R$ by
  $f_\eps(s):=f_\eps(|s|)=s^4(\eps^2+|s|^{4-n})^{-1}$. Then $f_\eps$ is locally
  Lipschitz continuous, smooth on $\R\setminus\{0\}$, and it vanishes only at
  $s=0$.

  \medskip

  \textit{Step 1: Nondegenerate approximation.} For $\d\in(0,1)$ we consider
  the problem
  \begin{align}\label{eq-pde-delta}
    \p_th+\big((f_\eps(h)+\d)h_{xxx}\big)_x \ = \ 0 \quad\text{in
    $(0,\infty)\times I$}, \qquad
    h_x=h_{xxx}=0 \quad\text{on $(0,\infty)\times\p I$},
  \end{align}
  with $h(0)=h_{0,\eps}$. Since \eqref{eq-pde-delta} is uniformly parabolic and
  since $h_{0,\eps}$ is smooth and constant near $\p I$, there is a global
  classical solution $h_\d$, see \cite[Section~2]{BernisFriedman1990}. Integrating the
  equation and testing with $-h_{\d,xx}$ we obtain
  \begin{align}\label{eq-delta-energy}
    \MM(h_\d(t))=\MM(h_{0,\eps}),\qquad
    \EE(h_\d(t))+\int_0^t\int_I(f_\eps(h_\d)+\d)h_{\d,xxx}^2\ dxds \ = \ \EE(h_{0,\eps}).
  \end{align}
  Since $|h(x)|\leq|I|^{-1}|\int_Ih\,dx|+|I|^{\frac12}\NPL{h_x}{2}{I}$ for
  $h\in H^1(I)$, this yields
  \begin{align}\label{eq-delta-sup}
    \NIL{h_\d}{(0,\infty)\times I} \ \leq \ N, \qquad
    \NPL{(f_\eps(h_\d)+\d)h_{\d,xxx}}{2}{(0,\infty)\times I}^2
    \ \leq \ (N^n+1)\EE(h_{0,\eps}),
  \end{align}
  where $N$ does not depend on $\d$. Since
  $\langle\p_th_\d,\varphi\rangle=\int_I(f_\eps(h_\d)+\d)h_{\d,xxx}\varphi_x\,dx$
  for $\varphi\in H^1(I)$, the second estimate in \eqref{eq-delta-sup} is
  also a bound for $\p_th_\d$ in $L^2(0,\infty;H^1(I)^*)$. Since
  $H^1(I)\CUS C^0(\OL I)\subset H^1(I)^*$, by \cite[Corollary~4]{Simon1987}
  for a sequence $\d\to0$ we have $h_\d\to h_\eps$ in $C^0([0,T]\times\OL I)$
  for all $T>0$.

  \medskip

  \textit{Step 2: Positivity.} Let $A:=N+1$ and for $\d\in[0,1)$ let
  \begin{align}
    \Gamma_\d(s) \ := \ \int_s^A\int_r^A\frac{d\sigma}{f_\eps(\sigma)+\d}\ dr
    \qquad\text{for $s\leq A$,}
  \end{align}
  with values in $[0,\infty]$ for $\d=0$. For $\d>0$ the function
  $\Gamma_\d$ is nonnegative, convex and $C^2$ with
  $\Gamma_\d''=(f_\eps+\d)^{-1}$. Testing \eqref{eq-pde-delta} with
  $\Gamma_\d'(h_\d)$ and using $h_{\d,x}=0$ on $\p I$ we get
  \begin{align}
    \frac d{dt}\int_I\Gamma_\d(h_\d)\ dx \ %
    = \ \int_I\Gamma_\d''(h_\d)h_{\d,x}(f_\eps(h_\d)+\d)h_{\d,xxx}\ dx \ %
    = \ -\int_Ih_{\d,xx}^2\ dx \ \leq \ 0.
  \end{align}
  Since $\Gamma_\d$ is nonincreasing in $\d$ and since $h_{0,\eps}\geq\eps$,
  for $0<\d<\d_0<1$ and $t\geq0$ this yields
  \begin{align}
    \int_I\Gamma_{\d_0}(h_\d(t))\ dx \ %
    \leq \ \int_I\Gamma_\d(h_\d(t))\ dx \ %
    \leq \ \int_I\Gamma_\d(h_{0,\eps})\ dx \ %
    \leq \ \int_I\Gamma_0(h_{0,\eps})\ dx \ =: \ C_\eps \ < \ \infty.
  \end{align}
  We first pass to the limit $\d\to0$ by uniform convergence and then to the
  limit $\d_0\to0$ by monotone convergence to obtain
  $\int_I\Gamma_0(h_\eps(t))\,dx\leq C_\eps$. Since
  $f_\eps(\sigma)\leq\eps^{-2}\sigma^4$, we have
  $\Gamma_0(s)\geq\frac{\eps^2}{6}s^{-2}-C$ for $s\in(0,A]$ and
  $\Gamma_0(s)=\infty$ for $s\leq0$. Hence, $h_\eps(t)>0$ a.e. and
  \begin{align}\label{eq-eps-inverse-square}
    \int_Ih_\eps(t,x)^{-2}\ dx \ \leq \ C_\eps' \qquad\FA{t\geq0.}
  \end{align}
  On the other hand, by \eqref{eq-delta-energy} we have
  $|h_\eps(t,x)-h_\eps(t,y)|\leq C|x-y|^{\frac12}$. If
  $\eta:=\min_{\OL I}h_\eps(t)=h_\eps(t,x_0)$, then
  $h_\eps(t,x)\leq2C|x-x_0|^{\frac12}$ for $|x-x_0|\geq\eta^2C^{-2}$, and
  \eqref{eq-eps-inverse-square} yields
  $C_\eps'\geq\frac1{4C^2}\int_{\eta^2C^{-2}}^{L}\frac{dy}{y}$. Hence,
  $\eta\geq c_\eps>0$ with $c_\eps$ independent of $t$.

  \medskip

  \textit{Step 3: Regularity.} By Step 2 and the uniform
  convergence we have $h_\d\geq\frac{c_\eps}2$ on $[0,T]\times\OL I$ for small
  $\d$. On the range $[\frac{c_\eps}2,N]$ the mobility $f_\eps+\d$ is smooth and
  bounded from below by a positive constant, uniformly in $\d$. By parabolic
  regularity theory, cf. \cite[Theorem~4.1]{BernisFriedman1990}, the solutions $h_\d$ are hence bounded in
  $C^k([0,T]\times\OL I)$ for all $k$ uniformly in $\d$, and the limit $h_\eps$
  is a smooth solution of \eqref{eq-pde-eps}.
\end{proof}

\bibliographystyle{abbrv} 
\bibliography{tfe-paradox,tfe-paradox-claude}

\end{document}